\documentclass[reqno]{amsart}
\usepackage{graphicx}
\usepackage{amscd}
\usepackage{amsmath}
\usepackage{amsfonts}
\usepackage{amssymb}
\usepackage{cite}
\usepackage{xcolor}
\usepackage{booktabs}
\usepackage{geometry}
\usepackage{tabularx,multirow}
\usepackage{longtable}
\usepackage{caption}
\usepackage{float}
 \usepackage{lineno}
\def\R {\mathbb{R}}
\def\C {\mathcal{C}}

\def\c{\mathfrak{C}}
\def\g{\mathfrak{G}}

\newtheorem{proposition}{Proposition}[section]
\newtheorem{theorem}[proposition]{Theorem}
\newtheorem{corollary}{Corollary}[section]
\newtheorem{lemma}{Lemma}[section]
\theoremstyle{definition}
\newtheorem{definition}{Definition}[section]
\newtheorem{remark}{Remark}[section]
\numberwithin{equation}{section}
\newtheorem{example}{Example}[section]

\begin{document}

\title[Identification of Memory Kernels]
{On an Analytical and Numerical Approach to the\\ Identification
of Memory Kernels in Thermomechanics}

\author[Y.V. Semenova, V. Semenov and  N. Vasylyeva]
{Yevgeniya V. Semenova, Vasyl Semenov   and  Nataliya Vasylyeva}

\address{Institute of Mathematics of NAS of Ukraine
\newline\indent
Tereschenkivska str.\ 3, 01024, Kyiv, Ukraine} \email[Y.V.
Semenova]{djecsa@imath.kiev.ua}

\address{Kyiv Academic University
\newline\indent
Vernadsky blvd.\ 36, 03142, Kyiv, Ukraine} \email[V.
Semenov]{vasyl.delta@gmail.com}

\address{Institute of Applied Mathematics and Mechanics of NAS of Ukraine
\newline\indent
G.Batyuka st.\ 19, 84100 Sloviansk, Ukraine;  and
\newline\indent
S.P. Timoshenko Institute of Mechanics of NAS of Ukraine
\newline\indent
Nesterov str.\ 3, 03057 Kyiv, Ukraine}
\email[N.Vasylyeva]{nataliy\underline{\ }v@yahoo.com}


\begin{abstract}
In this paper, we discuss an inverse problem for identifying the
order $\gamma$ of a singularity in weakly singular memory kernels
in the integro-differential equations of both parabolic and
hyperbolic type stated in a spatial bounded domain
$\Omega\subset\R^{n},$ $n\geq 1$. The particular cases of such
problems arise in the linear viscoelasticity and the heat
conduction in materials with memory. To prove the global
well-posedness of this problem, we propose a unified approach (for
both types of  equations) based on the explicit formula linking
$\gamma$ with a unique local classical solution ''in average'' of
the corresponding direct problems. The existence of more regular
solutions and stability estimates are also addressed in the work.
Moreover, the proposed method gives rise to a constructive
regularized   numerical algorithm to reconstruct a singular part
of memory kernels, which is  effective in the practically
important case  of discrete noisy measurements. Finally, the
performance of this algorithm demonstrated by series numerical
tests  for one-, two- and three-dimensional domain $\Omega$.
\end{abstract}

\maketitle
\section{Introduction}
\label{s1}

\noindent Very often in thermomechanics, introducing integral
(so-called memory) terms with time-dependent convolution kernels
in constitutive relations allows one to take memory effects into
account in the corresponding models: heat conduction with memory
\cite{AFG,CoGu,DP,GP,KPV1}, thermal and mass diffusion in living
tissues \cite{HA,HPSV,PSV}, viscoelasticity
\cite{CG,CDP,G2,GKL,J1} (see also references therein). Namely,
these convolution terms describe how the  current state of the
materials depends on its past history and make  description of the
evolution  processes more realistic than in models without memory
terms.

Further, this strategy arrives at the appearance of
integro-differential equations in the corresponding mathematical
models in thermomechanics. Indeed, with reference to the heat flow
in a rigid, isotropic, homogenous heat conductor (occupying a
domain $\Omega$) with linear memory and in the absence of heat
sources (see, e.g. \cite{DP}), we recall that
 the energy balance equation reads
 $$
\frac{\partial u}{\partial t}+c\, \mathrm{div}\,\mathbf{q}=0,
$$
where the positive constant $c$ is the specific heat, $u=u(x,t)$
is a (relative) temperature in the conductor, while
$\mathbf{q}=\mathbf{q}(x,t)$ denotes the heat flux. It is worth
noting that the classical Fourier law $\mathbf{q}=-\varkappa\nabla
u$ with the thermal conductivity $\varkappa>0$ leads to the
well-known heat equation, which predicts  (in further) an infinite
speed of propagation of thermal disturbances, which is not
observed in real conductors. Thus, in order to provide more
realistic models, which  take hereditary effects into account,
Gurtin$\&$Pipkin \cite{GP} and Coleman$\&$Gurtin \cite{CoGu}
proposed another constitutive relations in which the heat flux
depends on the whole past history of the temperature gradient:
\begin{equation*}
    \mathbf{q}(x,t)=-\int_{0}^{\infty}\mathcal{K}(s)\nabla u(x,t-s)ds,
\end{equation*}
in the case of Gurtin-Pipkin heat law, while the Coleman--Gurtin
law  keeps the instantaneous Fourier term as well,
\begin{equation*}
    \mathbf{q}(x,t)=-\varkappa\nabla u(x,t)-\int_{0}^{\infty}\mathcal{K}(s)\nabla
    u(x,t-s)ds,
\end{equation*}
where $\mathcal{K}$ is a  memory kernel. After that plugging these
relations   into the energy balance equation,  we end up with the
integro-differential equation
\begin{equation}\label{cgp}
\frac{\partial u}{\partial t}-c\widehat{\varkappa}\Delta
u(x,t)-c\int_{0}^{+\infty}\mathcal{K}(s)\Delta u(x,t-s)ds=0,
\end{equation}
which is so-called as the Coleman-Gurtin heat equation if
$\widehat{\varkappa}=\varkappa>0$, and the Gurtin-Pipkin heat
equation, if $\widehat{\varkappa}=0$. Obviously, the
 Coleman-Gurtin heat
law gives  the parabolic type equation, while the Gurtin-Pipkin
law  means that \eqref{cgp} is purely hyperbolic.

In the case of null initial past history of the temperature, that
is $u(x,t)|_{t<0}=0$, equation \eqref{cgp} reduces to the
integro-differential equation  with a Volterra type memory term
\begin{equation}\label{cgp.1}
\frac{\partial u}{\partial t}-c\widehat{\varkappa}\Delta
u(x,t)-c\int_{0}^{t}\mathcal{K}(s)\Delta u(x,t-s)ds=0.
\end{equation}
If $\widehat{\varkappa}=0$ and $\mathcal{K}$ is a smooth kernel
satisfying inequality $\mathcal{K}(0)\neq 0$, then differentiation
of \eqref{cgp.1} with respect to time arrives at the wave equation
with a memory term
\begin{equation}\label{cgp.2}
\frac{\partial^2 u}{\partial t^2}-c\mathcal{K}(0)\Delta
u(x,t)-c\int_{0}^{t}\mathcal{K}'(s)\Delta u(x,t-s)ds=0.
\end{equation}
Many other relevant applications of equations similar to
\eqref{cgp.1} have been discussed in the literature for the
description of various real-world phenomena ranging from
viscoelastic fluids \cite{CDP,CG,J1,JKW,GKL} to diffusive
processes in biological environments \cite{HA,HPSV,PSV} (see also
references therein). In particular, in the one-dimensional case,
equation \eqref{cgp.2} models inelastic wave propagation in a
viscoelastic material with Boltzmann stress-strain relation (see,
e.g. \cite{JKW}).

As a rule, the memory kernels in the models above cannot be
measured directly and have to be recovered from indirect
observations of the process, which leads to inverse problems of
kernel identification. In this paper, motivated by the arguments
mentioned above, we focus on the reconstruction of memory kernels
in linear integro-differential equations of both parabolic and
hyperbolic type.

Let $\Omega$ be a bounded domain in $\R^{n}$ with a smooth
boundary $\partial\Omega\in\C^{2+\alpha},$ $\alpha\in(0,1)$. For
any given time $T>0$, we denote
\[
\Omega_{T}=\Omega\times(0,T)\quad\text{and}\quad
\partial\Omega_{T}=\partial\Omega\times[0,T],
\]
and in the one-dimensional case,
 we set $\Omega=(\mathfrak{l}_{1},\mathfrak{l}_{2})$ with
some $\mathfrak{l}_1,\mathfrak{l}_2\in\R.$

\noindent Here, we  consider the linear integro-differential
equations with the unknown function $u=u(x,t):\Omega_{T}\to\R$,
\begin{equation}\label{i.1}
\frac{\partial^{k} u}{\partial
t^{k}}-\mathcal{L}_{1}u-\mathcal{K}*\mathcal{L}_{2}u=g_0(x,t),\quad
k=1,2,
\end{equation}
where $g_0$ is a given function, $\mathcal{K}$ is a convolution
summable (memory) kernel.

\noindent Coming to the  operators in \eqref{i.1},
$\mathcal{L}_{i},$ $i=1,2,$ are linear elliptic operators of the
second order with time-dependent coefficients
\[
\mathcal{L}_{1}= \sum_{ij=1}^{n}\frac{\partial}{\partial
x_{i}}\Big( b_{ij}(x,t)\frac{\partial}{\partial x_{j}}\Big)
+a_{0}(t),\quad
 \mathcal{L}_{2} =
\sum_{ij=1}^{n}\frac{\partial}{\partial x_{i}}\Big(
b_{ij}(x,t)\frac{\partial}{\partial x_{j}}\Big) +b_{0}(t).
\]
  The symbol $*$ stands for the usual time convolution product
\[
(\mathfrak{h}_{1}*\mathfrak{h}_{2})(t)=\int\limits_{0}^{t}
\mathfrak{h}_{1}(t-\tau)\mathfrak{h}_{2}(\tau)d\tau.
\]

In this paper, assuming an additional nonlocal measurement
\begin{equation}\label{i.2}
\int_{\Omega}u(x,t)dx=\psi(t)\qquad\text{for}\quad t\in[0,T^*]
\end{equation}
with the positive $T^*\ll\min\{1,T\}$ and given $\psi(t)$, and
taking the memory kernel in the form
\begin{equation}\label{i.3}
\mathcal{K}(t)=t^{-\gamma}\mathcal{K}_0(t),\qquad \gamma\in(0,1),
\end{equation}
with a smooth given kernel $\mathcal{K}_0$, we focus on finding
the unknown order $\gamma$ of singularity in the weakly singular
memory kernel $\mathcal{K}$ in \eqref{i.3}.

To this end, we analyze the corresponding inverse problem for the
equation \eqref{i.1} supplemented with the following initial and
boundary conditions
\begin{equation}\label{i.4}\begin{cases}
\mathcal{N}u+(1-\delta)\mathcal{K}*\mathcal{N}u=\varphi(x,t)\quad\text{on}\quad
\partial\Omega_{T}\quad \text{with}\quad \delta=0\,\,\text{ or }\,\, 1,\\
u(x,0)=u_{0}(x)\quad\text{in}\quad \bar{\Omega};\quad
\frac{\partial u}{\partial t}(x,0)=u_1(x) \quad\text{in}\quad
\bar{\Omega},\quad \text{if}\quad k=2,
\end{cases}
\end{equation}
where $\varphi,$  $u_{i}$ are prescribed,  $\mathcal{N}$ is a
first-order differential operator
\[
\mathcal{N}=
-\sum_{ij=1}^{n}b_{ij}(x,t)N_{i}\frac{\partial}{\partial x_{j}}
\]
with $\mathbf{N}=\{N_{1},...,N_{n}\}$ being the unit outward
normal vector to $\Omega$.

\smallskip
\noindent\textbf{Statement of the Inverse Problem (IP):}
\textit{for the given data in \eqref{i.1}-\eqref{i.4}, the inverse
problem consists in the finding a couple  $(\gamma,u)$ from the
nonlocal observation \eqref{i.2} on a small time $[0,T^*]$, such
that $\gamma\in(0,1)$ and $u$ is a unique solution of the direct
problem \eqref{i.1}, \eqref{i.4} with $\mathcal{K}$ having form
\eqref{i.3} and, besides, $u$  satisfies \eqref{i.2} for all
$t\leq T^*$.}

The pioneering works dealing with identification of unknown smooth
memory kernels in the integro-differential equation \eqref{cgp.1}
are \cite{GKL,J1,LS}, where  well-posedness of the corresponding
inverse problems was claimed for the Gurtin-Pipkin
 equation \eqref{cgp.2} in \cite{GKL,J1} and for the Coleman-Gurtin
 heat equation \eqref{cgp.1} with $\widehat{\varkappa}=
 \varkappa$ in \cite{LS}. Since the 1990s, such inverse problems have
 been extensively studied with both various analytical methods and
 numerical techniques. Nowadays, the literature related to these
 problems is very wide and, as a consequence, a complete overview
 on this topic would be too long. That is why, we mention here
 just a few important (by authors' opinion) works.

  The local and
 global existence, uniqueness, regularity and stability of
 solutions to these IPs in the case of an unknown memory kernel $\mathcal{K}$
sought in either smooth or $L^2$ classes have been analyzed in
 \cite{AFG,CG,CGu,CGu1,CGV,G2, JKW, SS} (see also references
 therein). In these works, the well-posedness was analyzed with
 various approaches, such as a reduction of the inverse problem to a
 system of nonlinear Volterra integral equations of the second
 kind, fixed point arguments, abstract semigroup theory, resolvent
 methods. It is worth noting that differentiation of the integral
  observation with respect to time and the subsequent
 reduction of the inverse problem to the Volterra
 equation of the second kind turned out to be an effective tool
 for studying the stability and uniqueness of solutions.
As for a numerical reconstruction of the memory kernel and the
corresponding algorithms, we mention the papers
\cite{Ja,JKW,SBS,StS,SS}. In \cite{Ja}, the author determined a
smooth kernel and unknown $u$ in  a one-dimensional quasilinear
variant of \eqref{cgp.2} via a finite-differences numerical scheme
with dependent time and space mesh-steps. The error estimates were
derived under high regularity of the solution. In \cite{JKW}, the
authors studied inverse problems for identifying smooth memory
kernels in linear viscoelasticity and heat conduction by the least
squares method with Tikhonov regularization. Further, in
\cite{SBS,StS,SS}, the authors proposed a new constructive
algorithm to reconstruct smooth memory kernels for the parabolic
equations like \eqref{cgp.1} \cite{SBS,StS} and for the
Gurtin-Pipkin heat equation \eqref{cgp.2} \cite{SS}. Instead of
the typical  approach for such inverse problems, which is based on
the minimization of a cost functional, the authors proposed the
numerical scheme
 involving the semi-discretization in time by backward Euler
 scheme.
Finally,  we quote \cite{JW1,JW}, where  the well-posedness and
stability of solutions to the inverse problems for the identifying
weakly
 singular memory kernels in hyperbolic and parabolic linear
 integro-differential equations were proved. The main tools in
 these works are Fourier approach, the contraction principle in
 weighted norms and the solvability of the nonlinear Volterra integral
 equation of convolution type.

Although the picture is now fairly clear, some questions have not
yet been addressed in the literature.
 Namely, all the above mentioned papers consider the
inverse problems for  parabolic and hyperbolic
integro-differential equations with time-independent coefficients
in elliptic operators, and this restriction has been dictated by
the applied methods and algorithms. Moreover, the boundary
conditions in IPs in these papers (except \cite{CGu}, where the IP
for the linear parabolic autonomous integro-differential equation
is analyzed) do not contain memory terms. Furthermore, in  most of
the previous published papers, recovering the memory kernel via
discrete measurements blurred by a noise (that is more natural in
practice) is not discussed. It is worth noting that in
identification problems, inaccurate measurements of input data
lead to instability which, in turn, requires the use of
regularization methods in further analysis.

This paper aims to provide some answers to the above questions.
The main achievements of this work can be summarized in the
following  points.

\noindent\textbf{I:} \textit{Well-posedness and regularity of a
solution to \eqref{i.1}-\eqref{i.4}.} To prove the well-posedness
of this IP, we propose the constructive approach based on the
obtaining explicit formula for $\gamma$ and proving  the unique
solvability in the corresponding classes of the direct problem
\eqref{i.1}, \eqref{i.4} if $\mathcal{K}\in L^{1}(0,T)$. As for
deriving the explicit formula for $\gamma$, we first provide the
equality linking  $\gamma$ and the unique local classical solution
of the Cauchy problem for an ordinary differential equation of
order $k$ with variable coefficients and a memory term, where  the
convolution kernel $\mathcal {K}$ is given by \eqref{i.3}. After
that, assuming certain regularity on the given data (which is very
weak in the spatial variables);  requiring the inequality
\[
\delta\int_{\partial\Omega}\varphi(x,0)dx-b_0(0)\int_{\Omega}u_0(x)dx\neq
0,
\]
and working within the framework of the classical solvability "in
average"  (see Definition \ref{d2.3}) to \eqref{i.1}, \eqref{i.4},
we reduce IP to the Cauchy problem for the  corresponding ordinary
integro-differential equation in which the observation $\psi$ is a
unique local classical solution. Finally, appealing to
\eqref{i.2}, we use the results of the previous step and end up
with   the existence of a pair $(\gamma,u)$ with $\gamma$ being
computed via the desired explicit formula (see \eqref{2.4})
\[
\gamma=1-\log_{\lambda}\Big|\underset{t\to
0}{\lim}\frac{F_k(\lambda t)}{F_k(t)}\Big|\quad\text{with}\quad
F_k(t)=
\int_{\Omega}g(x,t)dx-\frac{d^{k}\psi}{dt^{k}}(t)+a_{0}(t)\psi(t)-\int_{\partial\Omega}\varphi(x,t)dx,
\quad k=1,2,
\]
and  $\lambda\in(0,1),$ while $u$ being the unique classical
solution "in average" of \eqref{i.1}, \eqref{i.4}. The uniqueness
of the reconstruction $\gamma$ via a smooth observation is claimed
 by contradiction.

As for higher regularity of solutions, we notice that any
classical solution or a strong solution possessing additional
smoothness with respect to time of the direct problem \eqref{i.1},
\eqref{i.4} is a classical solution "in average" to this problem.
Thus, in order to obtain more regular solution in IP
\eqref{i.1}-\eqref{i.4}, we just prove the corresponding unique
classical or strong solvability in the corresponding direct
problem \eqref{i.1}, \eqref{i.4} with any $\mathcal{K}$ belonging
to $L^{1}(0,T)$.

 \noindent\textbf{II:} \textit{Quantitative analysis in
\eqref{i.1}-\eqref{i.4}.} In the context of the numerical
computation $\gamma$ via the explicit formula, we discuss the
influence of noisy data on  the numerical computation. Namely,
assuming different behavior of an additive noise at $t=0$, we
obtain the error estimates of $|\gamma-\gamma_{\varepsilon}|,$
where $\gamma_{\varepsilon}$ is calculated by the noisy
measurement $\psi_{\varepsilon}$. Obviously,  a numerical
computation of $\gamma$ via the explicit formula \eqref{2.4} may
be realized by the pre-limit value $\gamma_a$ calculated at the
user defined time $t=t_a$. Thus, there appears a very natural
question concerning the impact of the selection of $t=t_a$ to the
accuracy of numerical computation of $\gamma$. In this paper, we
specify the time threshold $T_a$ such that the value $\gamma_a$ is
calculated with a given accuracy $\varepsilon_\gamma\in(0,1)$
whenever $t_a$ is chosen in the interval $(0,T_a]$.

Coming to implementation in practice of the theoretically
justified formula for $\gamma$ (that requires, at least,
$\psi\in\C^{k}([0,T])$ $k=1,2$), we utilize the numerical
algorithm based on the Tikhonov regularization scheme with the
quasi-optimality approach to reconstruct $\gamma$ numerically from
the discrete noisy observation  $\psi_{\varepsilon}$
 The effectiveness of this
computational approach is demonstrated via several numerical
tests.

 It is worth noting that our approach
admits the kernel $\mathcal{K}_0$ being also dependent on the
unknown parameter $\gamma$ and, accordingly be also unknown. In
our numerical examples, we  examine  namely these kernels.
Moreover, the unified nature of our approach tells that our
analytical method and numerical algorithm may be utilized to
recovery memory kernels in more complex models of linear
thermoviscoelasticity, such as those described by the
Kelvin-Voight equation or the Moore-Gibson-Thompson equation with
Type II memory. This issue may be addressed in future research.

\subsection*{Outline of the paper} In the next section, we
introduce the functional spaces and notations and also recall
definition of solutions of the direct problem  \eqref{i.1},
\eqref{i.4}, including a classical solution "in average". In
Section \ref{s2.2}, we describe the main assumptions in the model
and then, establish the main results (Theorems
\ref{t2.1}-\ref{t2.3}), where Theorems \ref{t2.1}-\ref{t2.2} deal
with the identification of $\gamma$ if \eqref{i.1}, \eqref{i.4}
admits a unique local classical or strong solution, while Theorem
\ref{t2.3} concerns  finding a unique couple $(\gamma,u)$ with $u$
being a unique global classical solution "in average". Moreover,
in this section, we discuss the existence of more regular
solutions $u$ (Lemma \ref{l2.1}), which in turn allows us to get
the asymptotic behavior of these solutions at $t=0$. Section
\ref{sp} is devoted to finding $(\gamma,u)$ with $u$ being either
a classical solution of \eqref{i.1}, \eqref{i.4} with $k=1$
(Theorem \ref{t3.1}) or a strong solution of this problem
(Theorems \ref{t3.2}-\ref{t3.3}). The similar results in the case
of \eqref{i.1} being the hyperbolic type (i.e., $k=2$) are
established in Section \ref{sh} (Theorems
\ref{tsh.1}-\ref{tsh.2}). The main results are proved in Sections
\ref{s3}-\ref{s13}. Moreover, in Section \ref{s13.4}, we discuss
some sufficient conditions on the kernel $\mathcal{K}_0$, which
justify assumption h13 required in Theorems
\ref{tsh.1}-\ref{tsh.2}, and also describe several examples of
$\mathcal{K}_0$ satisfying all the requirements in these theorems.
Section \ref{s4} is devoted to stability bounds in IP (Lemmas
\ref{l4.1}-\ref{l4.3}). At last, Sections \ref{s5*}-\ref{s7} focus
on the numerical reconstruction of $\gamma$ via formula
\eqref{2.4}. Namely, in Section \ref{s5*}, we analyze the
influence of noisy data on numerical computations of $\gamma$ via
\eqref{2.4} and, also, discuss the selection of $t=t_a$ to compute
the prelimit value of \eqref{2.4}. In Section \ref{s7}, assuming
discrete noise measurements, we describe the computational
algorithm for regularized recovery $\gamma$. The effectiveness of
this approach is demonstrated via several numerical tests in this
section.


\section{Functional Setting and Notations}\label{s2}

\noindent Throughout this paper, the symbol $C$ will denote a
generic positive constant, depending only on the structural values
of the model.

In this paper, $E_{\theta_1,\theta_2}(z)$ denotes two-parametric
Mittag-Leffler functions (see for more details \cite{GKMR})
defined as
\[
E_{\theta_1,\theta_2}(z)=\sum_{k=0}^{\infty}\frac{z^{k}}{\Gamma(\theta_1
k+\theta_2)} \qquad\text{with}\quad \theta_1,\theta_2>0,\quad
z\in\R,
\]
where $\Gamma$ is the Euler Gamma-function.

We also use notation $x^*$ for the minimum point of Gamma function
if $x\geq 0,$ that is
\[
\Gamma(1+x^*)=\underset{x\geq 0}{\min}\, \Gamma(x),\qquad
x^{*}\approx 0.4616.
\]

\subsection{Functional setting}\label{s2.1}
 In
our study, for any nonnegative integer $l$ and for any $p,q\geq 1,$
$\alpha\in[0,1),$ and any Banach space $(X,\|\cdot\|_{X}),$ we will
exploit the usual spaces
\[
\C([0,T],X),\quad \C^{l+\alpha}(\bar{\Omega}),\quad
\C^{l+\alpha,\frac{l+\alpha}{2}}(\bar{\Omega}_T),\quad
L^{p}(0,T;X),\quad  W^{l,p}(0,T;X).
\]
Recall that for non-integer $s>0$, $W^{s,q}$ is called the
Sobolev-Slobodeckii space (its definition and properties have been
discussed in \cite[Chapter 1]{AF} and \cite[Chapter1]{Gr}).

In further, we will denote the H\"{o}lder  seminorms
 with respect to time and space variable via
 $\langle\cdot\rangle_{t,\Omega_T}^{(\alpha)}$ and
 $\langle\cdot\rangle_{x,\Omega_T}^{(\alpha)}$.

In Sections \ref{sp} and \ref{spv}, we will also use the following
spaces:
\begin{align*}
\mathcal{V}^{2,1}_{q}(\Omega_T)&=\Big\{v\in
L^{q}(0,T;\,W^{2,q}(\Omega)):\quad \frac{\partial v}{\partial
t}\in L^{q}(\Omega_T)\Big\},\\
\mathcal{W}^{s_1,s_2}_{q}(\Omega_T)&=\{v\in
W^{s_2,q}(0,T;L^{q}(\Omega))\cap
L^{q}(0,T;W^{s_1,q}(\Omega))\}\quad \text{with}\quad
s_1,s_2\in(0,1),
\end{align*}
endowed with the norms
\begin{align*}
&\|v\|_{\mathcal{V}^{2,1}_{q}(\Omega_T)}=\Big(\int_0^{T}\|v(\cdot,t)\|^{q}_{W^{2,q}(\Omega)}dt\Big)^{1/q}+\Big(\int_{\Omega_T}\Big|\frac{\partial
v}{\partial t}\Big|^{q}dxdt\Big)^{1/q},\\
&\|v\|_{\mathcal{W}^{s_1,s_2}_{q}(\Omega_T)}=\|v\|_{W^{s_2,q}(0,T;L^q(\Omega))}+\|v\|_{L^{q}(0,T;W^{s_1,q}(\Omega))}
=\|v\|_{L^{q}(\Omega_T)}+\langle\langle
v\rangle\rangle^{(s_1)}_{q,x,\Omega_T}+ \langle\langle
v\rangle\rangle^{(s_2)}_{q,t,\Omega_T},
\end{align*}
where we set
\begin{align*}
\langle\langle v\rangle\rangle^{(s_1)}_{q,x,\Omega_T}&=
\Big(\int_{0}^{T}dt\int_{\Omega}dx\int_{\Omega}\frac{|v(x,t)-v(y,t)|^{q}}{|x-y|^{n+qs_1}}dy\Big)^{1/q},
\\
\langle\langle v\rangle\rangle^{(s_2)}_{q,t,\Omega_T}&=
\Big(\int_{\Omega}dx\int_{0}^{T}dt\int_{0}^{T}\frac{|v(x,t)-v(x,\tau)|^{q}}{|t-\tau|^{1+qs_2}}d\tau\Big)^{1/q}.
\end{align*}
The space $\mathcal{W}^{s_1,s_2}_{q}(\partial\Omega_T)$ is defined
in a similar way.

In Section \ref{s7}, we also need the Hilbert space
$L^2_{\varrho}(t_1,t_2)$ of real-valued square integrable
functions with a positive weight $\varrho=\varrho(t)$ on
$[t_1,t_2]$. The norm and the inner product in this space are
defined as
\[
\|v\|^{2}_{L^{2}_{\varrho}(t_1,t_2)}=\int_{t_1}^{t_2}\varrho(t)v^2(t)dt,\qquad
\langle
u,v\rangle_{L^{2}_{\varrho}(t_1,t_2)}=\int_{t_1}^{t_2}\varrho(t)u(t)v(t)dt.
\]
We complete this subsection with the definition of a kernel of
positive type which will be exploited in Sections \ref{sh} and
\ref{s13}. Let $\mathrm{H}$ be a Hilbert space and let $\langle
\cdot,\cdot\rangle_{\mathrm{H}}$ stand for the inner product in
this space.
\begin{definition}\label{d.ker}
A function $k\in L^{1}_{loc}(0,+\infty)$ is a kernel of positive
type if
\[
\int_{0}^{T}\langle k*v,v\rangle_{\mathrm{H}}\geq 0\quad \text{for
any}\quad T>0\quad \text{and}\quad v\in L^{2}(0,T;\mathrm{H}).
\]

If there exists a positive constant $d>0$ such that the kernel
$(k(t)-de^{-t})$ is of positive type, then the kernel $k$ is a
strong positive definite kernel.
\end{definition}


\subsection{Solvability "in average"}\label{s2.2*}
In this paper, we will exploit different types of solution to the
direct problem \eqref{i.1}, \eqref{i.4}: classical solution,
strong solution, solution in "average". For the reader's
convenience, we recall their definitions.
\begin{definition}\label{d2.1}\textit{(Classical Solution):}
A function $u=u(x,t):\Omega_T\to\R$ is called a classical solution
of \eqref{i.1}, \eqref{i.4}, if
\begin{equation}\label{c.0}
u\in\begin{cases}
\C^{2,1}(\Omega_T)\cap\C([0,T],\C^{1}(\bar{\Omega})),\quad\text{if}\quad
k=1,\\
\C^{2,2}(\Omega_{T})\cap\C^{1}(\bar{\Omega}_T),\qquad\qquad\text{
if}\quad
k=2,\\
\end{cases}
\end{equation}
and relations \eqref{i.1} and \eqref{i.4} are satisfied pointwise.
\end{definition}
\begin{definition}\label{d2.2}\textit{(Strong Solution):}
A function $u=u(x,t):\Omega_T\to\R$ is called a strong solution of
\eqref{i.1}, \eqref{i.4}, if

\noindent$\bullet$ $u\in L^{2}(0,T;W^{2,2}(\Omega))$ and
\[
\begin{cases}
\frac{\partial u}{\partial t}\in
L^{2}(\Omega_{T}),\qquad\qquad\text{if}\quad k=1,\\
 \frac{\partial
u}{\partial t}\in L^{2}(0,T;W^{1,2}(\Omega)),\quad
\frac{\partial^{2} u}{\partial t^{2}}\in
L^{2}(\Omega_{T}),\quad\text{if}\quad k=2;
\end{cases}
\]

\noindent$\bullet$ the initial and boundary conditions  in
\eqref{i.4} hold in $L^{2}(\Omega)$ and in the sense of "traces",
respectively;

\noindent$\bullet$ for any positive $T$ and each function $v\in
L^{2}(\Omega_{T})$, the following equality holds
\[
\int_{0}^{T}\int_{\Omega}\Big(\frac{\partial^{k}u}{\partial
t^{k}}-\mathcal{L}_1u-\mathcal{K}*\mathcal{L}_2u\Big)vdxdt=\int_0^T\int_{\Omega}g_0vdxdt,\qquad
k=1,2.
\]
\end{definition}
The definition of a  strong solution to \eqref{i.1}, \eqref{i.4}
is given in the similar manner if the function $u$ and its
corresponding derivatives belong to $L^{q}(\Omega_{T}),$ $q\geq
2,$ for example, $u\in \mathcal{V}^{2,1}_{q}(\Omega_T)$ if $k=1$
in \eqref{i.1}.

Note that in Sections  \ref{sh} and  \ref{s13}, we will use a
strong solution possessing higher regularity than it is required
in Definition \ref{d2.2}. Indeed,
\begin{align}\label{c.00}\notag
u&\in
\mathcal{H}_1:=\C([0,T],W^{2,2}(\Omega))\cap\C^{1}([0,T],L^{2}(\Omega)),\quad\text{if}\quad
k=1, \\
u&\in \mathcal{H}_2 :=\C([0,T],W^{2,2}(\Omega))\cap\C^{1}([0,T],
W^{1,2}(\Omega))\cap\C^{2}([0,T],L^{2}(\Omega)),\quad\text{if}\quad
k=2.
\end{align}
We recall that in \cite{CS} this type of solutions is called a
strong solution.

At this point,  we introduce a classical solution "in average" of
\eqref{i.1}, \eqref{i.4}. To this end, setting
\begin{equation}\label{c.2}
U(t)=\int\limits_{\Omega}u(x,t)dx,\,\,
U_{0}=\int\limits_{\Omega}u_{0}(x)dx,\,\,
U_{1}=\int\limits_{\Omega}u_{1}(x)dx,\,\, \Phi(t)=\begin{cases}
\int_{\partial\Omega}\varphi(x,t)dx,\quad\quad\text{if}\quad n\geq 2,\\
\varphi(\mathfrak{l}_{2},t)-\varphi(\mathfrak{l}_{1},t),\quad
\text{if}\quad n=1,
\end{cases}
\end{equation}
we make the following definition.
\begin{definition}\label{d2.3} \textit{(Classical Solution "in Average"):}
A function $U=U(t):[0,T]\to\R$ is called a classical solution "in
average" of \eqref{i.1}, \eqref{i.4} if  the function
$$U\in\begin{cases}\C^{1}([0,T]),\quad\text{if}\quad k=1,\\
\C^{2}([0,T]),\quad\text{if}\quad k=2
\end{cases}
$$
is a classical solution of the following Cauchy problem
\begin{equation}\label{c.1}
\begin{cases}
\frac{d^{k}U}{dt^{k}}-a_0(t)U-\mathcal{K}*b_0U=\int_{\Omega}g_{0}(x,t)dx-\Phi(t)-\delta\mathcal{K}*\Phi,\quad
k=1,2,\quad t>0,\\
U|_{t=0}=U_0;\quad \frac{d U}{dt}|_{t=0}=U_{1}\quad\text{if}\quad
k=2.
\end{cases}
\end{equation}
\end{definition}
\begin{remark}\label{r2.0*}
Obviously, any classical solution of \eqref{i.1}, \eqref{i.4} is
a classical solution "in average" of this problem. Moreover, this
 is true for any strong solution of \eqref{i.1}, \eqref{i.4}  having additional regularity $\frac{d^{k}}{dt^{k}}\int_{\Omega}u(x,t)dx\in\C^{k}([0,T]),
 k=1,2.$ The latter holds if, for example, the strong solution of \eqref{i.1}, \eqref{i.4} belongs to the class $\mathcal{H}_1$ if $k=1$
 and to $\mathcal{H}_2$ if $k=2$ (see \eqref{c.00}). Moreover,
one can easily verify that the Cauchy problem \eqref{c.1} follows
from the
 variational formulation of initial-boundary value problem
 \eqref{i.1}, \eqref{i.4}.
\end{remark}

At last, we recall that $u$ is a global solution of \eqref{i.1},
\eqref{i.4}, if $u$  is the solution for any finite $T>0$, while
the local solution means the existence of some $T_{l}>0$ such that
\eqref{i.1}, \eqref{i.4} admits a solution $u$ for all
$t\in[0,T_{l}]$.


\section{Assumptions and Main Results}\label{s2.2}

\noindent We begin to state main hypothesis on the given data in
the model \eqref{i.1}-\eqref{i.4}.
\begin{description}
\item[h1. Ellipticity conditions]  We assume that there exist
positive constants $\varrho_{2}>\varrho_1>0,$ such that
     \begin{equation*}
\varrho_{1}|\xi|^{2}
\leq\sum_{ij=1}^{n}b_{ij}(x,t)\xi_{i}\xi_{j}\leq\varrho_{2}|\xi|^{2}
\quad\text{
   for any}\quad  (x,t,\xi)\in\bar{\Omega}_{T}\times \mathbb{R}^{n}.
   \end{equation*}

    \item[h2. Smoothness of   the coefficients in \eqref{i.1} and \eqref{i.4}] For
    $i,j=1,\ldots,n,$
    there hold
    \begin{equation*}
  a_{0},
  b_{0}\in
    \C([0,T]),\quad
b_{ij}\in
 \C([0,T],\C^{1}(\bar{\Omega})).
    \end{equation*}
             \item[h3. Regularity of the right-hand sides in \eqref{i.1} and \eqref{i.4}]
       \[
 \Phi\in\C([0,T]),\quad
u_{0},u_1\in L^{1}(\Omega), \quad g_0\in\C([0,T],L^{1}(\Omega)).
    \]
 \item[h4. Condition on the memory kernel]
 \[
\mathcal{K}_0(0)\neq 0,\qquad \mathcal{K}_0\in\C([0,T^*])\cap
L^{1}(0,T).
 \]
      \item[h5. Condition on the additional measurement]
    We require that $\psi\in\C^{1}([0,T^{*}])$ if $k=1$, while $\psi\in\C^{2}([0,T^{*}])$ if $k=2$.
    \end{description}
Setting
\begin{equation}\label{2.1}
\c(t)=\delta\Phi(t)-b_{0}(t)\psi(t),\quad F_k(t)=
\int_{\Omega}g(x,t)dx-\frac{d^{k}\psi}{dt^{k}}(t)+a_{0}(t)\psi(t)-\Phi(t),\quad
k=1,2,
\end{equation}
we claim the first main result dealing with only the determination
of $\gamma$.
\begin{theorem}\label{t2.1}
Let $T>0$,  assumptions h1-h5 hold and let
\begin{equation}\label{2.3}
\c(0)\neq 0.
\end{equation}
If, additionally, problem \eqref{i.1}, \eqref{i.4} admits a unique
local classical solution $u$ in $\Omega_{T^{*}}$ satisfying
equality \eqref{i.2} for all $t\in[0,T^{*}]$, then the unknown
parameter $\gamma$ is computed via the formula
\begin{equation}\label{2.4}
\gamma=1-\log_{\lambda}\Big|\underset{t\to
0}{\lim}\frac{F_k(\lambda t)}{F_k(t)}\Big|,\quad k=1,2,
\end{equation}
with any $\lambda\in(0,1).$ Moreover, the reconstruction of
$\gamma$ via the smooth observation $\psi(t),$ $t\in[0,T^*]$,
satisfying h5 is unique.
\end{theorem}
The next result deals with the finding $\gamma$ in the case of a
less regular local solution for \eqref{i.1}, \eqref{i.4}.

\begin{theorem}\label{t2.2}
Let $T>0$ and assumptions h1-h5 along with \eqref{2.3} hold. If,
additionally, problem \eqref{i.1}, \eqref{i.4} admits a unique
local strong solution $u$ in $\Omega_{T^{*}}$ having additional
regularity
$\frac{d^{k}}{dt^{k}}\int_{\Omega}u(x,t)dx\in\C^{k}([0,T*]),$
$k=1,2,$ and satisfying equality \eqref{i.2} for all
$t\in[0,T^{*}]$, then the unknown parameter $\gamma$ is computed
via the formula \eqref{2.4}. Besides, the reconstruction of
$\gamma$ via $\psi(t),$ $t\in[0,T^*]$, satisfying h5 is unique.
\end{theorem}
\begin{remark}\label{r2.0}
As an important comment, it is interesting to observe that our
approach admits
 the kernel $\mathcal{K}_0$
being also dependent on the unknown parameter $\gamma$ and,
accordingly, be unknown too. Indeed,  Theorems
\ref{t2.1}-\ref{t2.2}  require only smoothness of $\mathcal{K}_0$
and its nonvanishing at $t=0$ and,  moreover,   the formula
\eqref{2.4} does not contain $\mathcal{K}_0$ at all. The examples
of such kernels are given in Example \ref{e2.1}.
\end{remark}
\begin{example}\label{e2.1}
The following are simple examples of the kernel $\mathcal{K}_0$
satisfying h4:
\[
\mathcal{K}_{0,1}=\frac{e^{-at}\cos(bt)}{\Gamma(1/2)},\quad
\mathcal{K}_{0,2}=\frac{c
a^{1-\gamma}e^{-at}}{\Gamma(1-\gamma)},\quad \mathcal{K}_{0,3}=\pm
E_{1-\gamma,1-\gamma}(-d t^{1-\gamma}).
\]
with $a>0$, $ b\in\R$, $c\in\R\backslash\{0\}$ and $d>0$. Clearly,
two last kernels depend also on unknown parameter $\gamma$, but
nevertheless they meet requirements h4. Indeed, for any
$\gamma\in(0,1)$, $\mathcal{K}_{0,2},$ $\mathcal{K}_{0,3}$ belong
to $\C([0,T])$ with any positive $T$ and, besides,
\[
\mathcal{K}_{0,2}(0)=\frac{c a^{1-\gamma}}{\Gamma(1-\gamma)}\neq
0,\qquad \mathcal{K}_{0,3}=\frac{\pm 1}{\Gamma(1-\gamma)}\neq 0.
\]
Thus,  these kernels are admissible to our theory and the
parameter $\gamma$ can be found via \eqref{2.4}, as that will be
demonstrated in Section \ref{s7.2}. At last, we notice, that these
kernels are significant in the theory of materials with memory.
\end{example}
\begin{remark}\label{r2.0**}
It is worth noting that the regularity of the given functions
required in Theorems \ref{t2.1}-\ref{t2.2} is not sufficient for
the existence of a local classical or strong solution to problem
\eqref{i.1}, \eqref{i.4}. Thus, in spite of more general (in
applicability) character of Theorems \ref{t2.1}-\ref{t2.2}, these
results are conditional, and the requirement of a local classical
or strong solvability to the direct problem means, in fact, an
implicit conditions on the given data in the model. However, this
lack is avoided in our next claims in this and next two sections
via making stronger conditions on the given functions, which
provide the unique classical or strong solvability of \eqref{i.1}
and \eqref{i.4}.
\end{remark}
We complete this section with finding the couple $(\gamma,u)$,
where $u$ is a global classical solution "in average" of
\eqref{i.1}, \eqref{i.4} with $\mathcal{K}$ given by \eqref{i.3}.
\begin{theorem}\label{t2.3}
Let $T>0$ be finite, $\partial\Omega$ be Lipschitz, and
assumptions h1-h5 along \eqref{2.3} hold. Then, inverse problem
\eqref{i.1}-\eqref{i.4} has a unique solution $(\gamma,u)$, where
$\gamma$ is computed via the formula \eqref{2.4},
 and $u$
 is a
unique (global) classical  solution "in average" of
\eqref{i.1},\eqref{i.4} with $\mathcal{K}$ given by \eqref{i.3}.
Moreover, the solution $U(t)=\int_{\Omega}u(x,t)dx$ satisfies
\eqref{i.2} for each $t\leq T^*,$ and
\begin{equation}\label{2.5}
\|U\|_{\C^{k}([0,T])}\leq C_0\cdot
\begin{cases}
[\|g_{0}\|_{\C([0,T],L^1(\Omega))}+\|\Phi\|_{\C([0,T])}+\|u_0\|_{L^1(\Omega)}],\qquad\qquad\qquad\text{if}\quad
k=1,\\
[\|g_{0}\|_{\C([0,T],L^1(\Omega))}+\|\Phi\|_{\C([0,T])}+\|u_0\|_{L^1(\Omega)}+\|u_1\|_{L^1(\Omega)}],\quad\text{if}\quad
k=2,
\end{cases}
\end{equation}
where the positive quantity $C_0$ depends only on $T$ and the
corresponding norms of $a_0,b_0$ and $\mathcal{K}$.
\end{theorem}
\begin{lemma}\label{l2.1}
If, additionally to the assumptions of Theorem \ref{t2.3}, we
require a more regular observation and  given functions:
\begin{equation}\label{2.a}
\psi\in\C^{k+\beta}([0,T^*]), \, k=1,2,\,\Phi,
a_0,b_0\in\C^{\beta}([0,T]), \,
b_{ij}\in\C^{\beta}([0,T],\C^{1}(\bar{\Omega})),\,
g_0\in\C^{\beta}([0,T], L^{1}(\Omega))
\end{equation}
with some  $\beta\in(0,1),$ then the results of Theorem \ref{t2.3}
hold. Besides, the solution $U\in\C^{k+\beta_0}([0,T_0])$,
$k=1,2,$ satisfies the estimate
\begin{align}\label{2.6}\notag
\|U\|_{\C^{k+\beta_0}([0,T_0])}&\leq C_0
[[\|g_{0}\|_{\C^{\beta}([0,T],L^1(\Omega))}+\|\Phi\|_{\C^{\beta}([0,T])}+\|u_0\|_{L^1(\Omega)}+(k-1)\|u_1\|_{L^1(\Omega)}]
\\
&\equiv C_0\mathcal{R}(g_0,\Phi,u_0, (k-1)u_1)
\end{align}
with $\beta_0\in(0,\min\{\beta,1-\gamma\}]$ and any positive
$T_0\leq T^*$.
\end{lemma}
\begin{remark}\label{r2.4}
It is apparent that this lemma provides the certain asymptotic
behavior of $U$ at $t=0$ (see Section \ref{s3.5}), which in turn
allows us to analyze the noisy influence on the computations in
Section \ref{s5} and to select the proper basis in the numerical
reconstruction of $\gamma$ being carried out in Section \ref{s7}.
\end{remark}
The proof of Theorems \ref{t2.1}-\ref{t2.3} along with Lemma
\ref{l2.1} is given in Section \ref{s3}, while next two sections
are devoted to discussion of the existence of more regular
solutions in IP \eqref{i.1}-\eqref{i.4}.


\section{More Regular Solutions of IP in the Case of Parabolic Equation \eqref{i.1}}\label{sp}
In this section, we establish the existence of more regular
solutions for IP \eqref{i.1}-\eqref{i.4} if $k=1$. Namely, we
focus on the existence of

\noindent(i) a global classical solution $u$ of the direct problem
\eqref{i.1}, \eqref{i.4};

\noindent(ii) a global strong solution $u$ belonging to
$\mathcal{V}_{q}^{2,1}(\Omega_T)$ with $q>n+2$.

\noindent $\bullet$ At this point, we begin to state main
hypothesis on the given data in the model \eqref{i.1}-\eqref{i.4}
in the case $k=1$, which in turn provide the global classical
solvability in the corresponding direct problem.

\begin{description}
    \item[h6. Smoothness of   the coefficients in \eqref{i.1} and \eqref{i.4}] For
    $i,j=1,\ldots,n,$  and $\alpha\in(0,1),$ we assume that
   $
  a_{0},
  b_{0}\in
    \C^{\frac{\alpha}{2}}([0,T]),$ and $
b_{ij}\in
 \C^{1+\alpha,\frac{1+\alpha}{2}}(\bar{\Omega}_{T})$.

             \item[h7. Regularity of the right-hand sides] We
             require
       \[
 \varphi\in\C^{1+\alpha,\frac{1+\alpha}{2}}(\partial\Omega_{T}),\quad
u_{0}\in C^{2+\alpha}(\bar{\Omega}), \quad
g_0\in\C^{\alpha,\frac{\alpha}{2}}(\bar{\Omega}_{T}).
    \]
  \item[h8. Compatibility condition] For every
         $x\in\partial\Omega$ at the initial time
     $t=0$, there holds
       \begin{equation*}
\mathcal{N}u_{0}(x)|_{t=0}=\varphi(x,0).
    \end{equation*}
    \item[h9. Condition on the additional measurement]
    We require that $\psi\in\C^{1+\alpha}([0,T^{*}])$.
    \end{description}
Next, setting
\[
\mathcal{R}_0:=\mathcal{R}_0(g_0,\varphi,u_0)=\|g_0\|_{\C^{\alpha,\alpha/2}(\bar{\Omega}_{T})}+\|\varphi\|_{\C^{1+\alpha,\frac{1+\alpha}{2}}(\partial\Omega_T)}
+\|u_0\|_{\C^{2+\alpha}(\bar{\Omega})},\]
 we claim the following.
\begin{theorem}\label{t3.1}
Let $k=1$, and let assumptions h1,h4, h6-h9 and \eqref{2.3} hold.
Then, there is a unique solution $(\gamma,u)$ of the inverse
problem \eqref{i.1}-\eqref{i.4},
 where $\gamma$ is computed via the formula \eqref{2.4}
 and
$u\in\C^{2+\alpha,\frac{2+\alpha}{2}}(\bar{\Omega}_{T})$ is a
unique global classical  solution of \eqref{i.1},\eqref{i.4} with
$\mathcal{K}$ given by \eqref{i.3}. Moreover, the solution $u$
satisfies \eqref{i.2} for each $t\leq T^*$, and
\[
\|u\|_{\C^{2+\alpha,\frac{2+\alpha}{2}}(\bar{\Omega}_{T})}\leq
C\mathcal{R}_0(g_0,\varphi,u_0)\quad\text{and}\quad
\|U\|_{\C^{1+\frac{\alpha}{2}}([0,T_0])}\leq
C|\Omega|\mathcal{R}_0(g_0,\varphi,u_0)\quad \forall\,
T_{0}\in(0,T],
\]
where the  positive $C$ depends only on $T$, $|\Omega|$,  the
corresponding norms of the coefficients and the memory kernel
$\mathcal{K}$.
\end{theorem}
\begin{remark}\label{r3.0}
It is worth noting that, in contrary to Lemma \ref{l2.1}, this
theorem provides the H\"{o}lder regularity of $U_{t}$ with
$\alpha$ being independent on $\gamma$.
\end{remark}
\begin{remark}\label{r2.2}
Thanks to h7 and h8,  the inequality $\c(0)\neq 0$ may be
rewritten in  terms of the function $u_0$. Indeed, taking into
account the compatibility condition h8 and appealing to the
smoothness of $\varphi$ and $u_0$ (see h7), we arrive at the
equality
\[
\Phi(0)=\int_{\partial\Omega}\mathcal{N}u_0(x)|_{t=0}dx,
\]
which in turn leads to
\[
\c(0)=\delta\int_{\partial\Omega}\mathcal{N}u_0(x)|_{t=0}dx-b_0(0)\int_{\Omega}u_0(x)dx.
\]
Thus, collecting this equality with \eqref{2.3}, we end up with
the equivalence
\begin{equation*}\label{2.3*}
\c(0)\neq 0\qquad\Longleftrightarrow\qquad \quad
\delta\int_{\partial\Omega}\mathcal{N}u_0(x)|_{t=0}dx-b_0(0)\int_{\Omega}u_0(x)dx\neq
0.
\end{equation*}
In particular, the latter prohibits the  option $u_0\equiv 0$ in
$\bar{\Omega}$. Moreover, in the case of $\delta=0$, condition
\eqref{2.3} means that $ b_0(0)\neq 0$ and $
\int_{\Omega}u_0(x)dx\neq 0.$
\end{remark}

\noindent $\bullet$ Our next result deals with the existence of  a
strong solution for the  direct problem  \eqref{i.1}, \eqref{i.4}
(with $k=1$). To this end, we first relax  assumptions on the
regularity of the right-hand sides.
\begin{description}
    \item[h10. Low regularity of the right-hand sides in \eqref{i.1} and
    \eqref{i.4}] For $q\geq \max\{2n+1,n+2\},$ we require that
\[
 \varphi\in\mathcal{W}_q^{1-\frac{1}{q},\frac{1}{2}-\frac{1}{2q}}
(\partial\Omega_T),\quad u_{0}\in W^{2-\frac{2}{q},q}(\Omega),
\quad g_0\in\C([0,T],L^q(\Omega)).
    \]
\end{description}
Next, denoting
\begin{align*}
\mathcal{R}_1&:=\mathcal{R}_1(g_0,\varphi,u_0)=\|g_0\|_{L^q(\Omega_T)}+\|\varphi\|_{\mathcal{W}_q^{1-\frac{1}{q},\frac{1}{2}-\frac{1}{2q}}
(\partial\Omega_T)}
+\|u_0\|_{W^{2-\frac{2}{q},q}(\Omega)},\\
\mathcal{R}_2&:=\mathcal{R}_2(g_0,\varphi,u_0)=\|g_0\|_{\C^{\frac{\alpha}{2}}([0,T],L^q(\Omega))}+\|\varphi\|_{\C^{\frac{1+\alpha}{2}}([0,T],
W^{1-\frac{1}{q},q}(\partial\Omega))}+\|u_0\|_{W^{2-\frac{2}{q},q}(\Omega)},
\end{align*}
we claim.
\begin{theorem}\label{t3.2}
Let $k=1$, $\delta=1$ and $q\geq \max\{2n+1,n+2\}$. Then, under
assumptions h1,h4-h6,h8-h9 and \eqref{2.3}, the inverse problem
\eqref{i.1}-\eqref{i.4} admits a unique solution $(\gamma,u),$
where $\gamma$ is computed via \eqref{2.4} and $u$ is a unique
global strong solution of the direct problem
\eqref{i.1},\eqref{i.4} with $\mathcal{K}$ given by \eqref{i.3}.
Moreover, there are estimates
\begin{align}\label{m.e}\notag
&\|u\|_{\mathcal{V}^{2,1}_q(\Omega_T)}+\|D_x
u\|_{\C^{\beta_1,\frac{\beta_1}{2}}(\bar{\Omega}_{T})}+\|
u\|_{\C^{l,\frac{l}{2}}(\bar{\Omega}_T)}\leq
C\mathcal{R}_1(g_0,\varphi,u_0),\\
& \|U\|_{\C^{1}([0,T])}\leq
C[\|g_0\|_{\C([0,T],L^q(\Omega))}+\|\varphi\|_{\mathcal{W}_q^
{1-\frac{1}{q},\frac{1}{2}-\frac{1}{2q}}(\partial\Omega_T)}+\|u_0\|_{W^{2-\frac{2}{q},q}(\Omega)}],
\end{align}
where $\beta_1\in(0,1-\frac{n+2}{q})$ and
$l\in(0,2-\frac{n+2}{q})$.

If, additionally,
\begin{equation}\label{ad.reg}
 \varphi\in\C^{\frac{1+\alpha}{2}}([0,T], W^{1-\frac{1}{q},q}(\partial\Omega)),\quad
g_0\in\C^{\alpha/2}([0,T],L^q(\Omega)),\quad
a_0,b_0\in\C^{\alpha/2}([0,T])
    \end{equation}
with $\alpha\in(0,1)$, then $\frac{d
U}{dt}\in\C^{\beta^*}([0,T^*])$ with
$\beta^{*}\in(0,\min\{1-\gamma,\frac{\alpha}{2}\})$ and
\begin{equation}\label{m.e*}
\|U\|_{\C^{1+\beta^*}([0,T^*])}\leq C
\mathcal{R}_2(g_0,\varphi,u_0).
\end{equation}
Here the  positive $C$ depends only on $T$, $|\Omega|$ and the
corresponding norms of the coefficients and the memory kernel.
\end{theorem}

In the case of $\delta=0$, we focus only on the inverse problem
\eqref{i.1}-\eqref{i.4} with
$\gamma\in\Big(0,\frac{1}{2}+\frac{1}{2q}\Big)$.
\begin{theorem}\label{t3.3}
Let $k=1$, $\delta=0,$ and $q>\max\{n+2,2n+1\}$, $\varphi\equiv
0,$ and let assumptions h1,h2,h4,h6, h8-h10 and \eqref{2.3} hold.
If, additionally, $\mathcal{K}_0\in\C^{1}([0,T]),$
$b_{ij}\in\C^{1}(\bar{\Omega}_T),$ $i.j=1,...,n,$ then the inverse
problem \eqref{i.1}-\eqref{i.4}  admits a unique solution
$(\gamma,u),$ where $\gamma\in
\Big(0,\frac{1}{2}+\frac{1}{2q}\Big)$ is computed via \eqref{2.4}
and $u$ is a unique global strong solution of the direct problem
\eqref{i.1},\eqref{i.4} with $\mathcal{K}$ given by \eqref{i.3}.
Moreover,  the estimates \eqref{m.e}, \eqref{m.e*} hold.

If, additionally, \eqref{ad.reg} holds, then
$U\in\C^{1+\beta^{*}}([0,T])$ satisfies \eqref{m.e*} with
$\beta^{*}\in(0,\min\{\frac{1}{2}-\frac{1}{2q},\frac{\alpha}{2}\})$
and $T$ instead of $T^*,$ where the positive $C$ depends only on
$T$, $|\Omega|$ and the corresponding norms of the coefficients
and the memory kernel.
\end{theorem}

The verification of Theorems \ref{t3.1}- \ref{t3.3} is carried out
 in Section \ref{spv}.


\section{More Regular Solution of \eqref{i.1}-\eqref{i.4} in the case of the hyperbolic equation}\label{sh}
Here, we focus on a unique solution $(\gamma,u)$ of
\eqref{i.1}-\eqref{i.4} with $k=2$, where $u$ is a unique strong
solution of the direct problem \eqref{i.1}, \eqref{i.4} belonging
to the class $\mathcal{H}_2$ (see \eqref{c.00}). Here we analyze
this problem when the Neumann boundary condition does not contain
 memory terms, that is $\delta=1$ in  \eqref{i.4}.
 Now we start to state main assumptions on the given
data in the model in the case of homogenous Neumann boundary
condition ($\varphi\equiv 0$).
\begin{description}
\item[h11. Assumptions on the coefficients in the operators] For
$i,j=1,2,...,n,$ we require that $b_{ij}=b_{ij}(x)=b_{ji}(x)$
satisfy h1 and, besides, $ b_{ij}\in\C^{2}(\bar{\Omega}),$ $
a_0,b_0\in\C^{1}([0,T]). $

\item[h12. Regularity of the right-hand side] We assume that
\[
\varphi\equiv 0,\quad g_0\in\C^{1}([0,T],L^{2}(\Omega)),\quad
u_0\in W^{2,2}(\Omega),\quad u_1\in W^{1,2}(\Omega).
\]
\item[h13. Conditions on the memory kernel] We assume that
$\mathcal{K}_0$ meets requirement h4 and, besides,
\[
\mathcal{K}\in L^{1}(0,+\infty), \quad
\int_{0}^{+\infty}\mathcal{K}(s)ds>-1,\quad \int_{t}^{+\infty}
-\mathcal{K}(s)ds\quad\text{is of positive type}.
\]
\end{description}

Setting
\[
\mathcal{R}_3:=\mathcal{R}_3(g_0,u_0,u_1)=\|g_0\|_{\C^{1}([0,T],L^2(\Omega))}+\|u_0\|_{W^{2,2}(\Omega)}+\|u_1\|_{W^{1,2}(\Omega)},
\]
we claim the following.
\begin{theorem}\label{tsh.1}
Let $T>0$ be finite, $\delta=1,$ $k=2,$ and let
 assumptions h5, h8, h11-h13 and \eqref{2.3} hold. Then, inverse
problem \eqref{i.1}-\eqref{i.4} has a unique solution $(\gamma,u)$
with $\gamma$ being computed via the formula \eqref{2.4} and
$u\in\mathcal{H}_2$
 being a unique global strong solution
of the direct problem \eqref{i.1},\eqref{i.4} with $\mathcal{K}$
given by \eqref{i.3}. Moreover, the following estimates hold:
\begin{equation}\label{13.1}
\|u\|_{\mathcal{H}_2}\leq
C\mathcal{R}_3(g_0,u_0,u_1)\quad\text{and}\quad
\Big\|\int_{\Omega}u(x,\cdot)dx\Big\|_{\C^{2}([0,T])}\leq
C\sqrt{|\Omega|}\mathcal{R}_3(g_0,u_0,u_1),
\end{equation}
where the positive $C$ depends only on $T,$ $|\Omega|$ and the
corresponding norms of the coefficients and the memory kernel.
\end{theorem}
\begin{remark}\label{rsh.1}
It is worth noting that two last requirements on the memory kernel
stated in h13 contain unknown parameter $\gamma$. In Subsection
\ref{s13.4}, we discuss the examples of $\mathcal{K}_0$ and the
sufficient conditions on this kernel which provide h13 for any
$\gamma\in(0,1)$.
\end{remark}

Regarding the case of inhomogeneous Neumann boundary condition in
\eqref{i.4} (i.e. $\varphi\neq 0$), we first  set
\begin{align*}
\mathcal{H}_3&=\C([0,T],W^{3/2,2}(\partial\Omega))\cap\C^{1}([0,T],W^{1/2,2}(\partial\Omega))\cap
\C^{2}([0,T],L^{2}(\partial\Omega)),\\
\mathcal{R}_{4}&=\mathcal{R}_4(g_0,\varphi,u_0,u_1)=\|g_0\|_{\C^{2}([0,T],L^2(\Omega))}+\|g_0\|_{\C([0,T],W^{1,2}(\Omega))}\\&
+\|\varphi\|_{\mathcal{H}_3}+\|u_0\|_{W^{3,2}(\Omega)}+\|u_1\|_{W^{2,2}(\Omega)},
\end{align*}
and then  make additional requirements.
\begin{description}
\item[h14. Additional regularity of the given functions] We assume
that $b_{ij}\in\C^3(\bar{\Omega}),$ $i,j=1,..,n,$
\[
g_0\in \C^{2}([0,T],L^2(\Omega))\cap
\C([0,T],W^{1,2}(\Omega)),\quad u_0\in W^{3,2}(\Omega),\quad
u_1\in W^{2,2}(\Omega),\quad \varphi\in\mathcal{H}_3,
\]
and, besides,
\[
\mathcal{N}u_1=\frac{\partial \varphi}{\partial t}\Big|_{t=0}\quad
\text{on}\quad \partial\Omega.
\]
\end{description}
\begin{theorem}\label{tsh.2}
Let $T>0$ be finite, $\delta=1,$ $k=2,$ and let assumptions
\eqref{2.3}, h1, h5, h11, h13 and h14 hold. Then the inverse
problem \eqref{i.1}-\eqref{i.4} has a unique solution $(\gamma,u)$
with $\gamma$ being computed via \eqref{2.4} and $u\in
\mathcal{H}_2$ being a unique strong solution of \eqref{i.1},
 \eqref{i.4}. Moreover, there hold
\begin{equation}\label{13.3}
\|u\|_{\mathcal{H}_2}\leq
C\mathcal{R}_4(g_0,\varphi,u_0,u_1),\qquad
\Big\|\int_{\Omega}u(x,\cdot)dx\Big\|_{\C^{2}([0,T])}\leq
C\sqrt{|\Omega|}\mathcal{R}_4(g_0,\varphi,u_0,u_1),
\end{equation}
where the positive $C$ depends only on $T,$ $|\Omega|$ and the
corresponding norms of the coefficients and the memory kernel.
\end{theorem}
The verification of Theorems \ref{tsh.1} and \ref{tsh.2} are
carried out in Section \ref{s13}.


\section{Proof of Theorems \ref{t2.1}-\ref{t2.3} and Lemma \ref{l2.1}}\label{s3}

\noindent To verify these claims, we will exploit the following
strategy. At first, we obtain the explicit formula (similar to
\eqref{2.4}) linking the order $\gamma$ and the local classical
solution $v=v(t)$ of the following Cauchy problem to the ordinary
differential equations with a convolution term,
\begin{equation}\label{3.1}
\begin{cases}
\frac{d^k v}{
dt^k}+c_0(t)\frac{dv}{dt}+c_1(t)v(t)+\mathcal{K}*(c_2
v+g)=f_0(t)+f(t,v),\quad t>0,\quad k=1,2,\\
v(0)=v_0;\quad
 \frac{dv}{dt}(0)=v_1,\quad\text{if}\quad k=2,
\end{cases}
\end{equation}
where $f_0,f,g$ are given functions, and $c_i=c_i(t)$ are prescribed
coefficients.

\noindent Then, assuming the existence of either a local classical
solution or a local strong solution possessing an additional
regularity (see, e.g., \eqref{c.00}) in \eqref{i.1}, \eqref{i.4}
for $t\in[0,T^*]$, we reduce this direct problem to \eqref{3.1}
with $v=\psi$ and the corresponding right-hand sides and the
coefficients. After that, we utilize the obtained result to
\eqref{3.1} and derive the desired formula \eqref{2.4} for
$\gamma$. These arguments complete  the reconstruction of the
unknown $\gamma$ stated in Theorems \ref{t2.1} and \ref{t2.2}.

 In
order to obtain the analogous results in Theorem \ref{t2.3}, we
will show existence of a unique classical solution  "in average"
to \eqref{i.1} and \eqref{i.4} with any $\mathcal{K}\in
L^{1}(0,T)$.   To this end,  in accordance with Definition
\ref{d2.3}, we consider the corresponding Cauchy problem like
\eqref{3.1} for the linear equation (i.e. $f\equiv 0$). As a
result, we obtain the solvability of the inverse
 problem \eqref{i.1}-\eqref{i.4}, which is established in Theorem \ref{t2.3}.

As for uniqueness of finding $\gamma$ or $(\gamma,u)$  stated in
Theorems \ref{t2.1}-\ref{t2.3}, the previous step guarantees the
unique classical solvability  "in average" of the direct problem
for each given $\gamma\in(0,1)$. As for the unique reconstruction
of $\gamma$ via a nonlocal smooth measurement
$\psi\in\C^{k}([0,T^*])$, $k=1,2,$ this fact is verified with
arguing by contradiction. Thus, this completes the proof of
Theorems \ref{t2.1}-\ref{t2.3}.

Finally, under certain assumptions on the coefficients and the
right-hand sides in \eqref{i.1}, \eqref{i.4}, we obtain more
regular solutions than it is prescribed by the classical
solvability "in average" (see Lemma \ref{l3.9} below). The latter
provides the certain asymptotic behavior of the solution for $t\ll
T^*$.

Finally, the verification of Lemma \ref{l2.1} is a simple
consequence  of Theorem \ref{t2.3} and Lemma \ref{l3.9}, the
latter provides belonging classical solution "in average" to the
corresponding H\"{o}lder classes.


\subsection{Explicit formula linking $\gamma$ and  $v$ in \eqref{3.1}}\label{s3.1}
First we state the main assumptions on the  data in \eqref{3.1}.
\begin{description}
\item[h15. Conditions on the coefficients in \eqref{3.1}] We
assume that for all $i=0,1,2,$ $c_i\in\C([0,T])$. Besides, if
$k=1$, there holds
\[
sgn\,(1+c_0(t))\neq 0\qquad \text{for all}\quad t\in[0,T].
\]
\item[h16. Regularity of the given functions in \eqref{3.1}] We
require $ f_0,g\in\C([0,T]),$ $ f\in\C([0,T],\R). $
\end{description}
\begin{lemma}\label{l3.1}
Let $T>0$ be given, a summable  $\mathcal{K}$ have the form
\eqref{i.3}, and let assumptions h4, h15, h16 hold. Assume that a
unique solution $v$ of \eqref{3.1}  in $[0,T]$ is a local
classical solution in $[0,T^*]$ and $v\in\C^{k}([0,T^*])$.
 If
\begin{equation}\label{3.2}
c_2(0)v_0+g(0)\neq 0,
\end{equation}
then the equality
\begin{equation}\label{3.3}
\gamma=1-\log_{\lambda}\Big|\underset{t\to
0}{\lim}\frac{\mathfrak{F}_{k}(\lambda
t)}{\mathfrak{F}_{k}(t)}\Big|,\quad k=1,2,
\end{equation}
holds for any $\lambda\in(0,1),$ where
\[
\mathfrak{F}_{k}=f_0(t)+f(t,v)-\frac{d^k
v}{dt^k}-c_0(t)\frac{dv}{dt}-c_1(t)v(t),\qquad k=1,2.
\]
\end{lemma}
\begin{remark}\label{r3.1}
We observe that conditions on the regularity of the given
functions and on the nonlinearity stated in h16 do not provide, in
general, the (local) classical solvability of the Cauchy problem
\eqref{3.1} in $[0,T^*]$. Nevertheless, these assumptions are
enough to prove Lemma \ref{l3.1}. Moreover, in Section \ref{s3.3},
we will specify some additional requirements on the given
functions which guarantee the desired classical solvability along
with the corresponding regularity.
\end{remark}

The main technical tool used to verify  Lemma \ref{l3.1} is
\cite[Lemma 3.2 and Remark 3.3]{HPV}, which is reported here below
in a particular form tailored for our aims.
\begin{lemma}\label{l3.0}
Let $T>0$ be arbitrary but finite and let
$\mathrm{f}=\mathrm{f}(t):[0,T]\to\R$ and
$\mathrm{k}=\mathrm{k}(t):[0,T]\to \R $ be continuous functions
satisfying the relations
\[
\mathrm{f}(0)\neq 0\quad\quad\text{and}\quad\quad \mathrm{k}(0)\neq
0.
\]
Then for $
G(t)=\int_{0}^{t}(t-\tau)^{-\gamma}\mathrm{k}(t-\tau)\mathrm{f}(\tau)d\tau
$ and for any $\lambda\in(0,1)$ and $t\in[0,T]$,  there are the
equalities
\[
\frac{G(\lambda t)}{G(t)}
=\frac{\lambda^{1-\gamma}\int_{0}^{1}(1-\tau)^{-\gamma}\mathrm{k}(\lambda
t-\lambda t\tau)\mathrm{f}(\lambda t\tau)d\tau}
{\int_{0}^{1}(1-\tau)^{-\gamma}\mathrm{k}( t-
t\tau)\mathrm{f}(t\tau)d\tau} \quad\text{and}\quad
\gamma=1-\log_{\lambda}\Big|\underset{t\to 0}{\lim}\frac{G(\lambda
t)}{G(t)}\Big|.
\]
\end{lemma}
\noindent\textit{Proof of Lemma \ref{l3.1}.} The regularity of the
given functions (see h15, h16) along with the smoothness of a
solution $v$ on $[0,T^*]$ allow us to conclude that $
\mathfrak{F}_{k}\in\C([0,T^*]),$ $ c_2v+g\in\C([0,T^*]). $ In
light of this fact and inequality \eqref{3.2}, we may apply Lemma
\ref{l3.0} with $ \mathrm{f}=c_2v+g,$ $G=\mathfrak{F}_k,$ $
\mathrm{k}=\mathcal{K}_0 $  to \eqref{3.1} and, thus,  end up with
the desired result.\qed


\subsection{Verification of formula \eqref{2.4}}\label{s3.2}

\noindent First, we obtain \eqref{2.4} in the case of Theorem
\ref{t2.1}, that is under the existence of a local classical
solution of \eqref{i.1}, \eqref{i.4}. Obviously, regularity
\eqref{c.0} allows us to integrate equation \eqref{i.1} over
$\Omega$ and  then, employing \eqref{i.2} along with \eqref{i.4}
(satisfying in the classical sense), to derive
\begin{equation}\label{3.7}
\begin{cases}
\frac{d^{k}\psi}{dt^{k}}-a_0(t)\psi+\mathcal{K}*(\delta
\Phi-b_0\psi)=\int_{\Omega}g_0(x,t)dx-\Phi(t)\qquad \text{for all
positive}\quad
t<T^*,\\
\psi(0)=\psi_0;\quad
\frac{d\psi}{dt}(0)=\psi_1,\qquad\text{if}\quad k=2,
\end{cases}
\end{equation}
where we put
\[
\psi_0=\int_{\Omega}u_0(x)dx,\qquad \psi_1=\int_{\Omega}u_1(x)dx.
\]
Thanks to the regularity of $u$, we easily conclude that
$\psi\in\C^{k}([0,T^*]),$ $k=1,2$. Thus, we have reduced
\eqref{i.1}, \eqref{i.4} to the Cauchy problem \eqref{3.1} with
\begin{align*}
v&=\psi,\quad v_0=\psi_0,\quad v_1=\psi_1,\quad
f_0=\int_{\Omega}g_0(x,t)dx-\Phi,\\ f&\equiv0,\quad
g=\delta\Phi,\quad c_2=-b_0,\quad c_1=-a_0,\quad c_0=0.
\end{align*}
In fine, assumptions on the given functions stated in Theorem
\ref{t2.1} tell us that all requirements of Lemma \ref{l3.1} are
satisfied and, hence,  \eqref{3.3} with $\mathfrak{F}_k=F_k$,
$k=1,2,$ ends up with the desired  formula \eqref{2.4}  in the
case of Theorem \ref{t2.1}.

 It is worth noting that, if
 $u$ is a local strong solution of \eqref{i.1},
\eqref{i.4} having an additional regularity $\frac{d^k
U}{dt^k}\in\C^{k}([0,T^*]),$ $k=1,2,$ then the previous arguments
providing  Theorem \ref{t2.1} allow us to obtain the formula
\eqref{2.4} in this case of Theorem \ref{t2.2}.

Coming to  Theorem \ref{t2.3}, we first assume additionally the
existence of a local classical solution "in average" of
\eqref{i.1}, \eqref{i.4} for $t\in[0,T^*]$ and, then,  Lemma
\ref{l3.1} immediately arrives at formula \eqref{2.4}. In order to
obtain the same result in a general case, we are left to show the
unique classical solvability "in average" of \eqref{i.1},
\eqref{i.4} for any $\mathcal{K}\in L^{1}(0,T)$, which will be
carried out in next subsection.


\subsection{Classical solvability "in average" of \eqref{i.1}, \eqref{i.4}}\label{s3.3}

In light of Definition \ref{d2.3}, we need to prove the existence
of a unique smooth solution of the Cauchy problem \eqref{c.1},
which will mean the one-valued classical solvability "in average"
of
 \eqref{i.1},
\eqref{i.4}. To this end, introducing the functions
\begin{align*}
G_0(t)&=\int_{\Omega}g_0(x,t)dx-\Phi(t),\quad w_k(t)=\begin{cases}
U_0+t[G_0(0)+a_0(0)U_0],\qquad\qquad
k=1,\\
 U_0+U_1 t+\frac{t^{2}}{2}[G_0(0)+a_0(0)U_0],\quad k=2,
\end{cases}
\\
g_k(t)&=G_0(t)-G_0(0)+a_0(0)[w_k(t)-U_0]+(\mathcal{K}*[b_0w_k-\delta\Phi])(t)+[a_0(t)-a_0(0)]w_k(t),\,
k=1,2,
\end{align*}
we rewrite \eqref{c.1} in the terms of new unknown functions:
\begin{equation}\label{3.10}
V_{1}(t)=U(t)-w_1(t),\quad\quad V_{2}(t)=U(t)-w_2(t),
\end{equation}
as
\begin{equation}\label{3.11}
\begin{cases}
\frac{d^{k}V_k}{dt^{k}}-a_{0}(0)V_{k}=g_{k}(t)+\Lambda_{k}(t,V_k),\quad
k=1,2,\quad t>0,\\
V_{k}(0)=0;\quad \frac{d V_2}{dt}|_{t=0}=0,
\end{cases}
\end{equation}
where we put
\begin{equation}\label{3.12}
\Lambda_{k}(t,V_k)=(\mathcal{K}*b_0
V_k)(t)+[a_0(t)-a_{0}(0)]V_k(t).
\end{equation}
Thus, the solvability of \eqref{c.1} is equivalent to the
one-valued classical solvability of \eqref{3.11}. At this point,
to prove the well-posedness of \eqref{3.11}, we first describe
certain properties of the functions $G_0,$ $w_k$, $g_k$ and the
mapping $\Lambda_k$.
\begin{proposition}\label{p3.6}
Let $T>0$ be finite, and let assumptions h2-h3 hold and
$\mathcal{K}\in L^1(0,T)$. Then, $g_k\in\C([0,T]),$
$w_k\in\C^{\infty}([0,T]),$ $k=1,2,$ and there hold
\begin{align*}
&g_k(0)=0,\qquad w_k(0)=U_0,\quad \frac{d w_2}{dt}=U_1,\\
& \|g_k\|_{\C([0,T])}\leq
C[\|g_0\|_{\C([0,T],L^1(\Omega))}+\|\Phi\|_{\C([0,T])}+|U_0|+(k-1)|U_1|],\\
& \|w_k\|_{\C([0,T])}\leq
C\Big[\int_{\Omega}|g_0(x,0)|dx+|\Phi(0)|+|U_0|+(k-1)|U_1|\Big],
\end{align*}
where the positive $C$ depends only on $T$ and the corresponding
norms of the coefficients $a_0,b_0$ and $L^1-$norm of the memory
kernel $\mathcal{K}$.
\end{proposition}
Clearly, this statement is easily verified  with the
straightforward calculations and utilizing the properties of the
functions $g_0,$ $\Phi$, $u_0$, $u_1$ and $\mathcal{K}$ (see
h2-h3).

Before claiming the next results dealing with the more regular
functions $g_1$ and $g_2$, we need the following properties of a
kernel $\mathcal{K}\in L^1(0,T)$.
\begin{corollary}\label{c5.1}
Let $\mathcal{K}\in L^1(0,T)$ and let
$g\in\C^{l+\alpha,\frac{l+\alpha}{2}}(\bar{\Omega}_{T})$ with some
$\alpha\in(0,1),$ $l=0,1$. Assume that $g(x,0)=0$ for all
$x\in\bar{\Omega}$, then
\[
(\mathcal{K}*g)\in\C^{l+\alpha,\frac{l+\alpha}{2}}(\bar{\Omega}_{T})\qquad\text{and}\quad
(\mathcal{K}*g)|_{t=0}=0\quad\forall\, x\in\bar{\Omega},
\]
and the following estimate
\[
\|\mathcal{K}*g\|_{\C^{l+\alpha,\frac{l+\alpha}{2}}(\bar{\Omega}_{T})}\leq
C\|\mathcal{K}\|_{L^1(0,T)}\|g\|_{\C^{l+\alpha,\frac{l+\alpha}{2}}(\bar{\Omega}_{T})}
\]
holds.
\end{corollary}
\begin{proof}
It is worth noting that this claim in the case of
$g\in\C^{l+\alpha,\frac{l+\alpha}{2}\nu}(\bar{\Omega}_{T})$,
$\nu\in(0,1)$ has been established in \cite[Lemma 4.1]{KPV1}.
Here, recasting step-by-step the arguments (with changing $\nu$ by
$1$) leading to this lemma, we complete with the desired results.
\end{proof}

The next claim deals with the higher regularity of the functions
$g_1$ and $g_2$ in the case of additional assumptions on
$\mathcal{K}$.
\begin{proposition}\label{p3.7}
Let  assumptions h2-h4 hold. If
$g_0\in\C^{\beta}([0,T],L^1(\Omega)),$ $a_0,b_0,
\Phi\in\C^{\beta}([0,T])$ with some   $\beta\in(0,1),$ then

\noindent(i) $g_k\in\C^{\beta}([0,T])$ with $\beta\in(0,1),$ if
 $U_0b_0(0)=\delta\Phi(0);$

\noindent(ii) $g_k\in\C^{\beta}([0,T^*])$ with
$\beta\in(0,1-\gamma],$ if $U_0b_0(0)\neq\delta\Phi(0),$

\noindent and, besides,
\begin{equation}\label{3.13}
\|g_k\|_{\C^{\beta}([0,T_0])}\leq C
[\|g_0\|_{\C^{\beta}([0,T],L^1(\Omega))}+\|\Phi\|_{\C^{\beta}([0,T])}+|U_0|+(k-1)|U_1|],\quad
k=1,2,
\end{equation}
with any positive $T_0\leq T,$ if $U_0b_0(0)=\delta\Phi(0),$ and
$T_0\leq T^*$ otherwise. The  positive $C$ depends only on
$\gamma,$ $T$ and the corresponding norms of $a_0,b_0$ and
$\mathcal{K}_0$.
\end{proposition}
\begin{proof}
The representation of $g_k$ along with the regularity of
$g_0,\Phi$ and $a_0$ tell that, we need only to verify
$\mathcal{K}*b_0w_k\in\C^{\beta}([0,T])$. To this end, we write
\[
(\mathcal{K}*[b_0
w_k-\delta\Phi])(t)=(\mathcal{K}*[b_0w_k-\delta\Phi-b_0(0)U_0+\delta\Phi(0)])(t)+[b_0(0)U_0-\delta\Phi(0)](\mathcal{K}*1)(t).
\]
Next, appealing to Corollary \ref{c5.1}, we easily conclude that
the first term in the right-hand side of this equality belongs to
$\C^{\beta}([0,T])$ with any $\beta\in (0,1)$. Thus, assuming
$b_0(0)U_0=\delta\Phi(0)$, we complete the proof of the statement
in (i). If $b_0(0)U_0\neq \delta\Phi(0),$ then we have
\begin{equation}\label{k.*}
|(\mathcal{K}*1)(t_2)-(\mathcal{K}*1)(t_1)|=\Big|\int_{t_1}^{t_2}\tau^{-\gamma}\mathcal{K}_0(\tau)d\tau\Big|\leq
\frac{\|\mathcal{K}_0\|_{\C([0,T^*])}}{1-\gamma}|t_2-t_1|^{1-\gamma},
\end{equation}
which in turn completes the verification of (ii).
\end{proof}
Our next claim describes the properties of the mapping
$\Lambda_k,$ $k=1,2.$
\begin{lemma}\label{l3.6}
Let $T>0$ be finite, $\mathcal{K}\in L^1(0,T),$ and let assumption
h2 hold. Then  $\Lambda_{1}$ and $\Lambda_{2}$  are linear bounded
operators on $\C([0,T]$) and for any functions
$V,\bar{V}\in\C([0,T])$, there are
\begin{align}\label{3.14}\notag
&\Lambda_k(t,V)|_{t=0}=0,\qquad\quad
\|\Lambda_k(t,V)\|_{\C([0,T])}\leq C\|V\|_{\C([0,T])},\\ &
|\Lambda_k(t,V)-\Lambda_k(t,\bar{V})|\leq
C[\|V-\bar{V}\|_{\C([0,t])}+|V(t)-\bar{V}(t)|]\quad\text{for
any}\quad t\in[0,T],
\end{align}
where the positive $C$  depends only on the norms of $\mathcal{K}$
and $a_0,b_0$.

Moreover, if $V,a_0,b_0\in\C^{\beta}([0,T]),$ $\beta\in(0,1),$ and
$V(0)=0$, then
\[
\Lambda_1(t,V):\C^{\beta}([0,T])\to\C^{\beta}([0,T])\quad\text{and}\quad
\Lambda_2(t,V):\C^{\beta}([0,T])\to\C^{\beta}([0,T])
\]
are linear bounded operators.
\end{lemma}
\begin{proof}
Performing the straightforward calculations and exploiting
representation \eqref{3.12} along with the assumptions on
$\mathcal{K}, V,a_0,b_0,$ we end up with relations \eqref{3.14}.
As for the last statement in this lemma, it follows from Corollary
\ref{c5.1}, and the regularity of the coefficients $a_0,b_0$ and
the properties of the function $V$.
\end{proof}
At this point, based on Propositions \ref{p3.6}-\ref{p3.7} and
Lemma \ref{l3.6}, we aim to prove the one-to-one classical
solvability of \eqref{3.11}.
\begin{lemma}\label{l3.7}
Let $T>0$ be finite, assumptions h2 and h3 hold, and
$\mathcal{K}\in L^1(0,T)$. Then, problem \eqref{3.11} admits a
unique classical solution $V_k\in\C^{k}([0,T]),$ $k=1,2,$ and the
following estimates hold
\[
\|V_k\|_{\C^{k}([0,T])}\leq
C[\|g_0\|_{\C([0,T],L^1(\Omega))}+\|\Phi\|_{\C([0,T])}+\|u_0\|_{L^{1}(\Omega)}+(k-1)\|u_1\|_{L^1(\Omega)}],\quad
k=1,2,
\]
where the positive $C$ depends only on $T$ and the corresponding
norms of $a_0,b_0,$ and $\mathcal{K}$.
\end{lemma}
\begin{proof}
The  direct calculations allow us to rewrite \eqref{3.11} in the
form
\begin{equation}\label{3.15}
V_1=(M_1*g_1)(t)+(M_1*\Lambda_1(\cdot,V_1))(t)\quad\text{and}\quad
V_2=(M_2*g_1)(t)+(M_2*\Lambda_2(\cdot,V_2))(t),
\end{equation}
where
\[
M_1=e^{a_0(0)t}\qquad\text{and}\qquad M_2=\begin{cases}
\frac{\sinh(\sqrt{a_0(0)}t)}{\sqrt{a_0(0)}},\quad
a_0(0)>0,\\
t,\qquad\qquad\qquad a_0(0)=0,\\
\frac{\sin(\sqrt{-a_0(0)}t)}{\sqrt{-a_0(0)}},\quad a_0(0)<0.
\end{cases}
\]

First, we aim to obtain \textit{a priory} estimates of  $V_k$,
$k=1,2,$ and, accordingly,  to show that
 $V_k\in C^{k}([0,T])$. To this end, appealing to \eqref{3.15}, we
 have
 \[
|V_k(t)|\leq
\|g_k\|_{\C([0,T])}\|M_k\|_{\C([0,T])}+C(\mathcal{K}_1*|V_k|)(t),\quad
k=1,2,
 \]
 for all $t\in[0,T]$, where
 \[
C=\|b_0\|_{\C([0,T])}+\|a_0-a_(0)\|_{\C([0,T])},\quad
\mathcal{K}_1=|M_k|*|\mathcal{K}|+|M_k|.
 \]
 Clearly, $\mathcal{K}_1\in L^1(0,T)$, and Gronwall-type
 inequality (see, for example, \cite[Proposition 1]{KV}) ends up
 with the bound
 \begin{equation}\label{3.16}
|V_k(t)|\leq C\|g_{k}\|_{\C([0,T])}\|M_k\|_{\C([0,T])}\quad
\forall \, t\in[0,T],
 \end{equation}
 where the positive quantity $C$ depends only on
 $\|\mathcal{K}\|_{L^1(0,T)},$ $T,$ and $\|a_0\|_{\C([0,T])}, \|b_0\|_{\C([0,T])}$.

 After that, collecting \eqref{3.16} with Proposition \ref{p3.6},
 Lemma \ref{l3.6} and the easily verified relations
\begin{align*}
\frac{d
V_1}{dt}&=g_1+\Lambda_1(t,V_1)+a_0(0)(M_1*g_1)(t)+a_0(0)(M_1*\Lambda_1)(t),\\
\frac{d^2
V_2}{dt^2}&=g_2+\Lambda_2(t,V_2)+a_0(0)(M_2*g_2)(t)+a_0(0)(M_2*\Lambda_2)(t),
\end{align*}
we arrive at the desired bounds for $V_1$ and $V_2$.

Next, we aim to prove the solvability of \eqref{3.11}. To this
end, exploiting Proposition \ref{p3.6} along with Lemma \ref{l3.6}
and applying the Banach contraction principle to \eqref{3.15} on
the space
\[
\mathcal{Y}_{k}=\{V_k\in\C([0,T_{0}]),\quad V_{k}(0)=0\},\qquad
k=1,2,
\]
with sufficiently small $T_0$, we obtain the existence of a unique
(local) classical solution of \eqref{3.15}. After that, accounting
the linearity of $\Lambda_k$ and utilizing \textit{a priory}
estimates \eqref{3.16}, we reiterate this process to the whole
intervals $[iT_0,(i+1)T_0]$ until $T$ is reached. This completes
the proof of Lemma \ref{l3.7}.
\end{proof}

In fact, under smother given functions, problems \eqref{3.11}
admit more regular solutions.
\begin{lemma}\label{l3.8}
Let assumptions of Proposition \ref{p3.7} hold, then problem
\eqref{3.11} admits a unique classical solution
$V_k\in\C^{k+\beta}([0,T_0]),$ $k=1,2,$ with any positive $T_0\leq
T$ and some $\beta\in(0,1),$ if $U_0b_0(0)=\delta\Phi(0)$, and
with any positive $T_0\leq T^*$ and  $\beta\in(0,1-\gamma]$
otherwise. Besides,
\[
\|V_k\|_{\C^{k+\beta}([0,T_0])}\leq C(\|g_0\|_{\C^{\beta}([0,T],
L^1(\Omega))}+\|\Phi\|_{\C^{\beta}(0,T)}+\|u_0\|_{L^{1}(\Omega)}+(k-1)\|u_1\|_{L^1(\Omega)}),\quad
k=1,2,
\]
where, the positive $C$ depends only on the norms of
$\mathcal{K},$ $a_0,b_0$ and $T$.
\end{lemma}
\noindent In fact, this claim is a simple consequence of
Proposition \ref{p3.7} and Lemmas \ref{l3.6}-\ref{l3.7}.

At last, bearing in mind representation \eqref{3.10}, condition
\eqref{2.3} and employing Lemmas \ref{l3.7}-\ref{l3.8} and
Proposition \ref{p3.6}, we end up with the claim.
\begin{lemma}\label{l3.9}
Let $T>0$ be finite, assumptions of Lemma \ref{l3.7} hold, then
problem \eqref{i.1}, \eqref{i.4} admits a unique (global)
classical solution "in average" $U\in\C^{k}([0,T]),$ $k=1,2,$
which satisfies the estimate \eqref{2.5}.

If assumptions of Lemma \ref{l3.8} hold, then \eqref{i.1},
\eqref{i.4} admits a unique (global) classical solution "in
average" belonging to $\C^{k+\beta}([0,T])$ with $\beta\in(0,1)$
if $U_0b_0(0)=\delta\Phi(0)$, and belonging to
$\C^{k+\beta}([0,T^{*}])$ with $\beta\in(0,1-\gamma]$ if
$U_0b_0(0)\neq \delta\Phi(0)$. Moreover, estimate \eqref{2.6}
holds.
\end{lemma}


\subsection{Uniqueness of the reconstruction $\gamma$ and $(\gamma,u)$ in \eqref{i.1}-\eqref{i.4}}\label{s3.4}
To complete the proof of Theorems \ref{t2.1}-\ref{t2.3}, we are
left to verify the uniqueness of a solution in
\eqref{i.1}-\eqref{i.4}. Obviously, Lemma \ref{l3.9} ensures the
uniqueness of a classical solution "in average" of \eqref{i.1},
\eqref{i.4} for each given $\mathcal{K}\in L^{1}(0,T)$. Thus, in
order to finish the proofs of Theorems \ref{t2.1}-\ref{t2.3}, we
should demonstrate the uniqueness of the reconstruction of
$\gamma$ via a smooth nonlocal observation $\psi$ satisfying h5.
\begin{lemma}\label{l3.2}
Let $T>0$ be finite and assumptions of the one of  Theorems
\ref{t2.1}-\ref{t2.3} hold. Then, the reconstruction of the
parameter $\gamma$ in \eqref{i.3} via the smooth observation
\eqref{i.2} in small time interval $t\in[0,T^*]$ satisfying h5 is
unique.
\end{lemma}
\begin{proof}
Here we provide the detail proof  of this claim, if assumptions of
Theorem \ref{t2.3} hold. The remaining cases are analyzed with the
similar arguments. Arguing by contradiction, for the same
right-hand sides, the same $\mathcal{K}_0$, coefficients, and the
observation $\psi$, we assume the existence of two solutions
$(\gamma,u)$ and $(\bar{\gamma},\bar{u})$ to
\eqref{i.1}-\eqref{i.4}. Here,
 $u$ and $\bar{u}$ are classical solution "in average"
of the direct problem \eqref{i.1}, \eqref{i.4}, satisfying the
relations:
\[
\int_{\Omega}u(x,t)dx=\psi(t)=\int_{\Omega}\bar{u}(x,t)dx\qquad\text{for
every}\quad  t\in[0,T^*].
\]
Next, recasting arguments of Section \ref{s3.2}, we end up with
the following equalities for each $t\in[0,T^*]$:
\[
\mathcal{K}_{\gamma}*(\delta\Phi-b_0\psi)=\int_{\Omega}g_0(x,t)dx-\Phi+a_0\psi-
\frac{d^{k}\psi}{dt^{k}}=\mathcal{K}_{\bar{\gamma}}*(\delta\Phi-b_0\psi),
\]
 where we set
\[
\mathcal{K}_{\gamma}=t^{-\gamma}\mathcal{K}_{0}(t),\qquad
\mathcal{K}_{\bar{\gamma}}=t^{-\bar{\gamma}}\mathcal{K}_{0}(t).
\]
Assuming for simplicity that $\bar{\gamma}>\gamma$ and recalling
the definition of $\c(t),$ we deduce that
\begin{equation}\label{3.8}
t^{\bar{\gamma}-\gamma}\int_{0}^{1}(1-z)^{-\gamma}\mathcal{K}_0(t(1-z))\c(tz)dz
= \int_{0}^{1}(1-z)^{-\bar{\gamma}}\mathcal{K}_0(t(1-z))\c(tz)dz.
\end{equation}
At last, bearing in mind the restrictions on $\mathcal{K}_0$ and
$\c$ (see h4 and \eqref{2.3}), we have the inequalities
\[
\underset{t\to
0}{\lim}\,\mathcal{K}_0(t(1-z))=\mathcal{K}_{0}(0)\neq
0,\qquad\quad \underset{t\to 0}{\lim}\,\c(tz)=\c(0)\neq 0,
\]
for any $z\in[0,1]$, which in turn arrive at the relations
\begin{align*}
&\underset{t\to 0}{\lim}\int_{0}^{1}(1-z)^{-\gamma}\mathcal{K}_0(t(1-z))\c(tz)dz=\frac{\c(0)\mathcal{K}_0(0)}{1-\gamma}\neq 0,\\
&\underset{t\to
0}{\lim}\int_{0}^{1}(1-z)^{-\bar{\gamma}}\mathcal{K}_0(t(1-z))\c(tz)dz=\frac{\c(0)\mathcal{K}_0(0)}{1-\bar{\gamma}}\neq
0.
\end{align*}
Passing to the limit in \eqref{3.8} as $t\to 0$ and taking into
account the latter equalities, we deduce that
\[
\frac{\c(0)\mathcal{K}_0(0)}{1-\bar{\gamma}}=0.
\]
That contradicts to  nonvanishing of $\c(0)$ and
$\mathcal{K}_0(0)$ and, hence, this contradiction leads to
$\bar{\gamma}=\gamma$.
\end{proof}


\subsection{Asymptotic Behavior of Solutions of \eqref{3.1} and of \eqref{i.1},
\eqref{i.4}}\label{s3.5}

In this subsection, we discuss asymptotic behaviors of the
solution $v$ for \eqref{3.1} and of $U$ for \eqref{c.1} (that is
for the classical solution "in average" of \eqref{i.1},
\eqref{i.4}), which will play the key role in the numerical
algorithm in Section \ref{s7} and in the analysis of influence of
noise to computation in Section \ref{s5}.

The following two claims concern  the behavior of the function $v$
if $k=1$ and $2$, while the last corollary in this subsection
deals with the asymptotic behavior of the classical solution "in
average" of \eqref{i.1}, \eqref{i.4}.
\begin{corollary}\label{c3.1}
Let $k=1$,  assumptions of Lemma \ref{l3.1} hold, and let
$v\in\C^{1+\beta}([0,T^*]),$ $\beta\in(0,1),$ be a unique local
classical solution of \eqref{3.1}. If
\[
\mathfrak{A}_1:=f_0(0)+f(0,v_0)-c_1(0)v_0\neq 0,
\]
then the following asymptotic representation holds
\begin{equation}\label{3.4}
v(t)=v_0+\frac{\mathfrak{A}_1}{c_0(0)+1}t+o(t)\qquad\text{for
all}\qquad t\ll T^*.
\end{equation}
\end{corollary}
\begin{proof}
This claim is a simple consequence of the following easily
verified equality for any  $t\in[ 0,T^*]$,
\begin{equation}\label{3.5}
v(t)-v(0)=t\frac{dv}{dt}(0)+\int_{0}^{t}\Big[\frac{dv}{d\tau}(\tau)-\frac{dv}{d\tau}(0)\Big]d\tau.
\end{equation}
Indeed, the desired asymptotic will follow from this equality, if
one accounts that $v\in\C^{1+\beta}([0,T^*])$ solves \eqref{3.1}
in the classical sense. Namely, appealing to the smoothness of $v$
and the given functions, we may find $\frac{dv}{dt}|_{t=0}$ from
the equation in \eqref{3.1}
\[
\frac{dv}{dt}\Big|_{t=0}=\frac{\mathfrak{A}_1}{c_0(0)+1}.
\]
At last, collecting this equality with \eqref{3.5} and taking into
account assumptions on $\mathfrak{A}_1$ and $c_0(0)$, we
 complete the proof of this claim.
\end{proof}
The next assertion establishes the similar behavior of $v$ in the
case of \eqref{3.1} with $k=2$.
\begin{corollary}\label{c3.2}
Let $k=2$, and assumptions of Lemma \ref{l3.1} hold. We assume
that $v\in\C^{2}([0,T^*])$ is a unique local classical solution of
\eqref{3.1} with $k=2$. Then
\[
v(t)=v_0+v_1t+o(t)\qquad \forall\, t\ll T^*.
\]
If, in addition,
\[
\mathfrak{A}_2:=f_0(0)+f(0,v_0)-c_1(0)v_0-c_0(0)v_1\neq 0,
\]
and $v\in\C^{2+\beta}([0,T^*])$, $\beta\in(0,1),$ then there holds
\begin{equation}\label{3.6}
v(t)=v_0+v_1 t+\frac{\mathfrak{A}_2}{2}t^{2}+o(t^{2})\qquad
\forall\,  t\ll T^*.
\end{equation}
\end{corollary}
\begin{proof}
The first representation in this claim is a simple consequence of
\eqref{3.5}, where $\frac{dv}{dt}|_{t=0}$ is defined via the
initial condition for $v$. As for the second equality, exploiting
equation in \eqref{3.1} and appealing to nonvanishing
$\mathfrak{A}_2$ and regularity of $v$, we have
\[
\frac{dv}{dt}(t)-\frac{dv}{dt}(0)=t\mathfrak{A}_2+\int_{0}^{t}\Big[\frac{d^2v}{ds^2}(s)-\frac{d^2v}{ds^2}(0)\Big]ds\quad\forall\,
t\in[0,T^*].
\]
Then, collecting this equality with \eqref{3.5}, we end up with
the representation
\[
v(t)=v_0+tv_1+t^{2}\frac{\mathfrak{A}_{2}}{2}+i_1(t)
\quad\text{with}\quad
i_1(t)=\int_{0}^{t}d\tau\int_{0}^{\tau}\Big[\frac{d^2v}{ds^2}(s)-\frac{d^2v}{ds^2}(0)\Big]ds.
\]
Thanks to the regularity of $v$, we obtain the bound
\[
|i_1(t)|\leq Ct^{2+\beta}\Big\langle
\frac{d^2v}{dt^2}\Big\rangle_{t,[0,T^*]}^{(\beta)},
\]
which in turn provides \eqref{3.6} and, hence, completes the proof
of Corollary \ref{c3.2}.
\end{proof}
As for the asymptotic behavior of the classical solution "in
average" of \eqref{i.1}, \eqref{i.4}  for $t\ll T^*,$ we set
\begin{equation}\label{2.2}
\c_1=\int_{\Omega}g(x,0)dx+a_{0}(0)\int_{\Omega}u_0(x)dx-\Phi(0)
\end{equation}
and, exploiting Lemma \ref{l2.1} along with Corollaries \ref{c3.1}
and \ref{c3.2}, we end up with the following two statements.
 \begin{lemma}\label{l3.4}
Let $T>0$ be finite, $k=1,$ and let the assumptions h1-h5 along
with \eqref{2.a} hold. If, additionally, $ \c_1\neq 0, $ then
$U(t)=\int_{\Omega}u(x,t)dx$ admits the following asymptotic
representation for any $t\ll T^*$,
\[
u(t)=U_0+\c_1 t+o(t).
\]
 \end{lemma}
 \begin{lemma}\label{l3.5} Let $k=2$, and assumptions h1-h5 hold. Then $U(t)$ admits the following asymptotic
representation for any $t\ll T^*$,
\[
U(t)=U_0+tU_1 +o(t).
\]
If additionally \eqref{2.a}  holds, and $ \c_1\neq 0, $ then
\[
U(t)=U_0+tU_1+\frac{\c_1}{2}t^2+o(t^2)
\]
for each $t\ll T^*$.
 \end{lemma}


\section{Proof of Theorems \ref{t3.1}-\ref{t3.3}}\label{spv}

 \noindent Appealing to assumptions h1, h4, h6-h9 and exploiting
 Theorem \ref{t2.1}, we arrive at Theorem \ref{t3.1}, whenever the
 requirements of Theorem \ref{t3.1} provides the global classical
 solvability of the (direct) initial-boundary value problem
 \eqref{i.1}, \eqref{i.4} with $k=1$ and  $\mathcal{K}\in
 L^1(0,T)$.

 As for the verification of Theorems \ref{t3.2}-\ref{t3.3}, arguing similarly to
 Theorem \ref{t3.1},
 we easily conclude that
  Theorem \ref{t2.2} provides  Theorems \ref{t3.2} and \ref{t3.3}
  only if \eqref{i.1}, \eqref{i.4} with $k=1$
admits  a unique strong solution of
 in the class
  $\mathcal{V}_{q}^{2,1}(\Omega_T)$ with the certain $q$.

Thus, to  complete the verification
  of Theorems \ref{t3.1}-\ref{t3.3}, we are left to prove the corresponding well-posedness of
the direct problem \eqref{i.1}, \eqref{i.4} with $k=1$, which will
be carried out  in
 the following subsections.



\subsection{Global classical solvability of \eqref{i.1}, \eqref{i.4} with $k=1$}\label{spv.1}
Here, we aim to verify the following claim.
\begin{theorem}\label{t12.1}
Let $T>0$ be arbitrary but finite and let $\mathcal{K}\in
L^1(0,T)$. Then, under assumptions h1,  h6-h8, the
initial-boundary value problem \eqref{i.1}, \eqref{i.4} with $k=1$
admits a unique global classical solution $u$ in $\Omega_{T},$
satisfying the regularity
\[
u\in\C^{2+\alpha,\frac{2+\alpha}{2}}(\bar{\Omega}_{T}),\qquad
\int_{\Omega}u(x,t)dx\in\C^{1+\frac{\alpha}{2}}([0,T_0])
\]
with any positive $T_0\leq T$. Besides,
\[
\|u\|_{\C^{2+\alpha,\frac{2+\alpha}{2}}(\bar{\Omega}_{T})} \leq
C\mathcal{R}_{0}(g_0,\varphi,u_0)\quad\text{and}\quad \Big\|
\int_{\Omega}udx\Big\|_{\C^{1+\frac{\alpha}{2}}([0,T_0])}\leq
C|\Omega|\mathcal{R}_{0}(g_0,\varphi,u_0),
\]
where the positive $C$ depends only on $T$, the Lebesgue measure
of $\Omega$, the corresponding norms of the coefficients and
$L^1-$norm of the memory kernel.
\end{theorem}
\begin{proof}
In fact, the proof of this claim is a simple recasting
step-by-step of the arguments \cite[Section 6]{PSV} (with
$\nu_1=1$ and $\varrho_2=0$) and exploiting results of
\cite[Section 4]{LSU}. It is worth noting that, these arguments
are rather technical and do not contain new ideas or technique.
Thus, we limit ourselves just calling main steps in the proof
omitting detail description. First of all, we notice that these
arguments, following the ideas \cite{LSU,S}, are based on a
construction of a special operator $\mathfrak{R}$, called a
\textit{regularizer}, which plays  a crucial role in the
construction of the bounded inverse operator for problem
\eqref{i.1}, \eqref{i.4} (with $k=1$) in the corresponding spaces.
To build $\mathfrak{R}$ in \eqref{i.1}, \eqref{i.4} ($k=1$), we
repeat the $4^{r}$ main steps of \cite[Section 6]{PSV} (with
$\nu_1=1$ and $\varrho_2=0$). Namely, the first stage deals with
the construction of a special covering of the domain $\Omega$ (see
\cite[Section 6.1]{PSV} with $\nu_1=1$ and see also \cite[Section
4, \S 4]{LSU}). Next, assuming additionally
\begin{equation}\label{12.1}
u_0(x)=0\quad\text{in}\quad \bar{\Omega},\quad
g_0(x,0)=0\quad\text{in}\quad \bar{\Omega},\quad
\varphi(x,0)=0\quad\text{on}\quad \partial\Omega,
\end{equation}
that in turn leads to the homogenous initial condition in
\eqref{i.4},
we freeze the coefficients of the operators $\mathcal{L}_1$ and
$\mathcal{N}$ and, by utilizing Corollary \ref{c5.1} and the
properties of the solutions of the so-called model problems:
Cauchy problem for the heat equation, the initial-boundary value
problem for the heat equation subjected the Neumann boundary
condition in $\R_{+}\times\R^{n-1}\times(0,T)$, which studied in
the parabolic H\"{o}lder classes in \cite[Section 3, \S 3]{LSU},
we construct the \textit{regularizer} $\mathfrak{R}$, which is the
inverse operator of \eqref{i.1}, \eqref{i.4}, \eqref{12.1} with
$k=1$ in the case of a small time interval $t\in[0,\tau]$.

The next step is extending  the obtained results to the whole time
interval $[\tau, T]$. To this end, we recast the arguments of
\cite{KPV1} (see pp. 439-441 and (5.46) therein, and also
\cite[Section 3, \S8]{LSU}). Finally, arguments of \cite[Sections
6.4]{PSV} (with $\nu_1=1,$ $\varrho_2=0$) allows us to reduce
problem \eqref{i.1}, \eqref{i.4} (with $k=1$) to the problem
satisfying \eqref{12.1} and having  homogenous initial data.
Hence, these arguments allow us to remove additional condition
\eqref{12.1}. The latter ends up with the one-valued global
classical solvability of \eqref{i.1}, \eqref{i.4} (with $k=1$) in
$\C^{2+\alpha,\frac{2+\alpha}{2}}(\bar{\Omega}_{T})$ and with the
first estimate in Theorem \ref{t12.1}.

 As for the second bound in
this theorem, performing simple technical calculations and
utilizing the first estimate, we arrive at the desired inequality,
which completes the proof of this claim.
\end{proof}
\begin{remark}\label{r3.2}
We notice that this theorem provides more regular solution than it
is required by Section \ref{3.2}. Namely, we establish the
existence of the unique classical solution for any fixed positive
$T$, that allows us to avoid the study of the existence-time $T_l$
for a local solution and to show that $T_l\geq T^*$.
\end{remark}

At last, we complete the analysis in this subsection by the
asymptotic behavior of the solution $u$ at $t=0$. To this end,
 collecting Theorem \ref{t12.1} with Corollary \ref{c3.1}, we claim
 the following
 \begin{lemma}\label{l3.4*}
Let assumptions of Theorem \ref{t12.1} hold and $ \c_1\neq 0, $
then $\psi(t)=\int_{\Omega}u(x,t)dx$ admits the asymptotic
representation
\[
\psi(t)=\int_{\Omega}u_0(x)dx+\c_1 t+O(t^{1+\alpha/2})\quad
\text{for any} \quad t\ll T^*.
\]
 \end{lemma}


\subsection{Strong solvability of \eqref{i.1}, \eqref{i.4} if $k=1$ and $\delta=1$}\label{spv.2}
The following two claims in this subsection describe the
one-valued (global) strong solvability of the initial-boundary
value problem for the parabolic equation \eqref{i.1} subjected
conditions \eqref{i.4} without memory terms in the Neumann
boundary condition.
\begin{theorem}\label{t12.2}
Let $k, \delta=1$, $q>\max\{2n+1,n+2\},$ and let assumptions h1,
h2, h8 hold. If $\mathcal{K}\in L^1(0,T)$ and
\begin{equation}\label{12.3}
g_0\in L^{q}(\Omega_T),\qquad\varphi\in
\mathcal{W}_{q}^{1-\frac{1}{q},\frac{1}{2}-\frac{1}{2q}}(\partial\Omega_T),\qquad
u_0\in W^{2-\frac{2}{q},q}(\Omega),
\end{equation}
then the initial-boundary value problem \eqref{i.1}, \eqref{i.4}
admits a unique (global)  solution
$u\in\mathcal{V}_{q}^{2,1}(\Omega_T)$ satisfying \eqref{m.e}.
\end{theorem}
\begin{theorem}\label{t12.3}
Let $k,\delta=1,$ $q>\max\{2n+1,n+2\},$ and let assumptions of h1,
h2, h4, h8 hold. Assume that
\begin{equation}\label{12.6}
g_0\in\C^{\beta}([0,T],L^q(\Omega)),\quad
\varphi\in\C^{\beta_2}([0,T],
W^{1-\frac{1}{q},q}(\partial\Omega)),\quad u_0\in
W^{2-\frac{2}{q},q}(\Omega),\quad a_0,b_0\in\C^{\beta}([0,T])
\end{equation}
with $\beta\in(0,1),$ $\beta_2\in(\frac{1}{2}-\frac{1}{2q},1)$.
Then \eqref{i.1}, \eqref{i.4} admits a unique global strong
solution $u\in\mathcal{V}_q^{2,1}(\Omega_{T})$ having additional
regularity $\int_{\Omega}u(x,t)dx\in\C^{1+\beta^*}([0,T^*])$ with
$\beta^{*}\in(0,\min\{1-\gamma,\beta,\beta_2\})$. Besides, $u$
satisfies \eqref{m.e} and \eqref{m.e*}.
\end{theorem}
The main technical tool in the verification of these claim is a
solvability in $V_q^{2,1}(\Omega_T)$ of problem \eqref{i.1},
\eqref{i.4} without memory terms (i.e. $\mathcal{K}\equiv 0$),
established in \cite[Theorem 5.4]{S} and \cite[Lemma 3.3, Chapter
2, \S 3]{LSU} and reported here below in a very particular form
tailored for our aims.
\begin{lemma}\label{l12.1}
Let $T>0$ be finite, $q>\max\{2n+1,n+2\},$ $\lambda=0$. Under
assumptions \eqref{12.3}, h1, h2, h8, the initial-boundary value
problem
\begin{equation}\label{ibvp}
\begin{cases}
\frac{\partial\mathrm{U}}{\partial
t}-\mathcal{L}_1\mathrm{U}=g_0(x,t)\quad\text{in}\quad \Omega_T,\\
\mathcal{N}\mathrm{U}=\varphi(x,t)\quad\text{on}\quad\partial\Omega_{T},\quad
\mathrm{U}(x,0)=u_0(x)\quad\text{in}\quad \Omega
\end{cases}
\end{equation}
admits a unique (global) strong solution $\mathrm{U}\in
\mathcal{V}_{q}^{2,1}(\Omega_T)$,
  which satisfies the following bounds for any $\mathcal{K}\in L^1(0,T),$
\begin{align*}
&\|\mathrm{U}\|_{\mathcal{V}_{q}^{2,1}(\Omega_T)}+\|\mathrm{U}\|_{\C^{l,l/2}(\bar{\Omega}_T)}+\|D_x\mathrm{U}\|_{\C^{\beta_1,\beta_1/2}(\bar{\Omega}_T)}\leq
C_1\mathcal{R}_1(g_0,\varphi,u_0),\\
& \|\mathcal{K}*\mathcal{L}_2\mathrm{U}\|_{L^q(\Omega_T)}\leq
C_2\|\mathcal{K}\|_{L^1(0,T)}\|\mathrm{U}\|_{W^{2,q}(\Omega_T)}\leq
C_2C_1\|\mathcal{K}\|_{L^1(0,T)}\mathcal{R}_1(g_0,\varphi,u_0).
\end{align*}
Here the positive $C_1$ and $C_2$ depend only on $|\Omega|, T$ and
the corresponding norms of the coefficients.
\end{lemma}

Exploiting this lemma, we reduce problem \eqref{i.1}, \eqref{i.4}
(with $k,\delta=1$) to the problem with homogenous initial and
boundary conditions. To this end, we look for a solution of the
original problem in the form
\[
u=\mathrm{U}+\mathrm{u}
\]
with the new unknown function $\mathrm{u}$ solving the problem
\begin{equation}\label{ibvp.1}
\begin{cases}
\frac{\partial \mathrm{u}}{\partial
t}-\mathcal{L}_1\mathrm{u}-\mathcal{K}*\mathcal{L}_2\mathrm{u}=\tilde{g}_0(x,t)\quad\text{in}\quad
\Omega_{T},\\
\mathcal{N}\mathrm{u}=0\quad\text{on}\quad\partial\Omega_{T},\quad
\mathrm{u}(x,0)=0\quad \text{in}\quad \Omega,
\end{cases}
\end{equation}
where $\tilde{g}_0(x,t)=\mathcal{K}*\mathcal{L}_2\mathrm{u}$.
Obviously, Lemma \ref{l12.1} tell that
\begin{equation}\label{ibvp.2}
\|\tilde{g}_0\|_{L^q(0,T)}\leq
C_1C_2\|\mathcal{K}\|_{L^1(0,T)}\mathcal{R}_1(g_0,\varphi,u_0).
\end{equation}
Thus, we are left to verify Theorems \ref{t12.2}-\ref{t12.3} for
the problem \eqref{ibvp.1}.


\subsubsection{A priori estimates \eqref{m.e}}\label{spv2.1}
In virtue of \cite[Lemma 3.3, Chapter 2, \S 3]{LSU}, we are left
only to obtain the bound
\begin{equation}\label{ibvp.3}
\|\mathrm{u}\|_{\mathcal{V}^{2,1}_q(\Omega_T)}\leq
c\|\tilde{g}_0\|_{L^q(0,T)}\leq C\mathrm{R}_1(g_0,\varphi,u_0).
\end{equation}
Thanks to the absolute continuity of the Lebesgue integral, we
first prove \eqref{ibvp.3} for $t\in[0,T_1]$ with a positive $T_1$
solving the inequality select enough small $T_1$ such that
\begin{equation*}\label{12.9}
\|\mathcal{K}\|_{L^{1}(0,T_1)}\leq \frac{1}{4C_{1}C_2}.
\end{equation*}
After that, if $T>T_1$, we discuss the extension of this bound to
the whole time interval $[T_1,T]$.

Applying Lemma \ref{l12.1} to \eqref{ibvp.1} and appealing to
\eqref{ibvp.2} along with Young's theorem for convolution (see,
e.g. \cite{Fo}) entail
\[
\|\mathrm{u}\|_{\mathcal{V}_q^{2,1}(\Omega_{T_{1}})}\leq
C_1C_2\|\mathcal{K}\|_{L^1(0,T_1)}[\mathcal{R}_1(g_0,\varphi,u_0)+\|\mathrm{u}\|_{W^{2,q}(\Omega_{T_{1}})}]
\]
where the positive values $C_1$ and $C_2$ are independent of $T_1$
and $\mathcal{K}$. Here, we used the regularity of the
coefficients $b_{ij}, b_0$ (see h2). At last, accounting in the
last inequality the choice of $T_1$ ends up with the bound
\eqref{ibvp.3} with $T=T_1$.

At this point, we focus on the extending the obtained estimate to
the whole time interval. To this end, we adapt the arguments of
\cite[Section 6.5]{SV} to the case of parabolic equations. Here,
we dwell on the technique allowing the extension of the desired
bound to the time interval $[0,\frac{3T_1}{2}]$. First, we
introduce the new functions $\xi=\xi(t):\R_{+}\to\R$ and
$\mathrm{u}_{\xi}=\mathrm{u}_{\xi}(x,t):\omega_{\infty}\to\R:$
\[
\xi\in\C_0^{\infty}(\R_{+},)\qquad \xi\in[0,1],\quad
\xi=\begin{cases} 1,\quad t\in[0,T_1/2],\\
0,\quad t\geq 3T_1/4,
\end{cases}\quad\text{and}\quad
\mathrm{u}_{\xi}=\xi(t)\mathrm{u}(x,t). \] Next, preforming the
straightforward computations, we claim.
\begin{corollary}\label{c.ibvp}
If $\mathrm{u}\in \mathcal{V}_{q}^{2,1}(\Omega_T)$ solves
\eqref{ibvp.1}, then under assumptions of Theorem \ref{t12.2}, the
function $\mathrm{u}_{\xi}$ solves the problem \eqref{ibvp.1} in
$\Omega_{T_1/2}$ and satisfies the estimates
\begin{align*}
&\|\mathrm{u}_{\xi}\|_{\mathcal{V}_q^{2,1}(\Omega_T)}\leq
C\|\mathrm{u}\|_{\mathcal{V}_q^{2,1}(\Omega_{T_1})}\leq
C\|\mathcal{K}\|_{L^1(0,T)}
\mathcal{R}_1(g_0,\varphi,u_0),\\
&\Big\|\frac{\partial \mathrm{u}_{\xi}}{\partial
t}-\mathcal{L}_1\mathrm{u}_{\xi}-\mathcal{K}*\mathcal{L}_2\mathrm{u}_{\xi}\Big\|_{L^q(\Omega_T)}\leq
C \|\mathcal{K}\|_{L^1(0,T)}\mathcal{R}_1(g_0,\varphi,u_0).
\end{align*}
Here the positive $C$ depends only on $T, |\Omega|,$ and the
corresponding norms of the coefficients and $C^1-$norm of
$\xi(t)$.
\end{corollary}
Now, we rewrite \eqref{ibvp.1} in the term of a new unknown
function $\mathrm{u}_1=\mathrm{u}-\mathrm{u}_{\xi}$, as
\[
\begin{cases}
\frac{\partial \mathrm{u}_1}{\partial
t}-\mathcal{L}_1\mathrm{u}_1-\mathcal{K}*\mathcal{L}_2\mathrm{u}_1=g^*(x,t)\quad\text{in}\quad
\Omega_{\frac{3T_1}{2}},\\
\mathcal{N}\mathrm{u}_1=0\quad\text{on}\quad\partial\Omega_{\frac{3T_1}{2}},\quad
\mathrm{u}_1(x,0)=0\quad \text{in}\quad \Omega,
\end{cases}
\]
where we put
$$g^{*}(x,t)=\tilde{g}_0(x,t)-\frac{\partial \mathrm{u}_{\xi}}{\partial
t}+\mathcal{L}_1\mathrm{u}_{\xi}+\mathcal{K}*\mathcal{L}_2\mathrm{u}_{\xi}.$$
The definition of the function $\mathrm{u}_{\xi}$ along with
Corollary \ref{c.ibvp} and \eqref{ibvp.2} readily yield
\[
\|g^*\|_{L^q(\Omega_{3T_1/2})}\leq C
\|\mathcal{K}\|_{L^1(0,T)}\mathcal{R}_1(g_0,\varphi,u_0),\quad
g^{*}=0\quad\text{if}\quad t\in[0,T_1/2],\quad x\in\Omega,
\quad\mathrm{u}_1=0\quad\text{in}\quad \bar{\Omega}_{T_1/2}.
\]
Finally, introducing the new time-variable
$\sigma=t-\frac{T_1}{2}$, $\sigma\in[-T_1/2,T_1],$ and denoting
\[
\bar{\mathrm{u}}_1=\mathrm{u}_1(x,\sigma+T_1/2),\quad
\bar{g^{*}}(x,\sigma)=g^*(x,\sigma+T_1/2),
\]
and $\bar{\mathcal{L}}_i,$ $\bar{\mathcal{N}}$ the operators
$\mathcal{L}_i$ and $\mathcal{N},$ respectively, with the bar
coefficients, we end up with the problem
\begin{equation*}
\begin{cases}
\frac{\partial\bar{\mathrm{ u}}_1}{\partial
\sigma}-\bar{\mathcal{L}}_1\bar{\mathrm{
u}}_1-\mathcal{K}*\bar{\mathcal{L}}_2\bar{\mathrm{
u}}_1=\bar{g}^{*}(x,\sigma)\quad\text{in}\quad
\Omega_{T_1},\\
\bar{\mathcal{N}}\bar{\mathrm{
u}}_1=0\quad\text{on}\quad\partial\Omega_{T_{1}},\quad
\bar{\mathrm{ u}}_1(x,0)=0\qquad \text{in}\quad \Omega,
\end{cases}
\end{equation*}
and besides, $\bar{\mathrm{ u}}_1(x,\sigma)=0$ for all
$\sigma\in[-T_1/2,0]$. Here to recalculate the term
$\mathcal{K}*\mathcal{L}_2\bar{\mathrm{ u}}_1$ in the new
variable, we exploit the equality (5.46) in \cite{KPV1}.

Then, repeating the arguments providing the estimate
\eqref{ibvp.3} with $T=T_1,$ we end up with the same bound for
$\bar{\mathrm{ u}}_1,$ which in turn arrives at \eqref{ibvp.3}
with $T=3T_1/2$. After that, recasting the described procedure a
limit number of times until the entire $[0,T]$ is exhausted. Thus,
we derive the estimate \eqref{ibvp.3} for $\mathrm{U}$ and,
bearing in mind Lemma \ref{l12.1} and coming back to the function
$u$, we obtain \eqref{m.e}.
\begin{remark}\label{r.ibvp}
It is apparent that all the arguments of this subsection hold if
we change $\mathcal{K}$ by $\lambda\mathcal{K}$,
$\lambda\in[0,1].$ Besides, estimate \eqref{m.e} will be true with
the $C$ being independent of $\lambda$.
\end{remark}


\subsubsection{Conclusion of Theorem \ref{t12.2}}\label{spv2.3}

To complete the proof of Theorem \ref{t12.2}, we are left to
obtain the one-valued strong solvability of \eqref{ibvp.1} in
$\mathcal{V}^{2,1}_{q}(\Omega_T)$.
 To
this end, we rely on the well-known so-called continuation
arguments (see, for example, \cite[Chapter 3]{F}). In accordance
with this approach, for any $\lambda\in[0,1]$, we should examine
the one-valued solvability in $\Omega_{T}$ of the family of
problems
\begin{equation}\label{12.7}
\begin{cases}
\frac{\partial \mathrm{u}}{\partial
t}-\mathcal{L}_1\mathrm{u}-\lambda\mathcal{K}*\mathcal{L}_2\mathrm{u}=\tilde{g}_0(x,t)\quad\text{in}\quad
\Omega_{T},\\
\mathcal{N}\mathrm{u}=0\quad\text{on}\quad\partial\Omega_{T},\quad
\mathrm{u}(x,0)=0\quad \text{in}\quad \Omega
\end{cases}
\end{equation}
for any given $\tilde{g}_0$ satisfying \eqref{ibvp.2}. Let
$\Lambda$ be the set of those $\lambda$ for which \eqref{12.7} is
solvable on $[0,T]$. Obviously, Lemma \ref{l12.1} provides
$\lambda=0\in\Lambda$. Accounting the linearity of \eqref{12.7}
and appealing to  \textit{a priori} estimates \eqref{m.e},
\cite[Chapter 3]{F}, we argue similarly to \cite[Chapter 3]{F} and
show that $\Lambda$ is open and close at the same time. Thus, we
complete the proof of Theorem \ref{t12.2}. \qed



\subsubsection{Proof of Theorem \ref{t12.3}}\label{spv2.2}
It is readily seen that, the regularity of the right-hand sides
\eqref{12.6} along with requirements of Theorem \ref{t12.3} allow
us to apply Theorem \ref{t12.2} and end up with the unique strong
solution $u\in\mathcal{V}^{2,1}_{q}(\Omega_T),$ $q>n+2$, of
\eqref{i.1}, \eqref{i.4} (with $\delta=k=1$), which satisfies
\eqref{m.e}. Thus, we are left only to verify additional
regularity of this solution, i.e.
$U(t)=\int_{\Omega}u(x,t)dx\in\C^{1+\beta^*}([0,T^*])$.

Integrating equation \eqref{i.1} with $k=1$ over $\Omega$ and
exploiting initial and boundary condition in \eqref{i.4} (with
$\delta=1$), we conclude that $U$ solves the Cauchy problem
\begin{equation*}\label{12.11}
\frac{dU}{dt}=a_0(t)U(t)+(\mathcal{K}*[b_0U-\Phi])(t)+\int_{\Omega}g_0(x,t)dx-\Phi(t),\quad
t\in(0,T),\quad U|_{t=0}=\int_{\Omega}u_{0}(x)dx,
\end{equation*}
where $\Phi$ is defined via \eqref{c.2}.

It is apparent that, the given functions in \eqref{12.11} meet the
requirement of Lemma \ref{l3.9}, in particular, \eqref{12.6}, h4
tell that the right-hand side of the equation in the Cauchy
problem belongs to $\C^{\beta^*}([0,T^*])$. Thus, Lemma \ref{l3.9}
provides that $U\in\C^{1+\beta^*}([0,T^*])$, which completes the
proof of Theorem \ref{t12.3}.\qed


\subsection{Strong solvability of  \eqref{i.1}, \eqref{i.4} if $k=1$ and $\delta=0$}\label{spv.3}
Here, similarly the previous subsection, we continue to discuss
the well-posedness of \eqref{i.1}, \eqref{i.4} with $k=1$ in the
case of the presence of the memory terms in the homogenous Neumann
boundary condition. Namely, we focus on the verification of the
following two claims.
\begin{theorem}\label{t12.4}
Let $T>0$ be finite, $k=1,\delta=0,$ $q>\max\{n+2,2n+1\},$
$\gamma\in(0,\frac{1}{2}+\frac{1}{2q})$ and let $\varphi\equiv 0$.
Assume h1, h2, h4, h8, h9 and \eqref{12.3} and
$\mathcal{K}_0\in\C^{1}([0,T])$. Then the initial-boundary value
problem \eqref{i.1}, \eqref{i.4} admits a unique global strong
solution $u\in\mathcal{V}_{q}^{2,1}(\Omega_{T})$ satisfying
estimates \eqref{m.e} and \eqref{m.e*}.
\end{theorem}
\begin{theorem}\label{t12.5}
Let assumptions of Theorem \ref{t12.4} hold and, additionally,
assume \eqref{12.6} with $\beta_2\in(\frac{1}{2}-\frac{1}{2q},1),$
$\beta\in(0,1)$. Then, a unique strong solution
$u\in\mathcal{V}_{q}^{2,1}(\Omega_{T^*})$ has additional
regularity $U\in\C^{1+\beta^*}([0,T])$. Besides, \eqref{m.e*}
holds with $T^*=T$.
\end{theorem}
To prove Theorems \ref{t12.4} and \ref{t12.5}, we will follow the
strategy being exploited in Subsection \ref{spv.2}, but instead of
analysis of initial-boundary value problem \eqref{12.7}, we
consider the family of problems for $\lambda\in[0,1],$
\begin{equation}\label{12.14}
\begin{cases}
\frac{\partial \mathrm{u}}{\partial
t}-\mathcal{L}_1\mathrm{u}-\mathcal{K}*\mathcal{L}_2\mathrm{u}=\tilde{g}_0(x,t)\quad\text{in}\quad
\Omega_{T},\\
\mathcal{N}\mathrm{u}=-\lambda\mathcal{K}*\mathcal{N}\mathrm{u}\quad\text{on}\quad\partial\Omega_{T},\quad
\mathrm{u}(x,0)=0\quad \text{in}\quad \Omega.
\end{cases}
\end{equation}
Obviously, Theorem \ref{t12.2} provides the one-valued strong
solvability of \eqref{12.14} in the case of $\lambda=0$. Thus, in
order to complete the proof of Theorems \ref{t12.4} and
\ref{t12.5}, we are left only to derive the corresponding
\textit{a priory } estimates for solutions of \eqref{12.14} for
any $\lambda\in[0,1]$. To this end, we first need the following
technical results.



\subsubsection{Auxiliary Results }\label{spv3.1}
Performing the straightforward calculations and appealing to
\cite[Theorem 2.3, Chapter 2, \S 3]{LSU} and to Young's theorem
for convolution \cite{Fo}, we arrive at the following results.
\begin{corollary}\label{c12.1}
Let $T>0$ be finite, $\partial\Omega\in C^{1},$ $q>1$ and $w\in
L^{q}(0,T;W^{1,q}(\Omega))$, $\mathcal{K}\in L^1(0,T)$. Then
\[
\|\mathcal{K}*w\|_{L^q(0,T;W^{1-\frac{1}{q},q}(\partial\Omega))}\leq
C\|\mathcal{K}\|_{L^1(0,T)}\|w\|_{L^{q}(0,T;W^{1,q}(\Omega))}.
\]
\end{corollary}

Our next claim deals with the  properties of the fractional
Riemann-Liouville integral $I_t^{\theta}$ of the order
$\theta\in(0,1)$ which can be considered as an integral operator
acting on the H\"{o}lder spaces. Recall that this fractional
integral is defined as
\[
I_t^{\theta}w(t)=(\omega_{\theta}*w)(t)\quad\text{with}\quad
\omega_{\theta}=\frac{t^{\theta-1}}{\Gamma(\theta)},\quad
\theta>0.
\]
\begin{proposition}\label{p12.2}
Let $T>0$ be finite, $q>1,$ $\beta,s\in(0,1)$ and let
$w\in\C^{\beta}([0,T])$. Then the following relations hold.
\begin{itemize}
    \item (i) $\quad\|I_t^{\theta}w\|_{L^q(0,T)}\leq
    \frac{T^{\theta}}{\Gamma(1+\theta)}\|w\|_{L^q(0,T)}\leq  \frac{T^{\theta+\frac{1}{q}}}{\Gamma(1+\theta)}\|w\|_{\C([0,T])}\quad $ for any
    $\theta>0$.
    \item (ii) If additionally $0<s<\theta<1$, then
    \begin{align*}
\langle\langle I^{\theta}_t w\rangle\rangle_{q,t,[0,T]}^{(s)}&\leq
\frac{|w(0)|}{\Gamma(1+\theta)}T^{\theta-s+\frac{1}{q}}\Big[
\frac{1+\theta-2s}{q(1-s)(\theta-s)[1+q(\theta-s)]} \Big]^{1/q}\\&
+ \frac{C\langle
w\rangle_{t,[0,T]}^{(\beta)}T^{\beta+\theta-s+\frac{1}{q}} }
{[q(\beta+\theta-s)(1+q(\beta+\theta-s))]^{1/q}}.
    \end{align*}
    \item (iii) If $\theta=1-\gamma,$ $\gamma\in(0,1)$,
    $s=\frac{1}{2}-\frac{1}{2q}$ and
    $\frac{1}{2}-\gamma+\frac{1}{2q}>0,$ then
    \[
\langle\langle
I^{1-\gamma}_tw\rangle\rangle_{q,t,[0,T]}^{(\frac{1}{2}-\frac{1}{2q})}\leq
C[|w(0)|T^{\frac{1}{2}-\gamma+\frac{3}{2q}}+\langle
w\rangle_{t,[0,T]}^{(\beta)}T^{\beta+\frac{1}{2}-\gamma+\frac{3}{2q}}]
    \]
    with the positive $C$ depending only on $\gamma,\beta,q$.
\end{itemize}
\end{proposition}
\begin{proof}
The statement at the point (i) is established in \cite[Lemma
2.1]{KST}. The verification of the inequality in (ii) is a
consequence of the following representation  stated in
\cite[Theorem 3.1]{SKM}
\[
I_{t}^{\theta}w=\frac{w(0)}{\Gamma(1+\theta)}t^{\theta}+\mathrm{W}w
\]
for $\theta\in(0,1)$, where $\mathrm{W}$ is a bounded linear
operator acting from $\C^{\beta}([0,T])$ to
$\C^{\beta+\theta}([0,T])$, which is  defined as
\begin{equation*}\label{12.15}
\mathrm{W}w=\frac{1}{\Gamma(\theta)}\int_{0}^{t}\frac{w(\tau)-w(0)}{(t-\tau)^{1-\theta}}d\tau
\end{equation*}
for any $w\in\C^{\beta}([0,T])$. Accounting this representation,
we easily conclude that
\begin{equation}\label{12.16}
\langle\langle I_t^{\theta}w\rangle\rangle_{q,t,[0,T]}^{(s)}\leq
\frac{|w(0)|}{\Gamma(1+\theta)}\langle\langle
t^{\theta}\rangle\rangle_{q,t,[0,T]}^{(s)}+\langle\langle
\mathrm{W}w\rangle\rangle_{q,t,[0,T]}^{(s)}.
\end{equation}
At this point, we evaluate each term in the right-hand side of
\eqref{12.16}, separately.

\noindent$\bullet$ As for the first term, bearing in mind the
definition of the semi-norm
$\langle\langle\cdot\rangle\rangle_{q,t,[0,T]}^{(s)}$, we analyze
the following
\[
\int_{0}^{T}dt\int_{0}^{T}d\tau
\frac{|t^{\theta}-\tau^{\theta}|^{q}}{|t-\tau|^{1+qs}}\leq
i_1+i_2,
\]
where we set
\[
i_1=\int_{0}^{T}dt\int_{0}^{t}d\tau
\frac{[t^{\theta}-\tau^{\theta}]^{q}}{[t-\tau]^{1+qs}},\quad
i_2=\int_{0}^{T}dt\int_{t}^{T}d\tau
\frac{[\tau^{\theta}-t^{\theta}]^{q}}{[\tau-t]^{1+qs}}.
\]
It is worth noting that, the term $i_1$ with $q=1, s=\theta$ is
evaluated in \cite{KPSV4}, and here we will exploit  analogous but
a bit modified arguments. Namely,  performing the change of
variable $z=1-\frac{\tau}{t}$, we have
\begin{align}\label{12.17}\notag
i_1&=\int_{0}^{T}dt t^{(\theta-s)q}\int_0^{1}dz
\frac{[1-(1-z)^{\theta}]^{q}}{z^{1+qs}}=\int_{0}^{T}dt
t^{(\theta-s)q}\int_0^{1}dzz^{-1-qs}\Big[\int_{0}^{1}\frac{\partial}{\partial
r}(1-rz)^{\theta}dr\Big]^{q}\\ & \leq \int_{0}^{T}dt
t^{(\theta-s)q}\int_0^{1}dzz^{q(1-s)-1}
\Big[\int_{0}^{1}\theta(1-r)^{\theta-1}dr\Big]^{q}\\ \notag & =
\int_{0}^{T}dt t^{(\theta-s)q}\int_0^{1}dzz^{q(1-s)-1}=
\frac{T^{(\theta-s)q+1}}{q(1-s)[1+q(\theta-s)]},
\end{align}
whenever
 $q>0$ and either $1>\theta>s>0$, or $q<\frac{1}{s-\theta}$ and
 $0<\theta<s<1$.

As for the evaluation of $i_2$, performing the change of variable
$y=\frac{\tau}{t}-1$, we deduce
\[
i_2=\int_{0}^{T}dt t^{(\theta-s)q}\int_0^{\frac{T}{t}-1}dy
\frac{[(1+y)^{\theta}-1]^{q}}{y^{1+qs}}.
\]
Then, we recast the technical calculations leading to
\eqref{12.17} and get
\begin{align*}
&i_2\leq\int_{0}^{T}dt t^{(\theta-s)q}\int_0^{\frac{T}{t}-1}dy
y^{q(1-s)-1}\Big[\int_{0}^{1}\theta(1+ry)^{\theta-1}dr\Big]^{q}\leq
\int_{0}^{T}dt t^{(\theta-s)q}\int_0^{\frac{T}{t}-1}dy
y^{q(\theta-s)-1}
\\
& = \int_{0}^{T}dt
t^{(\theta-s)q}\int_0^{\frac{T}{t}-1}y^{q(\theta-s)-1}dy
\leq\frac{T^{q(\theta-s)+1}}{q(\theta-s)[1+q(\theta-s)]},
\end{align*}
whenever $1>\theta>s>0$. At last, collecting the last inequality
with \eqref{12.17}, we end up with the estimate
\begin{equation}\label{12.18}
\langle\langle t^{\theta}\rangle\rangle_{q,t,[0,T]}^{(s)}\leq
T^{\theta-s+\frac{1}{q}}\Big[\frac{1+\theta-2s}{q(1-s)(\theta-s)[1+q(\theta-s)]}\Big]^{1/q}
\end{equation}
if $q>0$ and $0<s<\theta<1$.

Coming to the the second term in the right-hand side of
\eqref{12.16}, the regularity of $w$ along with the property of
the operator $\mathrm{W}$ arrive at the bound
\[
\langle\langle \mathrm{W}w\rangle\rangle_{q,t,[0,T]}^{(s)}\leq C
\Big[ \int_{0}^{T}dt\int_{0}^{T}
|t-\tau|^{q(\beta+\theta-s)-1}\Big]^{1/q}d\tau\langle
w\rangle_{t,[0,T]}^{(\beta)}\leq \frac{C\langle
w\rangle_{t,[0,T]}^{(\beta)}T^{\beta+\theta-s+\frac{1}{q}}}{[q(\beta+\theta-s)(q(\beta+\theta-s)+1)]^{1/q}},
\]
if  $\theta>s$ and $q>0$. Finally, the last inequality together
with \eqref{12.18} provide the desired estimate in (ii).

The statement at the point (iii) is a simple consequence of the
inequality in (ii), which finishes the proof of Proposition
\ref{p12.2}.
\end{proof}
\begin{remark}\label{r12.2}
Obviously, if $w(0)=0$, then estimate in (ii) holds if
$\beta+\theta-s>0$ and $q>0$.

Clearly, in the case of $\theta=1-\gamma$ and
$s=\frac{1}{2}-\frac{1}{2q}$,  this condition on the parameters
are easily rewritten in the form
$0<\gamma<\beta+\frac{1}{2}+\frac{3}{2q},$ $\beta\in(0,1),$ $q>0$.
\end{remark}
The next results concern to the properties of the convolution
$(K_1*w)(t)$ with  the  kernel $K_1$ belonging to the H\"{o}lder
space.
\begin{corollary}\label{c12.2}
Let $q>1$, $0<s<\beta_1<1$ and let $K_1\in\C^{\beta_1}([0,T]),$
$w\in\C([0,T])$. Then
\[
\langle\langle K_1*w\rangle\rangle_{q,t,[0,T]}^{(s)}\leq
C\|K_1\|_{\C^{\beta_1}([0,T])}\|w\|_{\C([0,T])}[T^{1+\beta_1-s+\frac{1}{q}}+T^{1-s+\frac{1}{q}}],
\]
where the positive $C$ depends only on $\beta_1,s$ and $q$.

If additionally $K_1(0)=0,$ then
$$\langle\langle
K_1*w\rangle\rangle^{(s)}_{q,r,[0,T]}\leq
C\|K_1\|_{\C^{\beta_1}([0,T])}\|w\|_{\C([0,T])}T^{1+\beta_1-s+\frac{1}{q}}.$$
\end{corollary}
\begin{proof}
Here, we dwell on the first estimate of this claim, the remaining
bound is verified with the similar arguments. Let $0\leq
t_1<t_2\leq T$. Performing the standard technical calculations, we
obtain the bound
\[
|(K_1*w)(t_2)-(K_1*w)(t_1)|\leq t_1(t_2-t_1)^{\beta_1}\langle
K_1\rangle_{t,[0,T]}^{(\beta_1)}\|w\|_{\C([0,T])}+\|K_1\|_{\C([0,T])}\|w\|_{\C([0,T])}(t_2-t_1),\]
which immediately provides the estimate
 \[ \frac{|(K_1*w)(t_2)-(K_1*w)(t_1)|^{q}}{(t_2-t_1)^{1+qs}}\leq
 [t_1^q(t_2-t_1)^{q(\beta_1-s)-1}+(t_2-t_1)^{q(1-s)-1}]\|K_1\|^q_{\C^{\beta_1}([0,T])}\|w\|^q_{\C([0,T])}.
\]
Taking into account the restrictions on $s$ and $\beta_1$ and
utilizing the last estimate, we deduce that
\[
\langle\langle K_1*w\rangle\rangle_{q,t,[0,T]}^{(s)}\leq
\|K_1\|_{\C^{\beta_1}([0,T])}\|w\|_{\C([0,T])}\sum_{i=1}^{3}J_i,
\]
where we put
\begin{align*}
J_1=\Big(\int_0^{T}dt\int_{0}^{t}d\tau
\tau^{q}&[t-\tau]^{q(\beta_1-s)-1}\Big)^{1/q},\quad
J_2=\Big(\int_0^{T}dt\int_{t}^{T}d\tau
t^{q}[\tau-t]^{q(\beta_1-s)-1}\Big)^{1/q},\\
J_3&=\Big(\int_0^{T}dt\int_{0}^{T}d\tau
|t-\tau|^{q(1-s)-1}\Big)^{1/q}.
\end{align*}
Finally, evaluating each $J_i$ via the direct computations, we end
up with the desired estimate of Corollary \ref{c12.2}.
\end{proof}
Exploiting Corollary \ref{c12.2} and performing the
straightforward standard calculations, we achieve the following
claim concerning the convolution $(K_1*w)(t)$ if
\begin{equation}\label{12.20}
K_1=t^{-\gamma}[\mathcal{K}_0(t)-\mathcal{K}_0(0)].
\end{equation}
\begin{corollary}\label{c12.3}
Let $\gamma\in(0,1)$, $\mathcal{K}(0)\neq 0$ and
$\mathcal{K}_0\in\C^{\beta}([0,T])$ with $\beta\in(\gamma,1]$.
Then $K_1\in\C^{\beta-\gamma}([0,T]),$ $K_1(0)=0$. Moreover, if
$q>1$ and $s<\beta-\gamma$, then for any $w\in\C([0,T])$, there
holds
\[
\langle\langle K_1*w\rangle\rangle_{q,t,[0,T]}^{(s)}\leq
CT^{1+\beta-\gamma-s+\frac{1}{q}}\|K_1\|_{\C^{\beta-\gamma}([0,T])}\|w\|_{\C([0,T])}.
\]
\end{corollary}
We complete this subsection with the similar results to
Proposition \ref{p12.2} and Corollary \ref{c12.3} if the function
$w$ depends not only time but also space variables.
\begin{proposition}\label{p12.3}
Let $q>n+2$, $\partial\Omega\in C^1$ and let $w=w(x,t)$ belongs to
$\mathcal{V}_q^{2,1}(\Omega_T)$. Then the following statements
hold.

\noindent(i) If $\frac{1}{2}-\gamma+\frac{1}{2q}>0$ and
$\beta\in(0,\frac{1}{2}-\frac{n+2}{2q})$, then
\[
\langle\langle I_{t}^{1-\gamma}D_x
w\rangle\rangle_{q,t,\partial\Omega_{T}}^{(\frac{1}{2}-\frac{1}{2q})}\leq
C[\underset{\bar{\Omega}}{\sup}|w(x,0)|T^{\frac{1}{2}-\gamma+\frac{3}{2q}}+
\langle D_x
w\rangle_{t,\Omega_{T}}^{(\beta)}T^{\beta+\frac{1}{2}-\gamma+\frac{3}{2q}}].
\]

\noindent(ii) If $K_1$ is given  by \eqref{12.20} with
$\mathcal{K}_0\in\C^{1}([0,T]),$ $\mathcal{K}_0(0)\neq 0$ and
$0<\gamma<\frac{1}{2}+\frac{1}{2q}$, then
\[
\langle\langle K_1*D_x
w\rangle\rangle_{q,t,\partial\Omega_T}^{(\frac{1}{2}-\frac{1}{2q})}\leq
C[T^{\frac{3}{2}-\gamma+\frac{3}{2q}}+T^{\frac{1}{2}+\frac{3}{2q}}]\|K_1\|_{\C^{1-\gamma}([0,T])}\|D_xw\|_{\C(\bar{\Omega}_{T})}.
\]
The positive $C$ is independent of $T$.
\end{proposition}
\begin{proof}
Lemma 3.3 in \cite[Chapter 2, \S 3]{LSU} tells that $D_x
w\in\C^{2\beta,\beta}(\bar{\Omega}_T)$ with
$\beta\in[0,\frac{1}{2}-\frac{n+2}{2q}),$ whenever
$w\in\mathcal{V}_q^{2,1}(\Omega_T)$ with $q>n+2$. Thus, taking
into account this fact in the arguments leading to (iii) of
Proposition \ref{p12.2} and Corollary \ref{c12.3}, we derive the
desired results of Proposition \ref{p12.3}.
\end{proof}


\subsubsection{Proof of Theorems \ref{t12.4}-\ref{t12.5}}\label{spv3.2}
As we wrote above to complete the proof of Theorem \ref{t12.4}, we
are left to show estimate \eqref{m.e} for the solution
$\mathrm{u}\in\mathcal{V}_{q}^{2,1}(\Omega_T)$ with the constant
$C$ being independent of $\lambda\in[0,1]$. To this end, we first
obtain this estimate in the time interval $[0,T_1]$ with enough
small $T_1\leq T$ being specified below. Then, recasting the
arguments of Section \ref{spv2.1}, we extend this estimate to the
whole time interval $[T_1,T]$.

Let $T_1$ be some small positive time. Applying Theorem
\ref{t12.2} to \eqref{12.14}, we have
\begin{equation}\label{12.21}
\|\mathrm{u}\|_{\mathcal{V}_q^{2,1}(\Omega_{T_1})}+\|D_x
\mathrm{u}\|_{\C^{\beta_1,\frac{\beta_1}{2}}(\bar{\Omega}_{T_1})}\leq
C[\mathcal{R}_1(g_0,0,u_0)+\|\mathcal{K}*\mathcal{N}\mathrm{u}\|_{\mathcal{W}_{q}^{1-\frac{1}{q},\frac{1}{2}-\frac{1}{2q}}(\partial\Omega_{T_1})}]
\end{equation}
with $\beta_1\in(0,1-\frac{n+2}{q}),$ $q>\max\{n+2,2n+1\}$, where
the positive $C$ is independent of $\lambda\in[0,1]$.

In order to handle the second  term in the right-hand side of
\eqref{12.21}, we utilize Corollary \ref{c12.1} and assumptions on
the coefficients $b_{ij}$. Thus, we deduce that
\begin{equation}\label{12.22}
\|\mathcal{K}*\mathcal{N}\mathrm{u}\|_{L^{q}(0,T_1;
W^{1-\frac{1}{q},q}(\partial\Omega))}\leq
C^*\|\mathcal{K}\|_{L^1(0,T_1)}\|\mathrm{u}\|_{L^{q}(0,T_1;W^{2,q}(\Omega))},
\end{equation}
where the positive $C^*$ depends only $T$ and the corresponding
norms of the coefficients $b_{ij}$.

Regarding the estimate of $\langle\langle
\mathcal{K}*\mathcal{N}\mathrm{u}\rangle\rangle_{q,t,\partial\Omega_{T_1}}^{(\frac{1}{2}-\frac{1}{2q})}$,
we first rewrite the kernel $\mathcal{K}$ in the form
\[
\mathcal{K}(t)=K_1(t)+\omega_{1-\gamma}(t)\mathcal{K}_0(0)\Gamma(1-\gamma)
\]
with $K_1$ given by \eqref{12.20}, and then Proposition
\ref{p12.3} along with the regularity of the coefficients $b_{ij}$
end up with the inequalities
\begin{align*}
& \langle\langle
\mathcal{K}*\mathcal{N}\mathrm{u}\rangle\rangle_{q,t,\partial\Omega_{T_1}}^{(\frac{1}{2}-\frac{1}{2q})}\leq
\langle\langle
K_1*\mathcal{N}\mathrm{u}\rangle\rangle_{q,t,\partial\Omega_{T_1}}^{(\frac{1}{2}-\frac{1}{2q})}+C\langle\langle
I_t^{1-\gamma}\mathcal{N}\mathrm{u}\rangle\rangle_{q,t,\partial\Omega_{T_1}}^{(\frac{1}{2}-\frac{1}{2q})}\leq
C\{T_{1}^{\frac{1}{2}-\gamma+\frac{3}{2q}}\|u_0\|_{W^{2-\frac{2}{q},q}(\Omega)}\\&
+T_1^{\frac{\beta_1}{2}+\frac{1}{2}-\gamma+\frac{3}{2q}}\langle
D_x\mathrm{u}\rangle_{t,\Omega_{T_1}}^{(\frac{\beta_1}{2})}
+\|K_1\|_{\C^{1-\gamma}([0,T_1])}\|D_xu\|_{\C(\bar{\Omega}_{T_1})}[T_1^{\frac{3}{2}-\gamma+\frac{3}{2q}}+T_1^{\frac{1}{2}+\frac{3}{2q}}]
\},
\end{align*}
where
\[
\|K_1\|_{\C^{1-\gamma}([0,T])}\leq
C\|\mathcal{K}_0\|_{\C^{1}([0,T])}
\]
with the positive $C$ being independent of $\lambda$ and $T_1$.
Finally, appealing to the embedding theorem if $q>n+2$, we rewrite
the last bound in the form
\begin{equation}\label{12.23}
\langle\langle
\mathcal{K}*\mathcal{N}\mathrm{u}\rangle\rangle_{q,t,\partial\Omega_{T_1}}^{(\frac{1}{2}-\frac{1}{2q})}\leq
C[\|u_0\|_{W^{2-\frac{2}{q},q}(\Omega)}+C_1(T_1)(\|\mathrm{u}\|_{\mathcal{V}_{q}^{2,1}(\Omega_{T_1})}+\|D_x
\mathrm{u}\|_{\C^{\beta_1,\frac{\beta_1}{2}}(\bar{\Omega}_{T_1})})],
\end{equation}
where we set
\[
C_1(T_1)=[1+\|\mathcal{K}_0\|_{\C^{1}([0,T])}][T_1^{\frac{\beta_1}{2}+\frac{1}{2}-\gamma+\frac{3}{2q}}
+
T_1^{\frac{3}{2}-\gamma+\frac{3}{2q}}+T_1^{\frac{1}{2}+\frac{3}{2q}}].
\]
Next, appealing again to the absolute continuity of the Lebesgue
integral, we select small positive $T_1\leq T$ such that
\[
C[C^{*}\|\mathcal{K}\|_{L^{1}}(0,T_1)+C_1(T_1)]<\frac{1}{2}.
\]
After that, collecting estimates \eqref{12.21}-\eqref{12.23}, we
obtain the desired bound
\[
\|\mathrm{u}\|_{\mathcal{V}_q^{2,1}(\Omega_{T_1})}+\|D_x\mathrm{u}\|_{\C^{\beta_1,\frac{\beta_1}{2}}(\bar{\Omega}_{T_1})}\leq
2C\mathcal{R}_1(g_0,0,u_0)
\]
with the positive $C$ being independent of $\lambda$ and $T_1$.
Then recasting the arguments of Section \ref{spv2.1}, we extend
this estimate to the whole time interval $[T_1,T]$. At last,
exploiting  Lemma 3.3 in \cite[Chapter 2, \S 3]{LSU} arrives at
the bound
\[
\|\mathrm{u}\|_{\mathcal{V}_q^{2,1}(\Omega_{T})}
+\|D_x\mathrm{u}\|_{\C^{\beta_1,\frac{\beta_1}{2}}(\bar{\Omega}_{T})}+\|\mathrm{u}\|_{\C^{l,l/2}(\Omega_T)}\leq
C\mathcal{R}_1(g_0,0,u_0)
\]
with the positive $C$ being independent of $\lambda$. We recall
that this estimate will be crucial in the continuation argument,
which provides the one-valued strong solvability in
$\mathcal{V}_q^{2,1}(\Omega_T)$ of \eqref{12.14} with $\lambda=1$.

At last, collecting this estimate with Lemma \ref{l12.1} (with
$\varphi\equiv 0$), we end up with the estimate \eqref{m.e}. This
completes the proof of Theorem \ref{t12.4}. \qed

The verification of Theorem \ref{t12.5} immediately follows from
Theorem \ref{t12.4}, if we recast the arguments leading to Theorem
\ref{t12.3}.



\section{Proof of Theorems \ref{tsh.1} and \ref{tsh.2}}\label{s13}

\noindent It is apparent that Remark \ref{r2.0*} along with
Theorem \ref{t2.3} provide the desired results established in
Theorems \ref{tsh.1}-\ref{tsh.2} whenever we show the one-valued
global solvability of \eqref{i.1}, \eqref{i.4} with $k=2,\delta=1$
in the class $\mathcal{H}_2$. Moreover, the straightforward
computations tell that the bound of
$\|\int_{\Omega}u(x,t)dx\|_{\C^{2}([0,T])}$ is a simple
consequence of the first estimates in \eqref{13.1} and
\eqref{13.3}, respectively. Thus, bearing in mind these facts, we
are left only to verify the well-posendess \eqref{i.1},
\eqref{i.4} with $k=2,\delta=1$ in $\mathcal{H}_2$. Namely, in
this section we focus on the proof of the following two results,
which in turn will finish the prof of Theorems \ref{tsh.1} and
\ref{tsh.2}.
\begin{theorem}\label{t13.1}
Let $T>0$ be finite and $k=2,\delta=1,$ $\gamma\in(0,1)$. Then,
under assumptions h8, h11-h13, the initial-boundary value problem
\eqref{i.1}, \eqref{i.4} admits a unique strong solution
$u\in\mathcal{H}_2$, which satisfies the first estimate in
\eqref{13.1}.
\end{theorem}
\begin{theorem}\label{t13.2}
Let $T>0$ be finite and $k=2,\delta=1,$ $\gamma\in(0,1)$. Then,
under assumptions h1, h8, h11, h13 and h14, the initial-boundary
value problem \eqref{i.1}, \eqref{i.4} admits a unique strong
solution $u\in\mathcal{H}_2$, which satisfies the first estimate
in \eqref{13.3}.
\end{theorem}
In order to prove these claims, we will follow the next strategy.
First, we verify Theorem \ref{t13.1} in the particulary case
\begin{equation}\label{13.5}
a:=a_0(t)=b_0(t)=
\begin{cases}
a(0),\qquad\quad\text{if}\quad a(0)<0,\\
-a, \qquad\quad\text{ if}\quad a(0)=0,\\
-a(0),\qquad\text{if}\quad a(0)>0,\\
\end{cases}
\end{equation}
with some fixed small $a\in(0,1)$. To this end, we rewrite
\eqref{i.1}, \eqref{i.4} in the term of the abstract Cauchy
problem to the integro-differential equation with a weakly
singular kernel. Then, exploiting results of \cite{CS, CS1}, we
end up with Theorem \ref{t13.1} under additional requirement
\eqref{13.5}. After that, we discuss how to verify Theorem
\ref{t13.1} in the general case. As for the proof of Theorem
\ref{t13.2}, we first reduce \eqref{i.1}, \eqref{i.4} to the
problem with homogenous Neumann boundary condition and then, we
apply Theorem \ref{t13.1}. On this rout, the main tool is the
results dealing with the one-valued strong solvability of mixed
problem for hyperbolic equations of second order \cite{I2}.

\subsection{Proof of Theorem \ref{t13.1} under assumption \eqref{13.5}}\label{s13.1}
First, we recall some facts of abstract theory for the abstract
Cauchy problem. Let $\mathcal{A}$ be a self-adjoint positive
linear operator on a real Hilbert space $\mathrm{H}$ with dense
domain $\mathcal{D}(\mathcal{A}),$ $\mathcal{A}:\,
\mathcal{D}(\mathcal{A})\subset\mathrm{H}\to\mathrm{H}$. For
$\theta\in\R$, we consider the scale of continuous nested Hilbert
spaces $\mathrm{H}^{\theta}=\mathcal{D}(\mathcal{A}^{\theta/2})$
($\theta$ will be always omitted whenever zero) endowed scalar
product and norm:
\[
\langle
u,v\rangle_{\theta}:=\langle\mathcal{A}^{\theta/2}u,\mathcal{A}^{\theta/2}v\rangle_{\mathrm{H}},\quad
\|v\|_{\theta}=\|\mathcal{A}^{\theta/2}v\|_{\mathrm{H}}.
\]
Here, $\mathcal{A}^{\theta}$ denotes the fractional power of
$\mathcal{A}$ (see e.g. \cite{Pa}).

\noindent For $\theta>0$, it is understood that
$\mathrm{H}^{-\theta}$ denotes the completion of $\mathrm{H}$ with
respect to the norm induced by $\mathcal{A}$. On the other hand,
$\mathrm{H}^{-\theta}$ is the dual space of $\mathrm{H}^{\theta},$
if $u\in\mathrm{H}^{\theta}$ with $\theta<2$, then in this case
$\mathcal{A}u$ still makes sense as an element of
$\mathrm{H}^{\theta-2}$.

Next, we consider the following abstract Cauchy problem
\begin{equation}\label{13.6}
\frac{d^2V}{dt^2}+\mathcal{A}V-m*\mathcal{A}V=f(t),\quad t>0;\quad
\frac{dV}{dt}\Big|_{t=0}=V_1,\quad V|_{t=0}=V_{0}
\end{equation}
with given functions $f,V_1,V_0$ and a weakly singular memory
kernel $m=m(t)$.

For reader's convenience, we recall the definition of a strong
solution of the Cauchy problem \eqref{13.6}.
\begin{definition}\label{d13.1}
A function $V$ is a strong solution of \eqref{13.6} in $[0,T],$ if
$V\in\C^{2}([0,T],\mathrm{H})\cap\C([0,T],\mathcal{D}(\mathcal{A}))$
and the relations in \eqref{3.16} are satisfied in the classical
sense for every $t\in[0,T]$.
\end{definition}
It is worth noting that, the well-posedness of \eqref{13.6} were
discussed in \cite{CS,CS1}, and here below, we summarize the
results from \cite[Theorem 4.5 and  Proposition 3.9]{CS} in our
notations.
\begin{lemma}\label{l13.1}
Let the memory kernel $m=m(t):[0,+\infty)\to\R$ and the operator
$\mathcal{A}$ meet the following requirements:

\noindent (i) $\langle\mathcal{A} x,x\rangle_{\mathrm{H}}\geq
C\|x\|_{\mathrm{H}}^{2}$ for any $x\in\mathcal{D}(\mathcal{A})$;

\noindent (ii) $m\in L^{1}(0,+\infty)$ and
$\int_{0}^{+\infty}m(s)ds<1$;

\noindent (iii) the kernel $\int_{t}^{+\infty}m(s)ds$ is of
positive type.

If $V_0\in\mathcal{D}(\mathcal{A}),$
$V_1\in\mathcal{D}(\mathcal{A}^{1/2})$ and $f\in
W^{1,1}(0,T;\mathrm{H}),$ then the Cauchy problem \eqref{13.6}
posses a unique strong solution on $[0,T]$ and, besides,
$V\in\C^{1}([0,T],\mathcal{D}(\mathcal{A}^{1/2}))$. Moreover, the
estimate
\[
\Big\|\frac{d^{2}V}{dt^2}\Big\|_{\C([0,T],\mathrm{H})}+\|\mathcal{A}V\|_{\C([0,T],\mathrm{H})}+\Big\|\frac{d
\mathcal{A}^{\frac{1}{2}}V}{dt}\Big\|_{\C([0,T],\mathrm{H})}\leq
C_{T}\Big[\|\mathcal{A}V_0\|_{\mathrm{H}}+\|\mathcal{A}^{\frac{1}{2}}V_{1}\|_{\mathrm{H}}+\|f(0)\|_{\mathrm{H}}+\Big\|\frac{df}{dt}\Big\|_{L^1(0,T;\mathrm{H})}\Big]
\]
holds with the positive $C_T$ depending on $T$.
\end{lemma}
It is apparent that the proof of Theorem \ref{t13.1} in the case
of \eqref{13.5} is a straightforward application of Lemma
\ref{l13.1}. To this end,  we  rewrite \eqref{i.1}, \eqref{i.4}
with $k=2,\delta=1$ and $\varphi=0$ in the abstract form
\eqref{13.6}.  Letting  the Hilbert space $\mathrm{H}=L^2(\Omega)$
endowed with usual inner product and norm, and denoting
\[
\mathcal{L}_0=\sum_{ij=1}^{n}\frac{\partial}{\partial
x_i}b_{ij}(x)\frac{\partial}{\partial x_{j}}+a\mathrm{I}
\]
with $\mathrm{I}$ being the identical operator, we put
\[
\mathcal{A}=-\mathcal{L}_0, \quad
\mathcal{D}(\mathcal{A})=\mathcal{D}(-\mathcal{L}_0)=\{u\in
W^{2,2}(\Omega):\, \mathcal{N}u=0\quad \partial\Omega\},
\]
that is
\[
\mathcal{A}u=-\mathcal{L}_0u,\qquad
u\in\mathcal{D}(-\mathcal{L}_0),\quad x\in\Omega\quad \text{a.e.}
\]
It is well-known (see e.g. \cite[Section 4]{T}) that
$\mathcal{D}((-\mathcal{L}_{0})^{\theta})\subset
W^{2\theta,2}(\Omega)$, and
\[
C_1\|u\|_{W^{2\theta,2}(\Omega)}\leq
\|u\|_{\mathcal{D}((-\mathcal{L}_{0})^{\theta})}\leq
C_2\|u\|_{W^{2\theta,2}(\Omega)}
\]
for any $u\in\mathcal{D}(-\mathcal{L}_0)$ and
$\theta\in[0,1]\backslash\{\frac{1}{4};\frac{3}{4}\}$. Hence, we
easily conclude that
\[
\mathcal{D}(\mathcal{A}^{1/2})=\mathcal{D}((-\mathcal{L}_0)^{1/2})=W^{1,2}(\Omega).
\]
Finally, appealing to h1 and performing standard calculations, we
arrive at the estimate
\begin{align*}
\langle\mathcal{A}u,u\rangle_{\mathrm{H}}&=\langle-\mathcal{L}_0u,u\rangle_{L^2(\Omega)}=\sum_{ij=1}^{n}\int_{\Omega}b_{ij}(x)
\frac{\partial u}{\partial x_{i}}\frac{\partial u}{\partial
x_{j}}dx+|a|\int_{\Omega}u^2dx\\
& \geq \min\{\varrho,|a|\}\|u\|^{2}_{W^{1,2}(\Omega)}\geq
\min\{\varrho,|a|\}\|u\|^{2}_{L^{2}(\Omega)}
\end{align*}
for any $u\in\mathcal{D}(-\mathcal{L}_0)$, which tells that
condition (i) of Lemma \ref{l13.1} is fulfilled. After that,
selecting
\[
V=u,\quad V_1=u_1,\quad V_0=u_0,\quad
f=g_0(x,t)\quad\text{and}\quad m(t)=-\mathcal{K}(t),
\]
and exploiting assumptions h12-h13, we apply Lemma \ref{l13.1} and
end up with the following results dealing with the well-posedness
of the initial-boundary value problem
\begin{equation}\label{13.0}
\begin{cases}
\frac{\partial^2 u}{\partial t^2}-\mathcal{L}_0
u-\mathcal{K}*\mathcal{L}_0 u=g_0(x,t)\quad\text{in}\quad
\Omega_T,\\
u|_{t=0}=u_0,\quad\frac{\partial u}{\partial
t}|_{t=0}=u_1\quad\text{in}\quad \Omega,\quad \mathcal{N}u=0\quad
\text{on}\quad \partial\Omega_T
\end{cases}
\end{equation}
(which is a particular case of \eqref{i.1}, \eqref{i.4}).
\begin{lemma}\label{l13.3}
Let $T>0$ be finite, $\delta=1, k=2$ and $\gamma\in(0,1),$ and let
assumptions  h8, h11, h13 and \eqref{13.5} hold. If $g_0\in
W^{1,1}(0,T;L^2(\Omega)),$ $u_0\in W^{2,2}(\Omega),$ $u_1\in
W^{1,2}(\Omega)$, then the initial-boundary problem \eqref{13.0}
admits a unique global strong solution $u\in \mathcal{H}_2,$ and
\begin{equation}\label{13.7*}
\|u\|_{\mathcal{H}_2}\leq
C_T^{*}[\|g_0\|_{W^{1,1}(0,T;L^{2}(\Omega))}+\|u_0\|_{W^{2,2}(\Omega)}+\|u_{1}\|_{W^{1,2}(\Omega)}],
\end{equation}
where the positive $C_T^{*}$ depends only on $T$, $|\Omega|$ and
the corresponding norms of the coefficients and the memory kernel.
\end{lemma}
\begin{remark}\label{r13.3}
Obviously, if $g_0\in\C^1([0,T],L^2(\Omega)),$ then the estimate
\eqref{13.7*} is easily reduced to the bound
\[
\|u\|_{\mathcal{H}_2}\leq C_T^{*}\mathcal{R}_3(g_0,u_0,u_1).
\]
\end{remark}

\subsection{Completion of the proof of Theorem \ref{t13.1}}\label{s13.2}
Here, we discuss how the restriction \eqref{13.5} can be removed.
To this end, denoting
\[
g(x,t,u)=g_0(x,t)+[a_0(t)-a]u+\mathcal{K}*[b_0-a]u,
\]
we rewrite problem \eqref{i.1}, \eqref{i.4} with $k=2,\delta=1$
and $\varphi=0$ in more suitable form
\begin{equation}\label{13.7}
\begin{cases}
\frac{\partial^2 u}{\partial t^2}-\mathcal{L}_0
u-\mathcal{K}*\mathcal{L}_0 u=g(x,t,u)\quad\text{in}\quad
\Omega_T,\\
u|_{t=0}=u_0,\quad\frac{\partial u}{\partial
t}|_{t=0}=u_1\quad\text{in}\quad \Omega,\quad \mathcal{N}u=0\quad
\text{on}\quad \partial\Omega_T.
\end{cases}
\end{equation}
Then, we split our analysis into two steps. On the first stage, we
prove the one-valued local strong solvability of \eqref{13.7} in
$t\in[0,T_2]$ with some small positive $T_2<T$. On this route, the
main tools are the Banach contraction principle and Lemma
\ref{l13.3}. Then, appealing to the linearity of $g(x,t,u)$ and
\textit{a priori} estimates, we reiterate (via standard arguments)
this process to the whole time intervals $[iT_2,(i+1)T_2],$ while
$T$ is reached. Thus, the proof of Theorem \ref{t13.1} in the
general case will be completed.

\noindent\textit{Step 1: Local Solvability of \eqref{13.7}.}
First, we need the following properties of $g(x,t,u)$.
\begin{lemma}\label{l13.2}
Let $T>0$ be finite, $g_0\in\C^{1}([0,T],L^2(\Omega)),$
$a_0,b_0\in\C^1([0,T])$ and $\mathcal{K}\in L^1(0,T).$ Then, for
any $u,v\in\C^2([0,T],L^2(\Omega))$ and any positive $T_2\leq T$,
there hold
\begin{align}\label{13.8}\notag
&\|g(\cdot,\cdot,u)\|_{W^{1,1}(0,T_2;L^2(\Omega))}\leq
\mathfrak{c}_1(T_2)\|g_0\|_{\C^{1}([0,T],L^2(\Omega))}+\mathfrak{c}_2(T_2)\|u\|_{\C^{1}([0,T],L^2(\Omega))}
+\mathfrak{c}_3(T_2))\|u(\cdot,0)\|_{L^2(\Omega)},\\
&\|g(\cdot,\cdot,u)-g(\cdot,\cdot,v)\|_{W^{1,1}(0,T_2;L^2(\Omega))}\leq
\mathfrak{c}_2(T_2)\|u-v\|_{\C^{1}([0,T_2],L^2(\Omega))}
+\mathfrak{c}_3(T_2)\|u(\cdot,0)-v(\cdot,0)\|_{L^2(\Omega)},
\end{align}
where
\[
\mathfrak{c}_1(T_2)=T_2,\,
\mathfrak{c}_3(T_2)=\|\mathcal{K}\|_{L^1(0,T_2)}|b_0(0)-a|,\,
\mathfrak{c}_2(T_2)=T_2[\|\mathcal{K}\|_{L^1(0,T_2)}\|b_0-a\|_{\C^1([0,T])}+\|a_0-a\|_{\C^1([0,T])}].
\]
\end{lemma}
\begin{proof}
Thanks to the following easily verified inequality
\begin{equation}\label{13.9}
\|\mathcal{G}\|_{W^{1,1}(0,T_2;L^2(\Omega))}\leq
T_2\|\mathcal{G}\|_{\C^1([0,T_2],L^2(\Omega))}
\end{equation}
for any $T_2>0$ and each
$\mathcal{G}\in\C^{1}([0,T_2],L^2(\Omega))$, we conclude that
\begin{align}\label{13.10}\notag
\|g(\cdot,\cdot,u)\|_{W^{1,1}(0,T_2;L^2(\Omega))}&\leq
\mathfrak{c}_1(T_2)[\|g_0\|_{\C^1([0,T_2],L^2(\Omega))}+\|a_0-a\|_{\C^1([0,T])}\|u\|_{\C^1([0,T_2],L^2(\Omega))}]\\&
+\|\mathcal{K}*[b_0-a]u\|_{W^{1,1}(0,T_2;L^2(\Omega))}.
\end{align}
Thus, the first bound in \eqref{13.8} will follow from the
appropriate estimate of the last term in the right-hand side of
\eqref{13.10}. Appealing to the regularity of $\mathcal{K},u$ and
$b_0$, we deduce that
\begin{align}\label{13.11}\notag
&\|\mathcal{K}*[b_0-a]u\|_{W^{1,1}(0,T_2;L^2(\Omega))}\leq
\|\mathcal{K}\|_{L^1(0,T_2)}\|b_0-a\|_{\C([0,T])}\|u\|_{\C([0,T_2],L^2(\Omega))}\\\notag
&
+\int_0^{T_2}|\mathcal{K}(t)||b_0(0)-a|\|u(\cdot,0)\|_{L^{2}(\Omega)}dt
+\int_{0}^{T_2}\Big[\int_{\Omega}\Big(|\mathcal{K}|*\Big|\frac{db_0}{dt}u+(b_0-a)\frac{\partial
u}{\partial t}\Big|\Big)^{2}dx\Big]^{1/2}dt\\  & \leq
\mathfrak{c}_3(T_2)[\|u\|_{\C([0,T_2],L^2(\Omega))}+\|u(\cdot,0)\|_{L^2(\Omega)}]
+T_2\|\mathcal{K}\|_{L^1(0,T_2)}\|b_0-a\|_{\C^1([0,T])}\|u\|_{\C^1([0,T_2],L^2(\Omega))}.
\end{align}
In fine, collecting this inequality with \eqref{13.10}, we end up
with the first bound in \eqref{13.8}. As for the second estimate
in \eqref{13.8}, employing \eqref{13.9} and  recasting the
arguments leading to \eqref{13.10} and \eqref{13.11}, we complete
with the desired bound.  This finishes the proof of Lemma
\ref{l13.2}.
\end{proof}
\begin{remark}\label{r13.1}
Obviously, if the positive $T_2\leq T$ satisfies
\[
\mathfrak{c}_2(T_2)+\mathfrak{c}_3(T_2)<\frac{\varepsilon}{C_{T}^{*}}
\]
with some small positive $\varepsilon<1$, then Lemmas \ref{l13.3}
and \ref{l13.2}  lead to the following estimates for the solution
of \eqref{13.7}:
\begin{align*}
&\|u\|_{\C([0,T_2],W^{2,2}(\Omega))}+\Big\|\frac{\partial
u}{\partial
t}\Big\|_{\C([0,T_2],W^{1,2}(\Omega))}+\Big\|\frac{\partial^2
u}{\partial^2 t}\Big\|_{\C([0,T_2],L^{2}(\Omega))}\\&
\leq\frac{C_T^{*}}{1-\varepsilon}[\mathfrak{c}_1(T_2)\|g_0\|_{\C^1([0,T],L^2(\Omega))}+\|u_0\|_{W^{2,2}(\Omega)}
+\|u_1\|_{W^{1,2}(\Omega)}]+\frac{\varepsilon}{1-\varepsilon}\|u_0\|_{L^2(\Omega)}\\
& \leq
\frac{C_T^{*}+\varepsilon}{1-\varepsilon}[\mathfrak{c}_1(T)\|g_0\|_{\C^1([0,T],L^2(\Omega))}+\|u_0\|_{W^{2,2}(\Omega)}
+\|u_1\|_{W^{1,2}(\Omega)}]
\end{align*}
\end{remark}
At last, to complete the Step 1, we first select $T_2$ such that
\[
\mathfrak{c}_1(T_2)\|g_0\|_{\C^1([0,T],L^2(\Omega))}+\mathfrak{c}_2(T_2)+\mathfrak{c}_3(T_2)\|u_0\|_{L^2(\Omega)}]<\frac{\varepsilon}{C^*_{T}}
\]
with fixed small $\varepsilon\in(0,1)$. Then, appealing to Lemmas
\ref{l13.3}-\ref{l13.2}, and Remark \ref{r13.1}, we utilize the
Banach contraction principle to obtain the unique local strong
solution of \eqref{13.7} belonging to $\mathcal{H}_2$ for
$t\in[0,T_2]$.

\noindent\textit{Step 2.} Thanks to the linearity of \eqref{13.7},
the extension of  the local solution from $[0,T_2]$ to the whole
time interval will be done via standard arguments whenever
\textit{a priori} estimates established in Remark \ref{r13.1} hold
for any $t\in[0,T]$. Thus, we are left only to derive this bound.
\begin{proposition}\label{p13.1}
Let $T>0$ be finite and let assumptions of Theorem \ref{t13.1}
hold. Then, the solution $u\in \mathcal{H}_2$ of \eqref{13.7}
satisfies the estimates
\begin{align*}
\|u\|_{\C^{2}([0,T],L^2(\Omega))}&\leq
C[\|u_0\|_{W^{2,2}(\Omega)}+\|u_1\|_{W^{1,2}(\Omega)}+\|g_0\|_{W^{1,1}(0,T;L^2(\Omega))}],\\
\|u\|_{\mathcal{H}_2}&\leq C\mathcal{R}_3(g_0,u_0,u_1),
\end{align*}
where the positive constant $C$ depends on $T$, the norms of the
coefficients and the memory kernel.
\end{proposition}
\begin{proof}
Obviously, the second inequality of this claim follows immediately
from the first bound and \eqref{13.8}, \eqref{13.7*}. Thus, we are
left only to verify the first estimate of this proposition. To
this end, we fix arbitrary $T_3<T$ and, employing \eqref{13.7*}
and \eqref{13.8}, we arrive at the chain of inequalities
\begin{equation}\label{b.0}
\sum_{k=0}^{2}\Big\|\frac{\partial^k u}{\partial
t^{k}}(\cdot,T_3)\Big\|_{L^2(\Omega)}\leq
C_T^{*}[\mathcal{R}_3(g_0,u_0,u_1)+\sum_{j=1}^{2}i_j],
\end{equation}
where we put
\[
i_1=\|(a_0-a)u\|_{W^{1,1}(0,T_3;L^2(\Omega))},\quad
i_2=\|\mathcal{K}*(b_0-a)u\|_{W^{1,1}(0,T_3;L^2(\Omega))}.
\]
At this point, we evaluate each term $i_j$, separately.

\noindent$\bullet$ Appealing to the regularity of $a_0$, we have
\begin{equation}\label{b.1}
i_1\leq
\|a_0-a\|_{\C^1([0,T])}\int_{0}^{T_3}\Big[\|u(\cdot,t)\|_{L^2(\Omega)}+\Big\|\frac{\partial
u}{\partial t}(\cdot,t)\Big\|_{L^2(\Omega)}\Big] dt.
\end{equation}

\noindent$\bullet$ As for $i_2$, the regularity of $b_0$ along
with Minkowski inequality provide the chain of estimates
\begin{align}\label{b.2}\notag
i_2&\leq\|b_0-a\|_{\C([0,T])}\int_{0}^{T_3}\Big[
\int_{\Omega}(|\mathcal{K}|*|u|)^{2}dx \Big]^{1/2}dt
+|b_0(0)-a|\|u_0\|_{L^2(\Omega)}\|\mathcal{K}\|_{L^1(0,T_3)}\\\notag
&
+\|b_0-a\|_{\C^1([0,T])}\int_{0}^{T_3}\Big[\int_{\Omega}\Big(\int_{0}^{t}|\mathcal{K}(t-s)|\Big[|u(x,s)|+\Big|\frac{\partial
u}{\partial s}(x,s)\Big|\Big]ds\Big)^2 dx\Big]^{1/2}dt\\
& \leq
|b_0(0)-a|\|u_0\|_{L^2(\Omega)}\|\mathcal{K}\|_{L^1(0,T_3)}+2\|b_0-a\|_{\C^1([0,T])}\Big(\mathrm{K}*
\Big[\|u\|_{L^2(\Omega)}+\Big\|\frac{\partial u}{\partial
s}\Big\|_{L^2(\Omega)}\Big]\Big)(T_3),
\end{align}
where $ \mathrm{K}(t)=(1*\mathcal{K})(t). $ Setting
$
\bar{u}(t)=\sum_{k=0}^{2}\Big\|\frac{\partial^k u}{\partial
t^k}(\cdot,t)\Big\|_{L^2(\Omega)},
$
and collecting \eqref{b.0}-\eqref{b.2}, we end up with the bound
\[
\bar{u}(T_3)\leq
C_T^{*}[\mathcal{R}_3(g_0,u_0,u_1)+|b_0-a|\|u_0\|_{L^2(\Omega)}\|\mathcal{K}\|_{L^1(0,T)}]+C_T^{**}\int_{0}^{T_3}\mathrm{K}_1(T_3-s)\bar{u}(s)ds
\]
with
\[C_T^{**}=C_T^{*}[\|a_0-a\|_{\C^1([0,T])}+2\|b_0-a\|_{\C^1([0,T])}], \quad \mathrm{K}_1(t)=1+\mathrm{K}(t).
\]
It is apparent that $\mathrm{K}_1\in L^1(0,T)$ and, hence, the
Gronwall-type inequality \cite[Proposition 1]{KV} yields
\[
\bar{u}(T_3)\leq C\mathcal{R}_3(g_0,u_0,u_1),
\]
where the positive $C$ depends on $C_T^{*},C_{T}^{**}$ and the
corresponding norms of $\mathrm{K}_1$, $(b_0-a),(a_0-a)$. At last,
thanks to the arbitrary choice of $T_3$ and Remark \ref{t13.1},
the last estimate arrive at the desired bound in Proposition
\ref{p13.1}.
\end{proof}

\subsection{Proof of Theorem \ref{t13.2}}\label{s13.3}

First of all, we discuss the well-posedness and the regularity of
the initial-boundary value problem for the hyperbolic equation of
the second order with the unknown function
$\mathcal{V}=\mathcal{V}(x,t):\Omega_T\to\R,$
\begin{equation}\label{13.12*}
\begin{cases}
\frac{\partial^2 \mathcal{V}}{\partial
t^2}-\mathcal{L}_0\mathcal{V}=g_0(x,t)\qquad\text{in}\quad\Omega_T,\\
\mathcal{V}(x,0)=u_0,\qquad \frac{\partial \mathcal{V}}{\partial
t}(x,0)=u_1\quad\text{in}\quad \Omega,\quad
\mathcal{N}\mathcal{V}=\varphi(x,t)\quad\text{on}\quad
\partial\Omega_T.
\end{cases}
\end{equation}
\begin{lemma}\label{l13.4}
Let assumptions h8, h11, h12 hold and
$\varphi\in\C([0,T],W^{1/2,2}(\partial\Omega))\cap\C^1([0,T],L^2(\partial\Omega)).$
Then, initial-boundary value problem \eqref{13.12*} admits a
unique strong solution $\mathcal{V}\in\mathcal{H}_2$ and, besides,
\[
\|\mathcal{V}\|_{\mathcal{H}_2}\leq
C[\mathcal{R}_3(g_0,u_0,u_1)+\|\varphi\|_{\C([0,T],W^{1/2,2}(\partial\Omega))}+\|\varphi\|_{\C^1([0,T],L^2(\partial\Omega))}].
\]
If, additionally, assumptions h1, h8 and h14 hold, then a unique
strong solution of \eqref{13.12*} is more regular,
$\frac{\partial\mathcal{V}}{\partial t}\in\mathcal{H}_2$, and
\begin{equation}\label{13.13*}
\|\mathcal{V}\|_{\mathcal{H}_2}+\Big\|\frac{\partial\mathcal{V}}{\partial
t}\Big\|_{\mathcal{H}_2}\leq C\mathcal{R}_4(g_0,\varphi,u_0,u_1).
\end{equation}
Moreover, for any $T_0\leq T$ and any $\mathcal{K}\in L^1(0,T),$
there holds
\begin{equation}\label{13.14}
\|\mathcal{K}*\mathcal{L}_2\mathcal{V}\|_{W^{1,1}(0,T_0;L^2(\Omega))}\leq
C(1+
T_0)\|\mathcal{K}\|_{L^1(0,T_0)}\mathcal{R}_4(g_0,\varphi,u_0,u_1).
\end{equation}
The positive $C$ depends only on $T$ and the corresponding norms
of the coefficients of $\mathcal{L}_0$.
\end{lemma}
\begin{proof}
The unique strong solvability of \eqref{13.12*} in the class
$\mathcal{H}_2$ and the corresponding estimate follow immediately
from \cite{I2}. Namely, taking into account assumptions h8, h11
and h12, we   exploit \cite[Proposition 4.1 and Theorem 1]{I2} and
end up with the desired solvability. Observe that the function
$\mathrm{V}=\frac{\partial \mathcal{V}}{\partial t}$ is a solution
of the direct problem
\begin{equation*}\label{13.12}
\begin{cases}
\frac{\partial^2 \mathrm{V}}{\partial
t^2}-\mathcal{L}_0\mathrm{V}=\frac{\partial g_0}{\partial t}(x,t)\qquad\text{in}\quad\Omega_T,\\
\mathrm{V}(x,0)=u_1,\quad \frac{\partial \mathrm{V}}{\partial
t}(x,0)=g_0(x,0)+\mathcal{L}_{0}u_0\quad\text{in}\quad
\Omega,\quad \mathcal{N}\mathrm{V}=\frac{\partial
\varphi}{\partial t}(x,t)\quad\text{on}\quad
\partial\Omega_T.
\end{cases}
\end{equation*}
Appealing to h14 and reasoning as above, we deduce that this
problem admits a unique strong solution
$\mathrm{V}\in\mathcal{H}_2$ and, accordingly,  $\frac{\partial
\mathcal{V}}{\partial t}$ satisfies \eqref{13.13*}. At last, we
are left to verify \eqref{13.14}. To this end, performing the
straightforward computations and utilizing \eqref{13.13*}, we
obtain
\begin{align*}
\|\mathcal{K}*\mathcal{L}_2\mathcal{V}\|_{W^{1,1}(0,T_0;L^2(\Omega))}&\leq
\|\mathcal{K}\|_{L^1(0,T_0)}\Big[\|\mathcal{L}_2|_{t=0}u_0\|_{L^2(\Omega)}
+T_0\Big\|\sum_{ij=1}^{n}\frac{\partial}{\partial
x_i}b_{ij}\frac{\partial^2\mathcal{V}}{\partial x_j\partial
t}\Big\|_{\C([0,T_0],L^2(\Omega))}\\
& +T_0\Big\|b_0\frac{\partial\mathcal{V}}{\partial
t}\Big\|_{\C([0,T_0],L^2(\Omega))}
+T_0\|\mathcal{L}_2\mathcal{V}\|_{\C([0,T_0],L^2(\Omega))}+
T_0\Big\|\mathcal{V}\frac{db_0}{d
t}\Big\|_{\C([0,T_0],L^2(\Omega))}\Big].
\end{align*}
Employing again \eqref{13.13*} arrives at the desired bound
\eqref{13.14}, which completes the proof of Lemma \ref{l13.4}.
\end{proof}
At this point, introducing new unknown function
\[
\mathcal{U}=u-\mathcal{V},
\]
we rewrite problem \eqref{i.1}, \eqref{i.4} (with $k=2$,
$\delta=1$) in the form similar to \eqref{13.0}
\begin{equation}\label{13.14*}
\begin{cases}
\frac{\partial^2 \mathcal{U}}{\partial
t^2}-\mathcal{L}_0\mathcal{U}-\mathcal{K}*\mathcal{L}_0\mathcal{U}=g_1(x,t,\mathcal{U})\qquad\text{in}\quad\Omega_T,\\
\mathcal{U}(x,0)=0,\qquad \frac{\partial \mathcal{U}}{\partial
t}(x,0)=0\quad\text{in}\quad \Omega,\quad
\mathcal{N}\mathcal{U}=0\quad\text{on}\quad
\partial\Omega_T.
\end{cases}
\end{equation}
Here, we put
\[
g_1(x,t,\mathcal{U})=[a_0(t)-a]\mathcal{U}+\mathcal{K}*[b_0-a]\mathcal{U}+\bar{g}(x,t),\quad
\bar{g}(x,t)=[a_0(t)-a]\mathcal{V}+\mathcal{K}*\mathcal{L}_2\mathcal{V}.
\]
Next, by analogy of Lemma \ref{l13.2}, we describe the properties
of $g_1$ and $\bar{g}$, which are main tools in the proof of the
local solvability of \eqref{13.14*}.
\begin{lemma}\label{l13.5}
Let $T>0$ be finite, $\gamma\in(0,1)$ and $\mathcal{K}$ be given
by \eqref{i.3} with a bounded $\mathcal{K}_{0}$ on $[0,T]$, and
let the coefficients $b_{ij}, a_0,b_0$ meet the requirements h11.
Assume that $\mathcal{V}$ is a strong solution of \eqref{13.12*}
established by Lemma \ref{l13.4}. Then for any $\mathcal{U},\,
\mathcal{U}_1\in\C^1([0,T],L^2(\Omega))$ satisfying the homogenous
initial condition and any positive $T_4\leq T$, there hold

\noindent(i)
$g_1(x,t,\mathcal{U})|_{t=0}=\bar{g}(x,0)=[a_0(0)-a]u_0$ belongs
to $W^{3,2}(\Omega)$;

\smallskip

\noindent(ii) $g_1(x,t,0)=\bar{g}(x,t)$ belongs to
$W^{1,1}([0,T],L^2(\Omega))$ and
\[
\|\bar{g}\|_{W^{1,1}(0,T_4;L^2(\Omega))}\leq
\mathfrak{c}_4(T_4)\mathcal{R}_4(g_0,\varphi,u_0,u_1) \,\text{
with }\,
\mathfrak{c}_4(T_4)=C[T_4\|a_0-a\|_{\C^{1}([0,T])}+(1+T_4)\|\mathcal{K}\|_{L^1(0,T_4)}];
\]

\noindent(iii)
$\|g_1(\cdot,\cdot,\mathcal{U})\|_{W^{1,1}(0,T_4;L^2(\Omega))}\leq
\mathfrak{c}_5(T_4)\|\mathcal{U}\|_{\C^1([0,T_4],L^2(\Omega))}
+\mathfrak{c}_4(T_4)\mathcal{R}_4(g_0,\varphi,u_0,u_1),$

\smallskip

 \noindent where
$\mathfrak{c}_5(T_4)=T_4(1+\|\mathcal{K}\|_{L^1(0,T_4)})[\|a_0-a\|_{\C^1([0,T])}+\|b_0-a\|_{\C^1([0,T])}];$

\smallskip

\noindent(iv)
$\|g_1(\cdot,\cdot,\mathcal{U})-g_1(\cdot,\cdot,\mathcal{U}_1)\|_{W^{1,1}(0,T_4;L^2(\Omega))}\leq
\mathfrak{c}_5(T_4)\|\mathcal{U}-\mathcal{U}_1\|_{\mathcal{C}^1([0,T_4],L^(\Omega))}.$
\end{lemma}
\begin{proof}
We notice that, the statements in (i) and (ii) are direct
consequences of the smoothness of $\mathcal{U}$, $\mathcal{V}$ and
the bound \eqref{13.14}. As for estimate in (iii), collecting the
straightforward computations with the bound in (ii) yields the
chain of inequalities
\begin{align*}
&\|g_1(\cdot,\cdot,\mathcal{U})\|_{W^{1,1}(0,T_4;L^2(\Omega))}\leq
T_4\|(a_0-a)\mathcal{U}\|_{\C^1([0,T_4],L^2(\Omega))}+\|\mathcal{K}*[b_0-a]\mathcal{U}\|_{W^{1,1}(0,T_4;L^2(\Omega))}
+\mathfrak{c}_4(T_4)\mathcal{R}_4
\\
& \leq
T_4\|a_0-a\|_{\C^1([0,T])}\|\mathcal{U}\|_{\C^1([0,T_4],L^2(\Omega))}+\mathfrak{c}_4(T_4)\mathcal{R}_4
+\|\mathcal{K}*[b_0-a]\mathcal{U}\|_{L^1(0,T_4;L^2(\Omega))}\\&+\Big\|\mathcal{K}*[b_0-a]\frac{\partial\mathcal{U}}{\partial
t}\Big\|_{L^1(0,T_4;L^2(\Omega))}+\Big\|\mathcal{K}
*\frac{db_0}{dt}\mathcal{U}\Big\|_{L^1(0,T_4;L^2(\Omega))}\leq
\mathfrak{c}_5(T_4)\|\mathcal{U}\|_{\C^1([0,T_4],L^2(\Omega))}+
\mathfrak{c}_4(T_4)\mathcal{R}_4,
\end{align*}
which completes the verification of (iii). It is worth noting
that, the similar arguments provide (iv).
\end{proof}
At this point recasting the arguments of Section \ref{s13.2}
(leading to the local solvability), we employ Lemmas \ref{l13.3}
and \ref{l13.4}-\ref{l13.5} and, selecting positive $T_4$ such
that
\[
C_T^{*}[ \mathfrak{c}_4(T_4)\mathcal{R}_4(g_0,\varphi,u_0,u_1)+
\mathfrak{c}_5(T_4)]<\varepsilon
\]
with some small positive $\varepsilon<1$, we utilize the
contraction mapping principle and end up with the unique (local)
strong solution of \eqref{13.14*} on $[0,T_4]$ and, besides,
\[
\|\mathcal{U}\|_{\C([0,T_4],W^{2,2}(\Omega))}+\Big\|\frac{\partial
\mathcal{U}}{\partial t}\Big\|_{\C([0,T_4],W^{1,2}(\Omega))}
+\Big\|\frac{\partial^2\mathcal{U}}{\partial
t^{2}}\Big\|_{\C([0,T_4],L^2(\Omega))}\leq
C\mathcal{R}_4(g_0,\varphi,u_0,u_1).
\]
Observe that $g_1$ is similar to $g$ (see \eqref{13.7}), thus
recasting the arguments providing Proposition \ref{p13.1} and
employing Lemmas \ref{l13.3} and \ref{l13.4}-\ref{l13.5}, we
obtain the following result.
\begin{proposition}\label{p13.2}
Let $T>0$ be finite and assumptions of Theorem \ref{t13.2} hold.
Then, the solution $\mathcal{U}$ of \eqref{13.14*} satisfies the
estimate
\[
\|\mathcal{U}\|_{\mathcal{H}_2}\leq
C\mathcal{R}_4(g_0,\varphi,u_0,u_1),
\]
where the positive $C$ depends only on $T$, and the corresponding
norms of the coefficients and the memory kernel.
\end{proposition}
 Finally, taking
into account the linearity of \eqref{13.14*} and applying the
Proposition \ref{p13.2}, we extend the local strong solution
$\mathcal{U}$ to the whole time interval $[T_4,T]$, that completes
the proof of a unique global strong solvability of \eqref{13.14*}.
Collecting this fact with Lemma \ref{l13.4} and coming back to the
function $u$ we complete the proof of Theorem \ref{t13.2}. \qed


\subsection{Justification of assumption h13}\label{s13.4}
In this section, we discuss some sufficient conditions on the
kernel $\mathcal{K}_0$, which ensure the fulfillment of h13.
Obviously, condition h4  on $\mathcal{K}_0$ with $T=+\infty$
yields $\mathcal{K}\in L^1(0,+\infty)$. Thus, we are left to
examine the last two requirements  in h13. First,  we focus on the
conditions on $\mathcal{K}_0$, which provides the positive type of
$\mu_{\gamma}(t):=-\int_{t}^{+\infty}\tau^{-\gamma}\mathcal{K}_0(\tau)d\tau$
with any $\gamma\in(0,1)$. It is worth noting that the properties
of a kernel being of a positive type are discussed in
\cite{CS,CS1}. Here, for reader's convenience, we recall
\cite[Theorem 2.1]{CS1} in the following form.
\begin{corollary}\label{c13.1}
A twice differentiable function $h=h(t)$ with $h'\not\equiv 0$
satisfying $(-1)^{l}h^{(l)}(t)\geq 0$ for all $t>0,$ $l=0,1,2,$ is
a strongly positive definite kernel.
\end{corollary}

It is apparent that a strongly positive definite kernel is the
kernel of positive type. Here we exploit these facts to describe
certain requirements on $\mathcal{K}_0$ telling that
$\mu_{\gamma}(t)$ is the positive type.
\begin{corollary}\label{c13.2}
The kernel $\mu_{\gamma}(t)$ is of positive type for any
$\gamma\in(0,1)$ if, at least, one of the following conditions
holds:

\noindent(i) $(-\mathcal{K}_0(t))$ is completely monotonic for
$t\geq 0$ and $\mathcal{K}_0\in L^1(0,+\infty)$;


\noindent(ii)
\begin{equation}\label{13.15}
\mathcal{K}_0\in\C^1([0,+\infty))\cap L^1(0,+\infty),\quad
\mathcal{K}_{0}(t)\leq 0,\quad
\mathcal{K}_0'(t)-\frac{\gamma}{t}\mathcal{K}_0(t)\geq
0,\quad\text{for all}\quad t\geq 0;
\end{equation}

\smallskip

\noindent(iii) $\mathcal{K}_0\in\C^1([0,+\infty))\cap
L^1(0,+\infty),\quad \mathcal{K}_{0}(t)\leq 0$ for all $t\geq 0$
and $(-\mathcal{K}_0)$ is decreasing for $t\geq 0$;

\smallskip

\noindent(iv)
$\int_0^{+\infty}\sin(\eta\tau)\tau^{-\gamma}\mathcal{K}_0(\tau)d\tau\leq
0$ for each $\eta\geq 0$.
\end{corollary}
\begin{proof}
We notice that this claim  under condition (iv) was proved in
\cite[Proposition 2.5]{CS}. Clearly, condition (iii) is a
particular case of (ii). Indeed, the positivity of
$(-\mathcal{K}_0)$ along with the decrease of its function ensures
\eqref{13.15} for any $t\geq 0$ and each $\gamma\geq 0$. Thus, we
are left only to check Corollary \ref{c13.2} in the case of  (i)
and (ii).

\noindent $\bullet$ As for (i), performing the straightforward
computations and appealing to  completely monotonicity of
$(-\mathcal{K}_0)$, we deduce that $\mu_{\gamma}(t)$ is completely
monotonic too,  that is $(-1)^{l}\mu_{\gamma}^{(l)}(t)\geq 0,$
$l=0,1,....$ Thus, all requirements of Corollary \ref{c13.1} hold
for $h(t)=\mu_\gamma(t)$. The latter suggests that $\mu_\gamma(t)$
is a strongly positive definite kernel and, accordingly,
$\mu_\gamma(t)$ is of positive type.

\noindent $\bullet$ Coming to (ii), we again  utilize Corollary
\ref{c13.2} with $h(t)=\mu_{\gamma}(t)$. Thanks to the properties
of $\mathcal{K}_0,$ we have
\[
\mu_{\gamma}(t)\geq 0,\quad
-\mu'_{\gamma}(t)=t^{-\gamma}(-\mathcal{K}_0(t))\geq 0,\quad
\mu''_{\gamma}(t)=\gamma
t^{-\gamma-1}(-\mathcal{K}_0(t))+t^{-\gamma}\mathcal{K}'_{0}(t)\geq
0
\]
for all $t\geq 0$. Thus, letting $h(t)=\mu_{\gamma}(t)$ in
Corollary \ref{c13.1}, we end up with the desired results.
\end{proof}
\begin{remark}\label{r13.2}
Obviously, requirements (i) and (iii) on $\mathcal{K}_0$ in
Corollary \ref{c13.2} do not contain unknown parameter $\gamma$
and, hence, they can be considered as  sufficient conditions
providing the last requirement in h13.
\end{remark}
\noindent At this point, we focus on the second condition in h13.
Clearly, if $\|\mathcal{K}\|_{L^1(0,T)}<1$ then
$\int_0^{+\infty}\mathcal{K}(s)ds>-1$.
\begin{corollary}\label{c13.3}
Let $\mathcal{K}_0\in\C([0,1])$ and $t\mathcal{K}_{0}\in
L^1(0,+\infty),$ $\mathcal{K}_{0}(0)\neq 0$, and let
$|\mathcal{K}_0|$ be decreasing for all $t\geq 0$. Then,
$\|\mathcal{K}\|_{L^1(0,T)}<1$ if, at least,  one of the following
conditions holds:

\noindent (i) $t|\mathcal{K}_0(t)|$ is decreasing for all $t\geq
0$;

\smallskip

\noindent (ii) $t|\mathcal{K}_0(t)|$ is decreasing for all $t\geq
t_1$ with some positive
$t_1<(\gamma(1-\gamma)/|\mathcal{K}_0(0)|)^{\frac{1}{1-\gamma}}$.
\end{corollary}
\begin{proof}
Thanks to decrease of $t^{k}|\mathcal{K}_0(t)|,$ $k=0,1,$ we have
\[
\|\mathcal{K}\|_{L^1(0,+\infty)}=\int_{0}^{t_1}\tau^{-\gamma}|\mathcal{K}_0(\tau)|d\tau+\int_{t_1}^{+\infty}\tau^{-\gamma}|\mathcal{K}_0(\tau)|d\tau
\leq
 \frac{|\mathcal{K}_0(0)|}{\gamma(1-\gamma)}t_1^{1-\gamma}<1
\]
 whenever
$ t_1<(\gamma(1-\gamma)/|\mathcal{K}_0(0)|)^{\frac{1}{1-\gamma}}.
$ The last estimate along with the restriction on $t_1$ completes
the proof of this claim.
\end{proof}
\begin{example}\label{e13.1}
The simple example of $\mathcal{K}_0$ satisfying (ii) of Corollary
\ref{c13.3} is
\[
\mathcal{K}_0(t)=\pm e^{-3t}\gamma(1-\gamma)\quad \text{with}\quad
t_1=1/3\quad\text{and any}\quad \gamma\in(0,1).
\]
\end{example}
The simple straightforward computations easily provide the
following claim.
\begin{corollary}\label{c13.4}
Let arbitrary $T>0$ and  $\mathcal{K}_0\in
L^1(0,+\infty)\cap\C([0,T])$. If $ |\mathcal{K}_0(t)e^{t}|\leq 1$
for all $t\geq 0$ and  $\mathcal{K}_0(0)\neq 0$, then $
\|\mathcal{K}\|_{L^1(0,+\infty)}<1. $
\end{corollary}
Now, we discuss several examples of $\mathcal{K}_0$, which satisfy
all requirements in h13.
\begin{example}\label{e13.2}
The kernels $\mathcal{K}(t)=\mathcal{K}_i(t),$ $i=1,2,3,$  with
\begin{align*}
\mathcal{K}_{1}(t)&=-\frac{t^{-\gamma}e^{-at}}{\Gamma(1-\gamma)},\quad
a>1,\quad \gamma\in(0,1);\quad
\mathcal{K}_{2}(t)=-\frac{t^{-1/2}\cos(bt)e^{-at}}{\Gamma(1/2)},\quad
a\geq1,\quad b\in[0,a];\\
\mathcal{K}_{3}(t)&=-t^{-\gamma}E_{1-\gamma,1-\gamma}(-bt^{1-\gamma}),\quad
b>1,\quad \gamma\in(0,1),
\end{align*}
meet requirements h13.
\end{example}
\noindent Indeed, collecting (iv) of Corollary \ref{c13.2} with
\cite[Example 2.8]{CS} derives that
$\int_{t}^{+\infty}(-\mathcal{K}_i(s))ds$, $i=1,2,$  are of the
positive type and, besides,
\[
\|\mathcal{K}_1(t)\|_{L^1(0,+\infty)}=a^{\gamma-1}<1,\text{ if }
a>1;\quad \|\mathcal{K}_{2}(t)\|_{L^1(0,+\infty)}<
\frac{1}{\Gamma(\frac{1}{2})}\int_{0}^{+\infty}e^{-t}t^{-\frac{1}{2}}dt=1,\text{
if } a\geq 1.
\]
These inequalities immediately arrive at the estimates
\[
-\int_{0}^{+\infty}\mathcal{K}_{i}(t)dt\leq
\|\mathcal{K}_{i}\|_{L^1(0,+\infty)}<1,\quad i=1,2,
\]
telling that h13 are fulfilled for $\mathcal{K}=\mathcal{K}_1$ and
$\mathcal{K}=\mathcal{K}_2$.

To verify that $\mathcal{K}_{3}(t)$ meets requirements  h13, we
will exploit the following properties of the Mittag-Leffler
function (see \cite{GKMR}):
\begin{align*}
&\frac{d}{dt}E_{\alpha}(-bt^{\alpha})=-bt^{\alpha-1}E_{\alpha,\alpha}(-bt^{\alpha}),\quad\alpha\in(0,1),\quad
b>0,\quad t\geq 0,\\ & \underset{t\to+\infty}{\lim}
E_{\alpha}(-bt^{\alpha})=0,\quad E_{\alpha}(0)=1,\quad
E_{\alpha,\alpha}(0)=\frac{1}{\Gamma(\alpha)},\\
&E_{\alpha}(-bt^{\alpha}),\,
E_{\alpha,\alpha}(-bt^{\alpha})\quad\text{are completely monotonic
for all } t\geq 0\quad \text{and}\quad b>0.
\end{align*}
Next, employing these relations, we have
\begin{equation}\label{13.17}
\mathcal{K}_{3}(t)=\frac{1}{b}\frac{d}{dt}E_{1-\gamma}(-bt^{1-\gamma})
\end{equation}
and, accordingly,
\[
\int_0^{+\infty}|\mathcal{K}_{3}(t)|dt=\frac{1}{b}\int_0^{+\infty}\Big|\frac{d}{dt}E_{1-\gamma}(-bt^{1-\gamma})\Big|dt
=-\frac{1}{b}\int_0^{+\infty}\frac{d}{dt}E_{1-\gamma}(-bt^{1-\gamma})dt=\frac{1}{b}.
\]
Finally, bearing in mind the restriction on $b$, we conclude that
$\mathcal{K}_{3}(t)$ satisfies the first two conditions in h13. In
order to show, that $\int_{t}^{+\infty}-\mathcal{K}_{3}(t)dt$ is
of positive type, we use \eqref{13.17} and write
\[
\int_{t}^{+\infty}-\mathcal{K}_{3}(t)dt=
-\frac{1}{b}\int_0^{+\infty}\frac{d}{dt}E_{1-\gamma}(-bt^{1-\gamma})dt+\frac{1}{b}\int_0^{t}\frac{d}{dt}E_{1-\gamma}(-bt^{1-\gamma})dt
=\frac{1}{b}E_{1-\gamma}(-bt^{1-\gamma}).
\]
Since $\frac{1}{b}E_{1-\gamma}(-bt^{1-\gamma})$ is completely
monotonic for $t\geq 0$ and $b>0$, then utilizing Corollary
\ref{c13.1} with $h(t)=\frac{1}{b}E_{1-\gamma}(-bt^{1-\gamma})$
establishes that $\int_{t}^{+\infty}-\mathcal{K}_{3}(t)dt$  is a
strongly positive definite kernel. In summary, we conclude that
$\mathcal{K}=\mathcal{K}_{3}(t)$ meets all the requirements of
h13.



\section{Stability}\label{s4}

\noindent In this section, we aim to discuss the stability
estimates in the inverse problem \eqref{i.1}-\eqref{i.4}.
Obviously, Lemma \ref{l3.9} along with Theorems
\ref{t12.1}-\ref{t12.4} and \ref{t13.1}-\ref{t13.2} provide the
continuous dependence of a solution "in average" (a classical
solution, a strong solution) of \eqref{i.1}-\eqref{i.4} on the
right-hand sides and the coefficients. Thus, we are left only to
discuss the dependence of a solution on the order of the
singularity $\gamma$. In light of Remark \ref{r2.0*}, we can focus
only on the case of a classical solution "in average". Due to the
remaining cases are described with the same way.
\begin{lemma}\label{l4.1}
Let assumptions of Lemma \ref{l3.9} hold and let
$0<\bar{\gamma}<\gamma<1$. If $U_\gamma$ and $\bar{U}_\gamma$ are
classical solutions "in average" of the direct problem
\eqref{i.1}, \eqref{i.4} with $\mathcal{K}$ given by \eqref{i.3}
with $\gamma$ and $\bar{\gamma},$ respectively, and
$\mathcal{K}_0\in\C([0,T])$, then  for $k=1,2,$ there hold
\[
\|U_\gamma-\bar{U}_{\gamma}\|_{\C^k([0,T])}\leq
C(\gamma-\bar{\gamma})[\|g_0\|_{\C([0,T],L^1(\Omega))}+\|\Phi\|_{\C([0,T])}+\|u_0\|_{L^1(\Omega)}+(k-1)\|u_1\|_{L^1(\Omega)}].
\]
If, additionally, $0<\bar{\gamma}<\gamma<1-\beta,$ then for
$k=1,2,$  the following estimate holds
\begin{equation}\label{4.0*}
\|U_\gamma-\bar{U}_{\gamma}\|_{\C^{k+\beta}([0,T])}\leq
C(\gamma-\bar{\gamma})\mathcal{R}(g_0,\Phi,u_0,(k-1)u_1).
\end{equation}
Here the positive value $C$ is independent of the difference
$(\gamma-\bar{\gamma})$.
\end{lemma}
\begin{remark}\label{r4.1}
It is worth noting that, under the additional regularity of
$\mathcal{K}_0$, i.e. $\mathcal{K}_0\in\C^{\beta_1}([0,T])$ with
$\beta_1\in(\beta,1)$,  estimate \eqref{4.0*} is easily verified
with the arguments leading to \cite[Lemma 2.7]{HPV} (see also
Proposition 5.1 therein). However,  Lemma \ref{l4.1} establishes
the similar results under a relax requirement on $\mathcal{K}_0$.
\end{remark}

In virtue of Remark \ref{r2.0*}, we easily conclude that results
of Lemma \ref{l4.1} are easily extended to  the case of a
classical solvability of \eqref{i.1}-\eqref{i.4} with $k=1$
established by Theorem \ref{t12.1} and of a strong solvability  of
this problem established by Theorems \ref{t12.2} and \ref{t12.4}
(if $k=1$) and Theorems \ref{t13.1}-\ref{t13.2} (if $k=2$). For
instance, in the case of a classical solvability of \eqref{i.1},
\eqref{i.4} with $k=1$, these results are rewritten in the form.
\begin{lemma}\label{l4.3}
Let $k=1,$ $0<\bar{\gamma}<\gamma<1-\alpha/2$,
$\mathcal{K}_0\in\C([0,T])$, and let assumptions of Theorem
\ref{t12.1} hold. If $u_\gamma$ and $\bar{u}_{\gamma}$ are
classical solutions \eqref{i.1}, \eqref{i.4} with
 $\mathcal{K}=t^{-\gamma}\mathcal{K}_0$ and
$\mathcal{K}=t^{-\bar{\gamma}}\mathcal{K}_0$, respectively, then
\[
\|u_\gamma-\bar{u}_{\gamma}\|_{\C^{2+\alpha,\frac{2+\alpha}{2}}(\bar{\Omega}_{T})}\leq
C(\gamma-\bar{\gamma})\mathcal{R}_0(g_0,\varphi,u_0),
\]
where the positive value $C$ is independent of the difference
$\gamma-\bar{\gamma}$.
\end{lemma}

\subsection{Proof of Lemma \ref{l4.1}}\label{s4.1}
Our preliminary observations tell that the verification of Lemma
\ref{l4.1} will be consequence of the following auxiliary results
concerning with the time convolution
$
 (\mathfrak{K}*W)(t),
$ with  a  kernel
$\mathfrak{K}(t)=(t^{-\gamma}-t^{-\bar{\gamma}})\mathcal{K}_{0}(t)$,
$\gamma,\bar{\gamma}\in(0,1)$.
\begin{corollary}\label{c4.1}
Let $\beta\in(0,1),$ $0<\bar{\gamma}<\gamma<1$ and
$W\in\C^{\beta}([0,T])$ and $\mathcal{K}_0\in\C([0,T])$. Then the
following estimates hold:
\[
\|\mathfrak{K}\|_{L^1(0,T)}\leq
C(\gamma-\bar{\gamma})\|\mathcal{K}_0\|_{\C([0,T])}\quad\text{and}\quad
\|\mathfrak{K}*W\|_{\C([0,T])}\leq
C(\gamma-\bar{\gamma})\|\mathcal{K}_0\|_{\C([0,T])}\|W\|_{\C([0,T])}.
\]
If, additionally, $0<\bar{\gamma}<\gamma<1-\beta$, then
\[
\|\mathfrak{K}*W\|_{\C^{\beta}([0,T])}\leq
C(\gamma-\bar{\gamma})\|\mathcal{K}_0\|_{\C([0,T])}\|W\|_{\C^{\beta}([0,T])}.
\]
Here the positive quantity is independent of the difference
$\gamma-\bar{\gamma}$.
\end{corollary}
\begin{proof}
It is worth noting that the first two estimates have been
established in \cite[Proposition 5.1]{HPV}. Thus, here we are only
left to verify the last bound of this corollary. Obviously, if
$W(0)=0,$ then Corollary \ref{c5.1} leads to the inequality
\begin{equation}\label{4.3}
\|\mathfrak{K}*W\|_{\C^{\beta}([0,T])}\leq
C\|\mathfrak{K}\|_{L^{1}(0,T)}\|W\|_{\C^{\beta}([0,T])},
\end{equation}
 which along with the first inequality of Corollary \ref{c4.1} end
 up with the desired bound in this spacial case. In order to
 extend this result to the general case, we have
 \begin{equation}\label{4.4}
\|\mathfrak{K}*W\|_{\C^{\beta}([0,T])}\leq
\|\mathfrak{K}*(W-W(0))\|_{\C^{\beta}([0,T])}+|W(0)|\|\mathfrak{K}*1\|_{\C^{\beta}([0,T])}.
 \end{equation}
It is apparent that, the first term in the right-hand side of this
inequality is evaluated with the arguments leading to \eqref{4.3}
and, hence, we get
\begin{equation*}\label{4.5}
\|\mathfrak{K}*(W-W(0))\|_{\C^{\beta}([0,T])}\leq
C(\gamma-\bar{\gamma})\|\mathcal{K}_0\|_{\C([0,T])}\|W\|_{\C^{\beta}([0,T])}.
\end{equation*}
As for the second term in the right-hand side of \eqref{4.4},
appealing to the first estimate in Corollary \ref{c4.1}, we arrive
at the chain of inequalities
\[
\|\mathfrak{K}*1\|_{\C^{\beta}([0,T])}\leq\|\mathfrak{K}\|_{L^1(0,T)}+\langle\mathfrak{K}*1\rangle^{(\beta)}_{t,[0,T]}
 \leq
C(\gamma-\bar{\gamma})\|\mathcal{K}_0\|_{\C([0,T])}+\langle\mathfrak{K}*1\rangle^{(\beta)}_{t,[0,T]}.
\]
Next, setting $0\leq t_1<t_2<T$, we have
\[
|(\mathfrak{K}*1)(t_2)-(\mathfrak{K}*1)(t_1)|\leq
\|\mathcal{K}_0\|_{\C([0,T])}I(t_2,t_1)\] with
\[
I(t_2,t_1)=\int_{t_1}^{t_2}|\tau^{-\gamma}-\tau^{-\bar{\gamma}}|d\tau=
\begin{cases}
\int\limits_{t_1}^{t_2}[\tau^{-\gamma}-\tau^{-\bar{\gamma}}]d\tau,\quad\text{if}\quad
t_2\leq 1,\\
\int\limits_{t_1}^{t_2}[\tau^{-\bar{\gamma}}-\tau^{-\gamma}]d\tau,\quad\text{if}\quad
t_1\geq 1,\\
\int\limits_{t_1}^{1}[\tau^{-\gamma}-\tau^{-\bar{\gamma}}]d\tau+\int\limits_{1}^{t_2}[\tau^{-\bar{\gamma}}-\tau^{-\gamma}]d\tau,\quad\text{if}\quad
t_1<1<t_2.
\end{cases}
\]
Clearly, the following inequality
\begin{equation}\label{4.6}
I(t_2,t_1)\leq C(\gamma-\bar{\gamma})(\Delta t)^{1-\gamma}\quad
\text{with}\quad \Delta=t_2-t_1
\end{equation}
leads to the bound
\[
\langle\mathfrak{K}*1\rangle^{(\beta)}_{t,[0,T]}\leq C
(\gamma-\bar{\gamma})(\Delta
t)^{1-\gamma}\|\mathcal{K}_0\|_{\C([0,T])},
\]
which, in turn, arrives at the desired estimate of
$|W(0)|\|\mathfrak{K}*1\|_{\C^{\beta}([0,T])}$ and, accordingly,
completes the proof of Corollary \ref{c4.1} in a general case.

Thus, we are left to derive \eqref{4.6}. Here, we restrict ourself
with its verification in the case of $t_2\leq 1$. The remaining
cases are analyzed with the similar arguments and, thus, we omit
them here.

At this point, exploiting the easily verified estimates for any
$t\in[0,1]$, $0<\bar{\gamma}<\gamma<1$,
\begin{equation}\label{4.7}
t^{1-\gamma}-t^{1-\bar{\gamma}}\leq C
t^{1-\gamma}(\gamma-\bar{\gamma})|\ln\,t|,\quad
t^{1-\gamma}_2-t^{1-\gamma}_1\leq C (\Delta t)^{1-\gamma},
\end{equation}
 we deduce that
\begin{equation}\label{4.8}
I(t_2,t_1)\leq
C\Big[\frac{(t_2-t_1)^{1-\gamma}(\gamma-\bar{\gamma})}{(1-\gamma)(1-\bar{\gamma})}+\frac{I_1(t_2,t_1)}{1-\bar{\gamma}}\Big],
\quad\text{where}\quad
I_1(t_2,t_1)=|t_2^{1-\gamma}-t_1^{1-\gamma}-t_2^{1-\bar{\gamma}}+t_1^{1-\bar{\gamma}}|.
\end{equation}
To manage the term $I_1(t_2,t_1)$, we examine, separately, two
cases:

\noindent(i) $\Delta t\leq t_1/2$,

\noindent(ii) $\Delta t>t_1/2$.

\noindent In the first case, employing \eqref{4.7}, we have
\[
I_1(t_2,t_1)\leq
C(\gamma-\bar{\gamma})[t_1^{-\gamma}|\ln\,t_1|\Delta
t+t_1^{-\bar{\gamma}}\Delta t ]\leq C(\Delta
t)^{\beta}(\gamma-\bar{\gamma}),
\]
while in the (ii) case,  we get
\[
I_1(t_2,t_1)\leq C(\gamma-\bar{\gamma})\Big[(\Delta
t)^{1-\gamma}|\ln\,\Delta t| +(\Delta
t)^{\gamma-\bar{\gamma}}t_1^{1-\gamma}\Big[\Big(\frac{t_1}{\Delta
t}\Big)^{\gamma}+\Big|\ln\frac{t_1}{\Delta t}\Big|\Big] \Big] \leq
C (\Delta t)^{\beta}(\gamma-\bar{\gamma}).
\]
Here, we again used \eqref{4.7} and the restriction on $\gamma$.
Finally, collecting estimates of $I_1(t_2,t_1)$ with \eqref{4.8},
we end up with\eqref{4.6}, that completes the proof of Corollary
\ref{c4.1}.
\end{proof}

Now, we are ready to prove Lemma \ref{l4.1}. To this end, setting
\[
U=U_\gamma-\bar{U}_{\gamma},\quad
\overline{\mathcal{K}}=t^{-\bar{\gamma}}\mathcal{K}_0,\quad
\bar{g}_0=\bar{g}_0(t)=(\mathfrak{K}*[b_0U_{\gamma}-\delta\Phi])(t),
\]
and then, bearing in mind that $U_\gamma$, $\bar{U}_{\gamma}$
solve \eqref{c.1} with $\mathcal{K}=t^{-\gamma}\mathcal{K}_0$ and
$\mathcal{K}=\overline{\mathcal{K}}$, respectively, we arrive to
the initial problem for the function $U$,
\[
\frac{d^{k}U}{dt^{k}}-a_0U-\overline{\mathcal{K}}*b_0U=\bar{g}_0(t),\quad
t>0,\,\,  k=1,2;\quad U|_{t=0}=0,\qquad
\frac{dU}{dt}=0\quad\text{if}\quad k=2.
\]
Applying Lemma \ref{l3.9} to this problem produces the bounds
\[
\|U\|_{\C^{k}([0,T])}\leq
C_0\|\mathfrak{K}*(b_0U_{\gamma}-\delta\Phi)\|_{\C([0,T])}\quad\text{and}\quad
\|U\|_{\C^{k+\beta}([0,T])}\leq
C_0\|\mathfrak{K}*(b_0U_{\gamma}-\delta\Phi)\|_{\C^{\beta}([0,T])}.
\]
After that, appealing to the regularity of $b_0,U_\gamma$ and
$\Phi$ and utilizing Corollary \ref{c4.1}, we derive the following
inequalities
\begin{align*}
\|U\|_{\C^{k}([0,T])}&\leq
C(\gamma-\bar{\gamma})\|\mathcal{K}_{0}\|_{\C([0,T])}(\|U_{\gamma}\|_{\C([0,T])}+\|\Phi\|_{\C([0,T])}),\\
\|U\|_{\C^{k+\beta}([0,T])}&\leq
C(\gamma-\bar{\gamma})\|\mathcal{K}_{0}\|_{\C([0,T])}(\|U_{\gamma}\|_{\C^{\beta}([0,T])}+\|\Phi\|_{\C^{\beta}([0,T])}).
\end{align*}
At last, since $U_{\gamma}$ is a classical solution "in average"
of \eqref{c.1}, we can apply Lemma \ref{l3.9} to handle the terms
$\|U_{\gamma}\|_{\C([0,T])}$ and
$\|U_{\gamma}\|_{\C^{\beta}([0,T])}$ and hence, obtain the desired
estimates in Lemma \ref{l4.1}. This completes the proof of this
claim. \qed



\section{Analysis of Numerical Computations of $\gamma$ via \eqref{2.4} }\label{s5*}

\noindent In this section we focus on the two main questions
arising in numerical implementation of \eqref{2.4}. The first
deals with the influence of noisy data on numerical computations
of $\gamma$ by means of \eqref{2.4}, while the second concerns the
numerical approximation $\gamma_a$ of $\gamma$ via the pre-limit
value of \eqref{2.4} at the user defined time $ t=t_a$. On this
route, the natural question is how the selection of $t_a$ impacts
to the accuracy of numerical computation of $\gamma$.


\subsection{Influence of Noisy Data on Computations }\label{s5}

\noindent Here, we discuss the influence of the noisy observation
$\psi_{\varepsilon}(t)$ on the computation of $\gamma$ via
\eqref{2.4}. Namely, we aim to estimate the difference
\[
\Delta_{\gamma}=|\gamma-\gamma_{\varepsilon}|,
\]
where $\gamma_{\varepsilon}$ is computed via \eqref{2.4} with
$\psi_{\varepsilon}$ in place of $\psi$. As for noisy data, we
assume that
\begin{equation}\label{5.2}
\psi_{\varepsilon}=\psi(t)+\varepsilon\mathfrak{G}(t)\quad
\text{for all}\quad t\in[0,T^*],
\end{equation}
where positive $\varepsilon$  denotes the noise level. As for the
function $\g=\g(t)$, we focus here on the three models
corresponding to various behavior of $\g$ as $t\to 0,$
\begin{equation}\label{5.1}
\g(t)=
\begin{cases}
o(t^{k+\alpha_0})\qquad\qquad \text{ the first-type noise, (FTN)},\\
O(t^{k+\alpha_0})\qquad\qquad \text{ the second-type noise, (STN)},\\
c_1+c_2t^{k+\alpha_0}|\ln\, t|\quad \text{the third-type noise,
(TTN)},
\end{cases}
\end{equation}
with  given quantities $c_1$ and $c_2$, $|c_1|+|c_2|>0,$
$\alpha_0\in(0,1)$, and $k=1$ or $2$, respectively.

Obviously, the form of $\g$ tells that $
\psi_{\varepsilon}=\psi(0) $ in the FTN and STN cases. As for  the
TTN case, the same result holds  if $c_1=0$, while if  $c_1\neq
0$, we have $ \psi_{\varepsilon}(0)=\varepsilon c_1+ \psi(0) $
and, besides, $ t^{-\alpha}\g(t)$ is unbounded at $t=0$
 for any positive $\alpha$ if $c_1\neq 0$
and for any $\alpha\geq k+\alpha_0$ if $c_1=0$ and $c_2\neq 0$.

\noindent Finally, in the STN case, $\g$ can be rewritten in the
form
\begin{equation}\label{5.2*}
\g(t)=c_3 t^{k+\alpha_0}+o(t^{k+\alpha_0})
\end{equation}
with a positive constant $c_3$.
\begin{lemma}\label{l5.1}
Let assumptions of Theorem \ref{t2.1} (if $k=1$) and Theorem
\ref{t2.2} (if $k=2$), and \eqref{2.a} hold, and let
$\mathcal{K}_0\in\C^{\alpha_1}([0,T^*])$ with $\alpha_1\in(0,1)$.
We assume also that $\psi_{\varepsilon}$ is given by \eqref{5.2}
with $\g\in\C^{k+\alpha_0}([0,T^*])$ having form \eqref{5.1} with
$\alpha_0\in[1-\gamma,1)$. Then, in the FTN case and in the STN
case with $\alpha_0>1-\gamma$, $$ \Delta_\gamma=0.$$

\noindent If, in the STN case,
\begin{equation}\label{5.0*}
\alpha_0=1-\gamma,\quad
\varepsilon_1,\lambda\in(0,1)\quad\text{and}\quad
 \frac{\varepsilon
c_3(2-\gamma)}{|\ln\lambda||\mathcal{K}_{0}(0)||\c(0)|}\cdot
\begin{cases}
1,\qquad \qquad k=1,\\
3-\gamma,\qquad k=2
\end{cases}
<\varepsilon_1,
\end{equation}
then
$
\Delta_{\gamma}<\varepsilon_1.
$
\end{lemma}
\begin{proof}Bearing in mind \eqref{5.2} and \eqref{5.1}, we set
\[
\mathcal{F}:=\int_{\Omega}g(x,t)dx-\Phi(t)-\frac{d^{k}\psi}{dt^{k}}+a_0(t)\psi(t),\quad
\mathcal{F}_{\varepsilon}:=\mathcal{F}-\varepsilon\frac{d^{k}\g}{dt^{k}}+\varepsilon
a_0(t)\g,
\]
and have
\begin{equation*}\label{5.3}
|\gamma-\gamma_{\varepsilon}|\leq
\Big|\log_{\lambda}\Big|\underset{t\to
0}{\lim}\frac{\mathcal{F}_{\varepsilon}(\lambda
t)}{\mathcal{F}(\lambda t)}\Big|\Big|+
\Big|\log_{\lambda}\Big|\underset{t\to
0}{\lim}\frac{\mathcal{F}_{\varepsilon}( t)}{\mathcal{F}(
t)}\Big|\Big|
\end{equation*}
for any $t\leq T^*$. Clearly, due to $\lambda\in(0,1),$ the terms
in the right-hand side are evaluated with the similar arguments.
Thus, we provide here the detail estimating for the last term in
this equality.

Obviously,
\begin{equation*}\label{5.4}
\Big|\frac{\mathcal{F}_{\varepsilon}(t)}{\mathcal{F}(t)}\Big|=|1+s(t)|\quad\text{with}\quad
s(t)=\frac{\varepsilon
t^{\gamma-1}[a_0\g-\frac{d^{k}\g}{dt^k}]}{t^{\gamma-1}\mathcal{F}(t)}.
\end{equation*}
At this point, we aim to show the continuity and the boundedness
of $s(t)$ for enough small $t$. Arguments of Sections
\ref{s3.1}-\ref{s3.2} along with Lemma \ref{l3.0} provide the
equality
\begin{equation}\label{5.5}
t^{\gamma-1}\mathcal{F}(t)=\int_{0}^{1}(1-t)^{-\gamma}\mathcal{K}_{0}(t-zt)\c(zt)dz.
\end{equation}
Taking into account the nonvanishing of  $\mathcal{K}_0$ and $\c$
at $t=0$, we conclude that $t^{\gamma-1}\mathcal{F}\in\C([0,T^*])$
and
\[
t^{\gamma-1}\mathcal{F}(t)|_{t=0}=\frac{\mathcal{K}_{0}(0)\c(0)}{1-\gamma}\neq
0.
\]
 Next, exploiting \eqref{5.5} along with the regularity of
$\mathcal{K}_0,$ $\Phi,$ $\c,$ $\psi$ (see h2, h3) and recasting
the arguments leading to (4.12) in \cite{STV}, we deduce that
\[
\frac{(1-\gamma)}{|\mathcal{K}_{0}(0)\c(0)|}\Big|t^{\gamma-1}\mathcal{F}(t)-t^{\gamma-1}\mathcal{F}(t)|_{t=0}\Big|\leq
\frac{t^{\alpha_2}}{|\mathcal{K}_0(0)\c(0)|}\Big[\|\c\|_{\C([0,T^*])}\langle
\mathcal{K}_0\rangle^{(\alpha_1)}_{t,[0,T^*]} +
\frac{\Gamma(1+\beta)}{\Gamma(1+x^*)}|\mathcal{K}_{0}(0)|\langle\c\rangle_{t,[0,T^*]}^{(\beta)}\Big]
\]
with $\alpha_2=\min\{\alpha_1,\beta\}$. Then,  letting for each
$\varepsilon_1\in(0,1)$
\[
t_1(\varepsilon_1)=\min\bigg\{T^*,\bigg[\frac{\varepsilon_{1}|\mathcal{K}_0(0)||\c(0)|}{\|\c\|_{\C([0,T^*])}\langle\mathcal{K}_0\rangle_{t,[0,T^*]}^{(\alpha_1)}
+\frac{\Gamma(1+\beta)}{\Gamma(1+x^*)}|\mathcal{K}_0(0)|\langle\c\rangle_{t,[0,T^*]}^{(\beta)}
}\bigg]^{1/\alpha_2}\bigg\},
\]
we end up with the bounds
\begin{align}\label{5.7*}\notag
\frac{(1-\gamma)}{|\mathcal{K}_{0}(0)\c(0)|}\Big|t^{\gamma-1}\mathcal{F}(t)-\frac{|\mathcal{K}_{0}(0)\c(0)|}{(1-\gamma)}\Big|&<\varepsilon_1,\\
\frac{1-\gamma}{(1+\varepsilon_1)|\mathcal{K}_0(0)||\c(0)|}\leq
\frac{1}{t^{\gamma-1}|\mathcal{F}(t)|}&\leq
\frac{1-\gamma}{(1-\varepsilon_1)|\mathcal{K}_0(0)||\c(0)|}
\end{align}
for any $t<t_{1}(\varepsilon_1)$. The last inequality arrives at
the estimate for all $t<t_{1}(\varepsilon_3)$,
\begin{equation}\label{5.7}
\frac{\varepsilon(1-\gamma)|a_0t^{\gamma-1}\g-t^{\gamma-1}\frac{d^k\g}{dt^{k}}|}{|\mathcal{K}_0(0)||\c(0)|(1+\varepsilon_1)}
\leq
|s(t)|\leq\frac{\varepsilon(1-\gamma)|a_0t^{\gamma-1}\g-t^{\gamma-1}\frac{d^k\g}{dt^{k}}|}{|\mathcal{K}_0(0)||\c(0)|(1-\varepsilon_1)}.
\end{equation}
Behavior of \eqref{5.1} tells that
$s\in\C([0,t_{1}(\varepsilon_1)])$ and
\[
t^{\gamma-1}\g=\begin{cases}
o(t^{k+\alpha_0+\gamma-1})\qquad\text{in FTN case,}\\
O(t^{k+\alpha_0+\gamma-1})\qquad\text{in STN case,}
\end{cases}
\quad\text{and}\quad t^{\gamma-1}\frac{d^k\g}{d t^k}=\begin{cases}
o(t^{\alpha_0+\gamma-1})\qquad\text{in FTN case,}\\
O(t^{\alpha_0+\gamma-1})\qquad\text{in STN case.}
\end{cases}
\]
At last, collecting these equalities with \eqref{5.7} yields $
|s(t)|\underset{t\to 0}{\rightarrow} 0, $ if
$\alpha_0\in[1-\gamma,1)$ in the FTN case and if
$\alpha_0\in(1-\gamma,1)$ in the STN case. Bearing in mind this
relation and exploiting the continuity of $s(t)$, we end up with
the equality
\[
\Big|\underset{t\to 0}{\lim}
\frac{\mathcal{F}_{\varepsilon}(t)}{\mathcal{F}(t)}\Big|=\underset{t\to
0}{\lim}|1+s(t)|=1
\]
in the FTN case with $\alpha_0\in[1-\gamma,1)$ and in the STN case
with $\alpha_0\in(1-\gamma,1)$, which in turn leads to the first
estimate in this lemma.

Finally, we note that the estimate of $\Delta_\gamma$ in the STN
case with $\alpha_0=1-\gamma$ is examined with the  analogous
arguments.
 That completes the proof of Lemma \ref{l5.1}.
\end{proof}
\begin{lemma}\label{l5.2}
Let $\mathfrak{G}$ be the TTN, $a_0=0,$ and let assumptions of
Lemma \ref{l5.1} hold.  If either $c_2=0$ or $\alpha_0>1-\gamma$,
then $ \Delta_{\gamma}=0 $.
\end{lemma}
\begin{proof}
Recasting arguments leading to Lemma \ref{l5.1}, we deduce that
\[
|\gamma-\gamma_{\varepsilon}|\leq
2|\log_{\lambda}[1+\underset{t\to 0}{\lim}|s(t)|]| \quad\text{
with}\quad s(t)=-\frac{\varepsilon
t^{\gamma-1}\Big|\frac{d^k\g}{dt^k}\Big|}{t^{\gamma-1}\mathcal{F}(t)}.
\]
Next, bearing in mind the representation of $\g$ for the TTN case,
we conclude that
\[
\frac{d^k\g}{dt^k}=-c_2
\begin{cases}
(1+\alpha_0)t^{\alpha_0}\ln\, t+t^{\alpha_0},\qquad\qquad\qquad\qquad \qquad k=1,\\
(1+\alpha_0)(2+\alpha_0)t^{\alpha_0}\ln\,
t+(3+2\alpha_0)t^{\alpha_0},\qquad  k=2.
\end{cases}
\]
These equalities along with \eqref{5.7*} yield the desired results.
\end{proof}
\begin{example}\label{e5.1}
The following is a simple example of the function $\g$ satisfying
the requirements of Lemmas \ref{l5.1} and \ref{l5.2}
\[
\g(t)=
\begin{cases}
c t^{k+1}\qquad\qquad\quad\text{in FTN case,}\\
c_0 t^{k+1-\gamma}\qquad\qquad \text{in STN case,}\\
c_1+c_2t^{k+1-\gamma/2}|\ln \, t|\quad \text{in TTN case,}
\end{cases}\quad\text{with}\quad k=1,2,
\]
where $|c_1|+|c_2|>0,$ and $|c|,|c_0|\neq 0$.
\end{example}

If $\mathfrak{G}$ has more general form than \eqref{5.1}, then
arguing similar to the proofs of Lemma \ref{l5.1}, we arrive at
the following claim.
\begin{lemma}\label{l5.3}
Let $\psi_{\varepsilon}$ be given by \eqref{5.2} with
$\g\in\C^{k}([0,T^*])$, $k=1$ or $k=2,$ and let
\[
\underset{t\to
0}{\lim}\Big[a_0(t)\g(t)-\frac{d^{k}\g}{dt^k}\Big]t^{\gamma-1}=C_{\gamma}\neq
\infty.
\]
Then, under assumptions of Theorem \ref{t2.1} (if $k=1$) or Theorem
\ref{t2.2} (if $k=2$), the following bounds hold:
\begin{align*}
\bullet\qquad &|\gamma-\gamma_{\varepsilon}|=0,\quad\text{if}\quad C_{\gamma}=0,\\
\bullet\qquad &|\gamma-\gamma_{\varepsilon}|\leq
2\log_{\lambda}\Big|1+\frac{C_{\gamma}}{\mathcal{K}_{0}(0)\c(0)}\Big|,\quad
\text{if}\quad \frac{C_{\gamma}}{\mathcal{K}_{0}(0)\c(0)}>0,\\
\bullet\qquad  &|\gamma-\gamma_{\varepsilon}|\leq
2\max\Big\{\log_{\lambda}\Big|1+\Big|\frac{C_{\gamma}}{\mathcal{K}_{0}(0)\c(0)}\Big|\Big|,-
\log_{\lambda}\Big|1-\Big|\frac{C_{\gamma}}{\mathcal{K}_{0}(0)\c(0)}\Big|\Big|
\Big\},\quad \text{if}\quad
\frac{C_{\gamma}}{\mathcal{K}_{0}(0)\c(0)}<0,\\
&\text{and}\quad \frac{C_{\gamma}}{\mathcal{K}_{0}(0)\c(0)}\neq
-1.
\end{align*}
If, additionally, $ -1<\frac{C_{\gamma}}{\mathcal{K}_{0}(0)\c(0)}<1,
$ then
\[
|\gamma-\gamma_{\varepsilon}|\leq 2
\Big|\frac{C_{\gamma}}{\mathcal{K}_{0}(0)\c(0)\ln\lambda}\Big|
\]
with any $\lambda\in(0,1).$
\end{lemma}


\subsection{Time threshold and the error bound}\label{s6}

 As for the numerical computation of $\gamma$ via formula
\eqref{2.4} and assuming that all given data satisfies all
requirements of the one of Theorems \ref{t2.1}-\ref{t2.3}, we may
approximate (numerically) $\gamma$ by the pre-limit value of
\eqref{2.4} at the smallest observation time $t=t_a$ (specified by
a user)
\begin{equation}\label{6.0}
\gamma_a=1-\log_{\lambda}\Big|\frac{F_{k}(\lambda
t_a)}{F_k(t_a)}\Big|,\quad k=1,2.
\end{equation}
In such approach, there appears a natural question concerning with
the accuracy of numerical computation, which, obviously, depends
on the choice of $t_a$. Other words, how should a user select
$t_a$ in order to ensure the prescribed accuracy
$\varepsilon_{\gamma}\in(0,1)$ of numerical approximation
$\gamma_a$,
\begin{equation}\label{6.1}
|\gamma-\gamma_a|<\varepsilon_\gamma, \quad\text{if}\quad t=t_a.
\end{equation}
In this section, we aim to specify the time interval $[0,T_a]$
with a positive $T_a$ such that for any $t_a\in[0,T_a]$, the bound
\eqref{6.1} holds with  $\gamma_a$ being computed via \eqref{6.0}.

For simplicity consideration, we will assume that the requirements
of Theorem \ref{t2.3} hold. The remaining cases are analyzed with
the similar arguments and we omit them here.
\begin{lemma}\label{l6.1}
Let assumptions of Lemma \ref{l2.1} hold and
$\mathcal{K}_0\in\C^{\beta_a}(0,T^*)$ with some $\beta_a\in(0,1)$.
Then, for any $\lambda,\varepsilon_\gamma\in(0,1),$ estimate
\eqref{6.1} holds for all $t\in[0,T_a]$ with
\begin{equation}\label{6.*}
T_a=\min\{T^*,(T_1^{*})^{\frac{1}{\alpha_0}}\},
\end{equation}
where
\[
\alpha_0=\min\{\beta_a,\beta\}\quad\text{and}\quad T_1^{*}=
\frac{\varepsilon^{*}|\c(0)||\mathcal{K}_0(0)|\Gamma(1+x^*)}{3[|\c(0)|\langle\mathcal{K}_0\rangle_{t,[0,T^*]}^{(\beta_a)}
+\|\mathcal{K}_0\|_{\C([0,T^*])}\langle\c\rangle_{t,[0,T^*]}^{(\beta)}
]},\quad \varepsilon^*\in(0,1-\lambda^{\varepsilon_\gamma}).
\]
\end{lemma}
\begin{proof}
The verification of this claim is based on \cite[Lemma 4.3]{STV}
and Lemma \ref{l3.0}. Indeed, setting
\[
G_{\c}(t)=\int_0^{1}(1-z)^{-\gamma}\mathcal{K}_0(t-zt)\c(zt)dz
\]
and then employing Lemma \ref{l5.2} with $
\mathrm{k}=\mathcal{K}_0,$ $\mathrm{f}=\c,$ $G(t)=F_k, $ we obtain
the following equality for all $t\in[0,T^*]$,
\[
\gamma=1+\log_{\lambda}\Big|\frac{F_{k}(\lambda
t_a)}{F_k(t_a)}\Big|+\log_{\lambda}\Big|\frac{G_{\c}(\lambda
t_a)}{G_{\c}(t_a)}\Big|.
\]
Collecting this equality with \eqref{6.0} arrives at the bound
\[
|\gamma-\gamma_a|=\bigg|\log_{\lambda}\Big|\frac{G_{\c}(\lambda
t_a)}{G_{\c}(t_a)}\Big|\bigg|.
\]
Thus, (see \eqref{6.1}) the value  $T_a$ is selected as a solution
of the inequality
\begin{equation}\label{6.2}
\bigg|\log_{\lambda}\Big|\frac{G_{\c}(\lambda
t_a)}{G_{\c}(t_a)}\Big|\bigg|\leq \varepsilon_{\gamma}
\end{equation}
with $\varepsilon_{\gamma}\in(0,1)$. It is apparent that, the
regularity of the given functions stated in Lemma \ref{l2.1}
provides $\c\in\C^{\beta}([0,T^*])$. Then, we can apply
\cite[Lemma 4.3]{STV} with $ \gamma^*=1-\gamma, $
$k=\mathcal{K}_0, $ $ f=\c(t), $ to \eqref{6.2}, which means that
this estimate holds for all $t_a\leq T_a$ if $T_a$ is given by
\eqref{6.*}.
\end{proof}


\section{Algorithm of Regularization Reconstruction of  $\gamma$}
\label{s7}

\noindent In this section, we focus on numerical algorithms to
calculation of $\gamma$ via the explicit formula \eqref{2.4}.
However, in contrary to the previous analytical analysis, we
discuss here less smooth integral observation $\psi.$ Indeed, the
measurements having the extra regularity (required, e.g., in
Theorems \ref{t2.1}-\ref{t2.3}) in practice is more of an
exception than a natural occurrence. In fact, real-life
 data is often observed in a discrete noise-distorted form. In
 this connection, the following very natural question arises.
 \textit{How can users exploit the theoretically justified formulas \eqref{2.4} in the case of noise  discrete measurements?}
The following subsections contain partially answers to this
question.


\subsection{Algorithm of reconstruction}\label{s7.1}
Assume that we have the discrete integral observation of the
solution $u(x,t)$ to \eqref{i.1}-\eqref{i.4} at time moments
$t_{\mathrm{k}},$ $\mathrm{k}=1,2,\ldots,K$,
$0<t_{1}<t_{2}<\ldots<t_{K}\leq T^{*}$. We also admit the presence
of a noise interference
$\{\varepsilon_\mathrm{k}\}_{\mathrm{k}=1}^K$ deteriorating those
measurements, so that in reality we have
\begin{equation}\label{d.s}
\psi_{\varepsilon,\mathrm{k}}=\int_{\Omega}u(x,t_{\mathrm{k}})dx+\varepsilon_{\mathrm{k}},\quad
\mathrm{k}=1,2,\ldots,K.
\end{equation}
Initial conditions in \eqref{i.4} suggests that
\[
\int_{\Omega}u(x,0)dx=\int_{\Omega}u_{0}(x)dx=\psi_{0}.
\]
It is apparent that formula \eqref{2.4}  contains
continuous-argument limit (i.e.~with respect to continuous
variable $t$), hence, in order to utilize the discrete noisy data
in the formula, a recovery algorithm  has to reconstruct
 approximately the
function $\psi(t)=\int_{\Omega}u(x,t)dx$ from the values
$\psi_{\varepsilon,\mathrm{k}},$ $\mathrm{k}=0,1,\ldots,K$, where
we also believe that $ \psi_{\varepsilon,0} \equiv \psi_{0}. $

 Let us require that the recovered
function is (at least) square integrable on $(0,t_{K}),$
$t_{K}\leq t^{*}$, with an unbounded weight $\varrho(t)=t^{-a},$
$a\in(0,1)$. Indeed, this is actually suggested by Lemmas
\ref{l3.4}-\ref{l3.5}, according to which we get the asymptotic
behavior for $t\leq T^{*}$,
\begin{equation}
\label{asymptotic_t0} \psi(t)=\int_{\Omega}u_{0}(x)dx+
\begin{cases}
o(t),\qquad\text{if}\quad k=2\quad\text{and}\quad u_1=0,\\
O(t),\qquad\text{otherwise}.
\end{cases}
\end{equation}
Following Tikhonov regularization scheme, we construct $\psi(t)$
via the data
$\{\psi_{\varepsilon,\mathrm{k}}\}_{\mathrm{k}=0}^{K}$, by means
of
 minimizing a penalized least square
functional with a regularization parameter $\zeta$:
\begin{equation*}\label{8.1*}
\sum_{\mathrm{k}=0}^{K}[\psi(t_{\mathrm{k}})-\psi_{\varepsilon,\mathrm{k}}]^{2}+
\zeta \|\psi\|^{2}_{L_{t^{-a}}^{2}(0,t_{K})}\longrightarrow \min.
\end{equation*}
 We then seek an approximate minimizer in the  finite-dimensional form
\begin{equation}\label{8.2}
\psi_{\varepsilon}(\zeta,t)=
\sum_{j=1}^{\mathfrak{P}}q_{j}\mathcal{P}_{j-1}^{(0,-a)}(t/t_{K}),
\end{equation}
where
\[
\mathcal{P}_{m}^{(0,-a)}(t/t_{K})=\sum_{i=0}^{m}\left(\begin{array}{c}
    m\\
    i
\end{array}\right)
\left(\begin{array}{c}
    m-a\\
   m-i
\end{array}\right)\!(t/t_{K}-1)^{m-i}(t/t_{K})^{i}
\]
is the  shifted Jacobi polynomials forming an orthogonal system in
$L_{t^{-a}}^{2}(0,t_{K})$.
 The unknown coefficients $q_{j}$ in \eqref{8.2} are  found from the corresponding system of
linear algebraic equations written in the compact form as
\[
(\mathbb{E}^{T}\mathbb{E}+\zeta\mathbb{H})\mathbf{q}=\mathbb{E}^{T}\bar{\psi_{\varepsilon}},
\]
where we set
\begin{align*}
\mathbf{q}&=(q_{1},...,q_{\mathfrak{P}}),\quad
\bar{\psi_{\varepsilon}}=(\psi_{\varepsilon,0},\psi_{\varepsilon,1},...,\psi_{\varepsilon,K})^{T},\quad
\mathbb{E}=\{E_{ij}\}^{K,\quad\mathfrak{P}}_{i=0,j=1},\quad
E_{ij}=e_{j}(t_{i}),\\
\mathbb{H}&=\{H_{l,m}\}_{l,m=1}^{\mathfrak{P}},\quad
H_{l,m}=\int_{0}^{t_{K}}t^{-a}e_{l}(t)e_{m}(t)dt,\quad e_{l}(t)=
\mathcal{P}_{l-1}^{(0,-a)}(t/t_{K}),\quad l=1,...,\mathfrak{P}.
\end{align*}
We note that, after finding the regularization parameter $\zeta$
and the approximate recovering  $\psi(t)$ in the form of
$\psi_{\varepsilon}(\zeta,t)$,  we are still left to compute the
limit in the reconstruction formula~\eqref{2.4}. Clearly, set
$t=\bar{t}$ being sufficiently close to zero,  one may take the
quantity
\begin{equation}\label{8.1}
\bar{\gamma}_{\varepsilon}=\gamma_{\varepsilon}(\zeta,\bar{t})=1-\log_{\lambda}\bigg|\frac{\mathcal{F}_{\varepsilon}(\zeta,\bar{t}\lambda)}
{\mathcal{F}_{\varepsilon} (\zeta,\bar{t})}\bigg|
\end{equation}
as an (numerical) approximate value of the limit in \eqref{2.4}.
Here,  the parameter $\lambda\in(0,1)$ is selected by a user, and
the function $\mathcal{F}_{\varepsilon}(\zeta,t)$ is defined as
\begin{equation*}\label{8.3}
\mathcal{F}_{\varepsilon}(\zeta,t)=\begin{cases}
F_{1,\varepsilon}(\zeta,t),\qquad\text{if}\qquad k=1,\\
F_{2,\varepsilon}(\zeta,t),\qquad\text{if}\qquad k=2,
\end{cases}
\end{equation*}
where, in accordance to  \eqref{2.1},
\[
F_{k,\varepsilon}(\zeta,t) =
\int_{\Omega}g_0(x,t)dx-\Phi(t)+a_{0}(t)\psi_{\varepsilon}(\zeta,t)
-\frac{d^{k}}{dt^{k}}\psi_{\varepsilon}(\zeta,t),\quad k=1,2,
\]
with $\psi_{\varepsilon}(\zeta,t)$ being given by \eqref{8.2}. The
 integrals in $F_{k,\varepsilon}(\zeta,t)$ are calculated either analytically (utilizing explicit
forms of $g_0$, $\varphi$) or numerically (using the standard
numerical approach for calculating integrals).

As for a choice of $\bar{t}$, there are, at least, two options.
The first suggests to select $\bar{t}\leq T^*=t_{K}$ being closure
to zero. Following this strategy, one may account the results of
Lemmas \ref{l5.1}-\ref{l6.1} and select $\bar{t}\leq T_a$.
However,  if the function
$[a_0(t)\mathfrak{G}(t)-\frac{d^{k}\mathfrak{G}}{dt^k}]t^{\gamma-1}$
is not decreasing as $t\to 0$  (see Lemma \ref{l5.3} with
$C_{\gamma}\neq 0$), then the noise impacts essentially to
computations and, therefore, $\bar{t}$ should be chosen most
likely closer to $\max\{t_{K}, T_a\}$ than to $0$.

The second strategy is based on the numerical algorithm to compute
the similar limits proposed in \cite{HPV,HPSV,STV} and suggests
the introduction of two regularization parameters: $\zeta$ and
$\bar{t}$, in the stage of the regularized approximation
$\gamma_{\varepsilon}(\zeta,\bar{t})$ of the  order $\gamma$.
However, since in practice the amplitudes
$\varepsilon_{\mathrm{k}}$ of the noise perturbations are usually
unknown, one should rely on the so-called noise level-free
regularization parameter choice rules \cite{HPV,FNP}. We notice
that the quasi-optimality criterion, a heuristically-motivated a
posteriori rule, is the one of
 the oldest but the simplest and still quite efficient approach among
such strategies. Its version for the selection of multiple
regularization parameters, such as $\zeta$ and $\bar{t}$, has been
analyzed in \cite{FNP}, and its effectiveness for various inverse
problems has been asserted, e.g., in \cite{HPV, HPSV,STV}.

Here, to realize the quasi-optimality criterion, we take two
geometric sequences of regularization parameters values
\[
\zeta = \zeta_{i}=\zeta_{1}\xi_{1}^{i-1},\quad
i=1,2,\ldots,K_{1},\quad\text{and}\quad
\bar{t}=\bar{t}_{j}=\bar{t}_{1}\xi_{2}^{j-1},\quad
j=1,2,\ldots,K_{2},
\]
with (user-defined) magnitudes $\zeta_1$ and $\bar{t}_{1},$ and
$\xi_{1},\xi_{2}\in(0,1)$. The quantities
$\gamma_{\varepsilon}(\zeta_{i},\bar{t}_{j})$ have to be computed
for such indices $i$ and $j$. After that for each $\bar{t}_{j}$,
we then have to find $\zeta_{i_{j}}\in\{\zeta_{i}\}_{i=1}^{K_{1}}$
such that
\[
|\gamma_{\varepsilon}(\zeta_{i_{j}},\bar{t}_{j})-\gamma_{\varepsilon}(\zeta_{i_{j}-1},\bar{t}_{j})|=
\min\{|\gamma_{\varepsilon}(\zeta_{i},\bar{t}_{j})-\gamma_{\varepsilon}(\zeta_{i-1},\bar{t}_{j})|,\quad
i=2, 3,\ldots,K_{1}\}.\] Next, $\bar{t}_{j_{0}}$ is taken from
$\{\bar{t}_{j}\}_{j=1}^{K_{2}}$ such that
\[
|\gamma_{\varepsilon}(\zeta_{i_{j_0}},\bar{t}_{j_0})-\gamma_{\varepsilon}(\zeta_{i_{j_0-1}},\bar{t}_{j_0-1})|
=
\min\{|\gamma_{\varepsilon}(\zeta_{i_{j}},\bar{t}_{j})-\gamma_{\varepsilon}(\zeta_{i_{j-1}},\bar{t}_{j-1})|,\quad
j=2,3,\ldots,K_{2}\}.\]
At last, the value
$\gamma_{\varepsilon}(\zeta_{i_{j_{0}}},\bar{t}_{j_{0}})$ (which
is computed via \eqref{8.1} with $\zeta=\zeta_{i_{j_{0}}}$ and
$\bar{t}=\bar{t}_{j_{0}}$, and  will be henceforth simply denoted
by $\bar{\gamma}_{\varepsilon}$ for brevity) is chosen as the
output of the proposed algorithm.

In the next subsection, we demonstrate the performance of the
algorithm computing $\bar{\gamma}_{\varepsilon}$,
 by series of numerical examples.
 It is worth noting that,
since we aim to show practical potential of the proposed
computational approach, we discuss  various types of numerical
examples, which include  the one-, two and three-dimensional domain
$\Omega$ where initial-boundary value problem \eqref{i.1},
\eqref{i.4} is stated. In fine, in all numerical tests we examine
three noise models (\textbf{FTN, STN, TTN}) described in Section
\ref{s5}. This diversity of numerical calculations  provides greater
reliability in evaluating the computational algorithm.

\subsection{Numerical Examples}\label{s7.2}
Here we discuss four numerical tests, where the noisy observations
are generated by \eqref{d.s} with
$\varepsilon_{\mathrm{k}}=\varepsilon\mathfrak{G}(t_{\mathrm{k}}),$
$\mathrm{k}=1,2,...,K,$ and the function $\mathfrak{G}$ being
given by Example \ref{e5.1}. All examples comply with conditions
of  Theorem \ref{t2.3} and,  moreover, Examples \ref{e7.1} (with
$k=1$) and   \ref{e7.3} fit  the conditions of Theorem \ref{t3.1}.
 The noise level $\varepsilon$ will be
specified in each example separately. As for values of
$\psi(t_k)=\int_{\Omega}u(x,t_\mathrm{k})dx,$ they are simulated
from the explicit solutions in Examples \ref{e7.1} and, also, from
the numerical solutions in Examples \ref{e7.2}-\ref{e7.3}. In all
tests, we exploit the following uniform time distribution
\[
t_{\mathrm{k}}=\mathrm{k}\tau\quad\text{with}\quad
\tau=10^{-4},\quad \mathrm{k}=1,2,...,21,
\]
while the sequence of regularization parameters is selected as
\[
\zeta_i=2^{1-i},\quad i=1,2,...,60,\quad \bar{t}_{j}=2^{1-j},\quad
j=1,2,...,10.
\]
The approximate minimizer is then chosen in the form \eqref{8.2}
with $\mathfrak{P}=7$ (with $a=0.99$ employed in the examples
below). At last, we set $\lambda=0.5$ and the final time $T=1$.
Here, we report the full results of numerical simulations (that is
the calculations concerning  all types of noise) in Example
\ref{e7.1}. In Examples \ref{e7.2}-\ref{e7.3}, the proposed
algorithm exhibits similar performance and thus, for the sake of
space, we present here below only the numerical computations of
$\gamma_{\varepsilon}$ in the STN case.
\begin{example}\label{e7.1} Here, we consider
\eqref{i.1}-\eqref{i.4} with $k=1$ and $k=2$ in the
one-dimensional $\Omega=(0,1),$ where the operators and the memory
kernel are given by
\[
\mathcal{L}_1=\frac{\partial^{2}}{\partial x^{2}},\quad
\mathcal{L}_2=\frac{\partial^{2}}{\partial
x^{2}}+4\mathrm{I},\quad \mathcal{K}_0=\begin{cases}
E_{1-\gamma,1-\gamma}(-t^{1-\gamma}),\quad\text{if}\quad k=1,\\
\frac{e^{-t}}{\Gamma(1-\gamma)},\qquad\qquad\quad\text{if}\quad
k=2,
\end{cases}
\]
and the right-hand sides are
\[
g_0(x,t)=\begin{cases}
g_{1,1}(x)-g_{1,2}(x)g_{1,3}(x,t),\quad\text{if}\quad k=1,\\
g_{2,1}(x)-g_{2,2}(x)g_{2,3}(x,t),\quad\text{if}\quad k=2,
\end{cases}
\quad
 \varphi(x,t)=0,\quad u_0(x)=u_1(x)=x^{2}(1-x)^{2},
\]
with
\begin{align*}
g_{1,1}(x)&=x^{4}-2x^3-11x^2+12x-2,\quad
g_{1,2}(x)=g_{2,2}(x)=2-12x+16x^{2}-8x^{3}+4x^4,\\
g_{1,3}(t)&=t^{1-\gamma}E_{1-\gamma,2-\gamma}(-t^{1-\gamma})-\Gamma(1-\gamma)t^{2-\gamma}E_{1-\gamma,3-\gamma}(-t^{1-\gamma}),\quad
g_{2,1}=12x-2-12x^2,
 \\
g_{2,3}(t)&=\frac{1+t}{\Gamma(1-\gamma)}\int_{0}^{t}\tau^{-\gamma}e^{-\tau}d\tau
-\frac{1}{\Gamma(1-\gamma)}\int_{0}^{t}\tau^{1-\gamma}e^{-\tau}d\tau.
\end{align*}
Obviously, in both cases $k=1$ and $k=2,$ the function
$u(x,t)=x^{2}(1-x)^{2}[1+t]$ solves the corresponding
initial-boundary value problems. In this example, we test three
noise level $\varepsilon=0.01,$ $0.1$ and $1$, and in the case of
TTN, we put $c_1=0,$ $c_2=1$ if $k=1$ (parabolic equation), while
$c_1=0.1,$ $c_2=0.2$ if $k=2$ (hyperbolic equation). In the
numerical reconstruction of $\bar{\gamma}_{\varepsilon}$, we
exploit the regularized algorithm with two regularization
parameters $\zeta$ and $\bar{t}$. The output of this example are
listed in Tables \ref{tab7.1}-\ref{tab7.2}.
\begin{table}[ht]
\centering \caption{Example \ref{e7.1} in the case of \eqref{i.1}
with $k=1$, $\mathcal{K}_0=E_{1-\gamma,1-\gamma}(-t^{1-\gamma})$}
\label{tab7.1} \footnotesize
\begin{tabular}{c|ccc|ccc|ccc}
\toprule & \multicolumn{3}{c|}{$\bar{\gamma}_\varepsilon,$ FTN} &
\multicolumn{3}{c|}{$\bar{\gamma}_\varepsilon,$ STN}
 & \multicolumn{3}{c}{$\bar{\gamma}_\varepsilon,$ TTN} \\
\midrule $\gamma$ & $\varepsilon=0.01$ &  $\varepsilon=0.1$ &
$\varepsilon=1$ &  $\varepsilon=0.01$ &  $\varepsilon=0.1$ &
$\varepsilon=1$ &  $\varepsilon=0.01$ &  $\varepsilon=0.1$ &
$\varepsilon=1$  \\
\midrule
0.05 & 0.046 & 0.026 & 0.005 & 0.050 & 0.050 & 0.050 & 0.106 & 0.150 & 0.160  \\
0.15 & 0.147 & 0.124 & 0.026 & 0.150 & 0.150 & 0.151 & 0.174 & 0.205 & 0.214\\
0.25 & 0.249 & 0.237 & 0.076 & 0.251 & 0.251 & 0.251 & 0.255 & 0.264 & 0.268  \\
0.35 & 0.350 & 0.345 & 0.303 & 0.352 & 0.352 & 0.352 & 0.345 & 0.334 & 0.328  \\
0.45 & 0.450 & 0.448 & 0.432 & 0.454 & 0.453 & 0.452 & 0.442 & 0.407 & 0.382  \\
0.55 & 0.551 & 0.550 & 0.544 & 0.557 & 0.555 & 0.553 & 0.544 & 0.491 & 0.439 \\
0.65 & 0.652 & 0.655 & 0.650 & 0.661 & 0.658 & 0.654 & 0.648 & 0.584 & 0.501 \\
0.75 & 0.767 & 0.763 & 0.755 & 0.766 & 0.760 & 0.754 & 0.755 & 0.685 & 0.567  \\
0.85 & 0.868 & 0.867 & 0.863 & 0.867 & 0.857 & 0.987 & 0.864 & 0.883 & 0.638 \\
0.95 & 0.961 & 0.961 & 0.961 & 0.964 & 0.981 & 0.996 & 0.961 & 0.963 & 0.704 \\
\bottomrule
\end{tabular}
\end{table}
\begin{table}[ht]
\centering \caption{Example \ref{e7.1} in the case of \eqref{i.1}
with $k=2$, $\mathcal{K}_0=\frac{e^{-t}}{\Gamma(1-\gamma)}$}
\label{tab7.2} \footnotesize
\begin{tabular}{c|ccc|ccc|ccc}
\toprule & \multicolumn{3}{c|}{$\bar{\gamma}_\varepsilon,$ FTN} &
\multicolumn{3}{c|}{$\bar{\gamma}_\varepsilon,$ STN}
 & \multicolumn{3}{c}{$\bar{\gamma}_\varepsilon,$ TTN} \\
\midrule $\gamma$ & $\varepsilon=0.01$ &  $\varepsilon=0.1$ &
$\varepsilon=1$ &  $\varepsilon=0.01$ &  $\varepsilon=0.1$ &
$\varepsilon=1$ &  $\varepsilon=0.01$ &  $\varepsilon=0.1$ &
$\varepsilon=1$  \\
\midrule
0.05 & 0.041 & 0.012 & 0.002 & 0.052 & 0.050 & 0.050 & 0.093 & 0.153 & 0.166  \\
0.15 & 0.133 & 0.065 & 0.010 & 0.150 & 0.149 & 0.151 & 0.163 & 0.200 & 0.217\\
0.25 & 0.235 & 0.179 & 0.052 & 0.250 & 0.251 & 0.252 & 0.254 & 0.262 & 0.269  \\
0.35 & 0.338 & 0.320 & 0.202 & 0.349 & 0.351 & 0.352 & 0.348 & 0.334 & 0.323  \\
0.45 & 0.443 & 0.440 & 0.388 & 0.450 & 0.452 & 0.453 & 0.444 & 0.416 & 0.380  \\
0.55 & 0.547 & 0.547 & 0.528 & 0.550 & 0.552 & 0.553 & 0.543 & 0.507 & 0.443 \\
0.65 & 0.649 & 0.649 & 0.643 & 0.650 & 0.652 & 0.652 & 0.644 & 0.607 & 0.515  \\
0.75 & 0.750 & 0.750 & 0.748 & 0.750 & 0.751 & 0.752 & 0.744& 0.708 & 0.597 \\
0.85 & 0.850 & 0.850 & 0.849 & 0.850 & 0.851 & 0.851 & 0.8502 & 0.812 & 0.691 \\
0.95 & 0.950 & 0.950 & 0.950 & 0.949 & 0.949 & 0.997 & 0.950 & 0.952 & 0.965 \\
\bottomrule
\end{tabular}
\end{table}
\end{example}
\begin{example}\label{e7.2}
In this example, we consider \eqref{i.1}-\eqref{i.4} with $k=2$ in
the cylindrical domain $\Omega=\{(x_1,x_2,x_3)\in\R^{3}:\,
x_1^{2}+x_2^{2}<4,\, 0<x_3<1\}$ with the operators and the memory
kernel having the form
\[
\mathcal{L}_1=\sum_{i=1}^{3}\frac{\partial^{2}}{\partial
x_{i}^{2}},\quad
\mathcal{L}_2=\sum_{i=1}^{3}\frac{\partial^{2}}{\partial
x_{i}^{2}}+4\mathrm{I},\quad \mathcal{K}_0=
E_{1-\gamma,1-\gamma}(-t^{1-\gamma}),
\]
and with the right-hand sides
\[
\varphi(x,t)=0,\quad u_0(x)=(x_1^2+x_2^2-2)^{2},\quad
u_1(x)=0,\quad g_0(x,t)=g_1(t)-g_2(x,t)-g_3(x,t),
\]
where
\begin{align*}
&g_1(t)=\frac{1+3t-2\Gamma(1-\gamma)t^{1-\gamma}E_{1-\gamma,5-\gamma}(-t^{1-\gamma})}{2\pi},\quad
g_{3}(x,t)=\frac{2x_3\Gamma(1-\gamma)t^{3-\gamma}E_{1-\gamma,4-\gamma}(-t^{1-\gamma})}{\pi},\\
&
g_{2}(x,t)=4(x_1^{2}+x_2^2-2)^{2}\Gamma(1-\gamma)t^{1-\gamma}E_{1-\gamma,2-\gamma}(-t^{1-\gamma}).
\end{align*}
Since the given data meet the requirements of Theorem \ref{t2.3},
which tells that a unique solution "in average"
$\psi(t)=\int_{\Omega}u(x,t)dx$ of \eqref{i.1}, \eqref{i.4}
solves the following Cauchy problem
\begin{equation*}
\begin{cases}
\frac{d^{2}\psi}{dt^2}-4\int_{0}^{t}\tau^{-\gamma}E_{1-\gamma,1-\gamma}(-\tau^{1-\gamma})\psi(t-\tau)d\tau=\int_{\Omega}[g_1(t)-g_2(x,t)-g_3(x,t)]dx,
\quad t>0,\\
\psi(0)=\frac{16\pi}{3},\qquad\frac{d\psi}{dt}|_{t=0}=0.
\end{cases}
\end{equation*}
Thus, to generate the data $\psi_{k},$ we are left to solve this
Cauchy problem. Performing the technical calculations,  we obtain
the explicit solution
\begin{equation*}\label{nf.9}
\psi_{e}:=\psi(t)=\frac{16\pi}{3}+t^{2}+t^{3}.
\end{equation*}
Besides, utilizing the explicit central-difference scheme with
composite trapezoidal quadrature for the memory term, we get the
numerical solution $\psi_{n}:=\psi_{n}(t)$ of this problem. In
this example, we test the regularized algorithm of reconstruction
of $\gamma$ via data generated by both the numerical and the
explicit solution. It is worth noting that the numerical solution
involves additional noise in the data, which (in the considered
case) increases as $t\to 0$. Figure \ref{f.1} showing the plot of
the relative error
$\Delta_{2}=\frac{|\psi''_{e}(t)-\psi''_{n}(t)|}{|F_2(t)|}$
demonstrates this fact in the case of $\gamma=0.75$.

Bearing in mind these arguments, we examine the algorithm with two
reconstruction parameters ($\zeta,\bar{t}$) only in the case of
data simulated by the explicit solution, while to reconstruct
$\gamma$ by  the observation generated via the numerical solution
$\psi_{n}$, we utilize the one-parameter algorithm letting there
$\bar{t}=t_{1}$. In this and next example, we test two noise level
$\varepsilon=0.1$  and $1$. The outputs of this example are listed
in the Table \ref{tab7.3}, where   the reconstruction of $\gamma$
via $\psi_{e}$ with the algorithm with one and two regularization
parameters  are denoted by $\bar{\gamma}_{\varepsilon,e}^{I}$ and
$\bar{\gamma}_{\varepsilon,e}^{II}$, respectively, while
$\bar{\gamma}_{\varepsilon,n}$ stands for the reconstruction of
$\gamma$ via the numerical solution $\psi_{n}$.
\begin{table}[ht]
\centering \caption{Example \ref{e7.2}, \eqref{i.1} with $k=2$,
$\mathcal{K}_0=E_{1-\gamma,1-\gamma}(-t^{1-\gamma})$}
\label{tab7.3} \footnotesize
\begin{tabular}{c|cc|cc|cc}
\toprule &
\multicolumn{2}{c|}{$\bar{\gamma}_{\varepsilon,e}^{II},$ STN} &
\multicolumn{2}{c|}{$\bar{\gamma}_{\varepsilon,e}^{I},$ STN}
 & \multicolumn{2}{c}{$\bar{\gamma}_{\varepsilon,n},$ STN} \\
\midrule $\gamma$ & $\varepsilon=0.01$ & $\varepsilon=1$ &
$\varepsilon=0.01$ &   $\varepsilon=1$ & $\varepsilon=0.01$ &
$\varepsilon=1$  \\
\midrule
0.05 & 0.0505  & 0.0263 & 0.0510 & 0.4299 & 0.0510 & 0.0509   \\
0.15 & 0.1506 & 0.1505 & 0.04299 & 0.1518 & 0.1520& 0.1518 \\
0.25 & 0.2513 & 0.2512 & 0.2538 & 0.2534 & 0.2539 & 0.2535  \\
0.35 & 0.3517 & 0.3527 & 0.3570 & 0.3565 & 0.3573 & 0.3567 \\
0.45 & 0.4540 & 0.4532 & 0.4625 & 0.4616 & 0.4633 & 0.4624  \\
0.55 & 0.5584 & 0.5574 & 0.5709 & 0.5696 & 0.5731 & 0.5717 \\
0.65 & 0.6627 & 0.6634 & 0.6820 & 0.6802 & 0.6872 & 0.6852   \\
0.75 & 0.7695 & 0.7726 & 0.7921 & 0.7898 & 0.8033 & 0.8007  \\
0.85 & 0.8700 & 0.8791 & 0.8924 & 0.8900 & 0.9096& 0.9069  \\
0.95 & 0.9676 & 0.9695 & 0.9712 & 0.9699 & 0.9819 & 0.9807 \\
\bottomrule
\end{tabular}
\end{table}
\end{example}

\begin{example}\label{e7.3}
We consider \eqref{i.1}-\eqref{i.4} with $k=1$ in two-dimensional
$\Omega=\{(x_1,x_2)\in\R^2:\,x_1^{2}+x_{2}^{2}<1\}$ with the
operators and the memory kernel having the form
\[
\mathcal{L}_1=\sum_{i=1}^{2}\frac{\partial^{2}}{\partial
x_{i}^{2}},\quad
\mathcal{L}_2=\sum_{i=1}^{2}\frac{\partial^{2}}{\partial
x_{i}^{2}}+4\mathrm{I},\quad \mathcal{K}_0=
\frac{e^{-t}\cos\frac{t}{2}}{\Gamma(1/2)},
\]
and the right-hand sides
\[
\varphi(x,t)=0,\quad u_0(x)=\arctan(x_2/x_1),\quad
g_0(x,t)=1+\frac{t(x_1^{2}+x_{2}^{2})}{2}\sin\frac{\arctan(x_2/x_1)}{2}.
\]
Clearly, the data in this initial-boundary value problem meet
requirements of Theorem \ref{t12.1}. Thus, collecting this claim
with Remark \ref{r2.0*} suggests that $\psi(t)$ is a unique
classical solution of the Cauchy problem
\begin{equation*}\label{nf.11}
\frac{d\psi}{dt}-4\int_{0}^{t}\tau^{-\gamma}\frac{e^{-\tau}\cos(\tau/2)}{\Gamma(1/2)}\psi(t-\tau)d\tau=\frac{2t}{3}+2\pi,\quad
t>0;\qquad \psi(0)=2\pi^2.
\end{equation*}
Exploiting the explicit Euler scheme with composite trapezoidal
quadrature for the memory term, we find the numerical solution
$\psi_{n}$ of this problem. Then, similarly to Example \ref{e7.2},
we reconstruct $\gamma$ by the regularized algorithm with the one
reconstruction parameter $\zeta$ setting $\bar{t}=t_1$. The
results of this example are listed in Table \ref{tab7.4}.
\begin{table}[ht]
\centering
\begin{minipage}[c]{0.55\textwidth}
\centering \caption{Example \ref{e7.3},
$\mathcal{K}_0=\frac{e^{-t}\cos\frac{t}{2}}{\Gamma(\frac{1}{2})}$}
\label{tab7.4} \footnotesize
\begin{tabular}{c|cc}
\toprule &
 \multicolumn{2}{c}{$\bar{\gamma}_{\varepsilon,n},$ STN} \\
\midrule $\gamma$ & $\varepsilon=0.01$ & $\varepsilon=1$   \\
\midrule
0.05 & 0.0839  & 0.0826    \\
0.15 & 0.1803 & 0.1793  \\
0.25 & 0.2769 & 0.2761   \\
0.35 & 0.3735 & 0.3730  \\
0.45 & 0.4702 & 0.4699  \\
0.55 & 0.5668 & 0.5666  \\
0.65 & 0.6631 & 0.6631    \\
0.75 & 0.7584 & 0.7584   \\
0.85 & 0.8496 & 0.8496   \\
0.95 & 0.9075 & 0.9076  \\
\bottomrule
\end{tabular}
\end{minipage}\hfill
\begin{minipage}[c]{0.45\textwidth}
\centering
\includegraphics[scale=0.43]{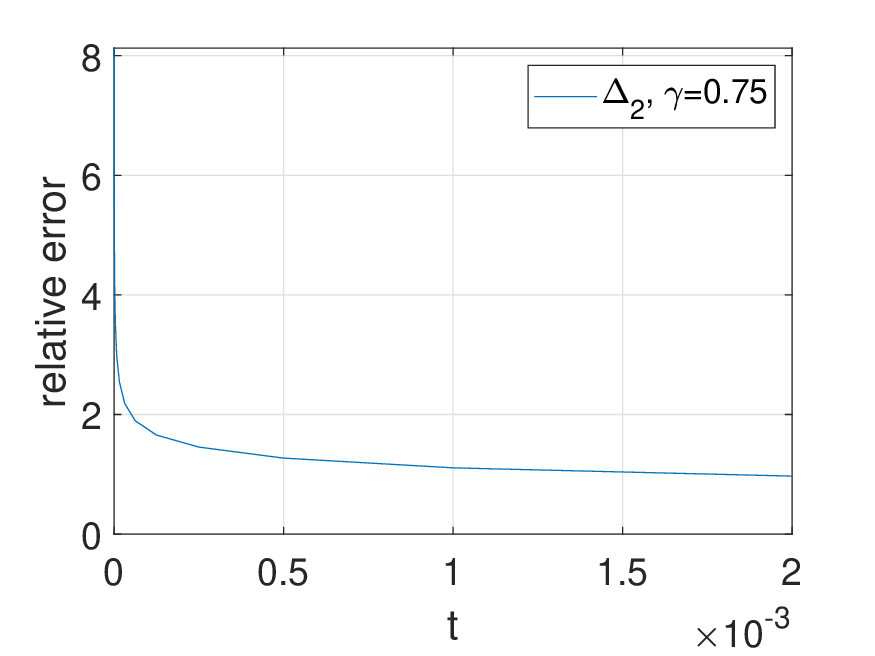}
\captionof{figure}{Relative error $\Delta_2$ in Example
\ref{e7.2}}\label{f.1}
\end{minipage}
\end{table}

\end{example}

\section{Discussion and Conclusion}\label{s.dc}

\noindent In conclusion, we notice that our theoretical results
along with the proposed regularized computational algorithm (whose
performance is demonstrated via various numerical tests) are the
effective unified analytical and numerical approach to recovery in
a singular (power) part in weakly singular memory kernels in the
linear parabolic and hyperbolic non-autonomous
integro-differential equations describing various phenomena in
thermomechanics. It is worth noting that the proposed approach
works also in the cases where the regular part $\mathcal{K}_0$ of
the singular kernel is "$\gamma$-dependent" and, hence is unknown
too. In further, this techniques may be incorporated to identify
the singular order in the memory kernels in the linear
integro-differential equations of the higher order with more
complex structure,
\[
\frac{\partial^{k} u}{\partial
t^{k}}+\sum_{j=0}^{k-1}\frac{\partial^{j} }{\partial
t^{j}}\mathcal{A}_ju+\mathcal{K}*\sum_{j=0}^{k-1}\frac{\partial^{j}
}{\partial t^{j}}\mathcal{B}_ju=f(x,t),\quad k\geq 2,
\]
where $\mathcal{A}_j$ and $\mathcal{B}_j$ are given linear
operators, whenever the properties of these operators allow one to
transform this equation to the corresponding ordinary differential
equations of the order $k$ with a convolution term. The evident
examples of such equations are the Kelvin-Voight equation ($k=2,$
$\mathcal{A}_0=\mathcal{B}_0=0\cdot I,$
$\mathcal{A}_1=\mathcal{B}_1=-\Delta$), Moore-Gibson-Thompson
equation ($k=3,$ $\mathcal{A}_i=-a_i\Delta, i=0,1,$
$\mathcal{A}_2=-a_2 I,$ $\mathcal{B}_i=0\cdot I, i=1,2$,
$\mathcal{B}_0=-\Delta$, $0<a_0\leq a_1a_2$) subject to the
Neumann boundary condition. As consequence, more complex models in
thermoviscoelasticity can be treated  by the proposed technique.
Finally, we note that the regularized algorithm of numerical
reconstruction works well in the case of discrete observations.
This suggests that the explicit formula for $\gamma$ (which is
theoretically  justified only for $\psi\in\C^{k}([0,T^*]), k=1$ or
$2$, respectively) may be adapted to the cases, when the direct
initial-boundary value problems do not admit  classical solution
"in average" but there exists either strong or weak solution. The
latter will allow to relax the regularity in time of the
right-hand sides in \eqref{i.1}, \eqref{i.4} and, hence, to extend
the approach to more wide class of the problems. These topics may
be interested for  further investigations.


\end{document}